\pdfoutput=1
\documentclass[11pt,a4paper,reqno]{amsart}
\usepackage[utf8]{inputenc}
\usepackage[T1]{fontenc}
\usepackage{lmodern}
\usepackage{amsmath,amssymb,mathtools,mathrsfs}
\usepackage{booktabs,array,longtable,microtype}
\usepackage[a4paper,left=28mm,right=28mm,top=27mm,bottom=28mm,headheight=14pt]{geometry}
\usepackage[dvipsnames]{xcolor}
\usepackage{tikz}
\usetikzlibrary{arrows.meta,calc}
\definecolor{citeblue}{RGB}{0,62,168}
\definecolor{linkred}{RGB}{168,24,36}
\definecolor{urlgreen}{RGB}{0,104,74}
\usepackage[colorlinks=true,citecolor=citeblue,linkcolor=linkred,urlcolor=urlgreen,
  bookmarksnumbered=true,pdflang={en},
  pdftitle={Quadratic supercongruences for total-degree truncations of factorial-ratio series},
  pdfauthor={Santiago Pineda Montoya},
  pdfkeywords={supercongruences; factorial ratios; canonical coordinates; excellent Frobenius lift; total-degree truncation}]{hyperref}
\newcommand{\doi}[1]{\href{https://doi.org/#1}{doi:\nolinkurl{#1}}}
\newcommand{\arxiv}[1]{\href{https://arxiv.org/abs/#1}{arXiv:\nolinkurl{#1}}}

\allowdisplaybreaks[2]
\numberwithin{equation}{section}
\newtheorem{theorem}{Theorem}[section]
\newtheorem{lemma}[theorem]{Lemma}
\newtheorem{proposition}[theorem]{Proposition}
\newtheorem{corollary}[theorem]{Corollary}
\newtheorem{introtheorem}{Theorem}

\newtheorem{introcorollary}[introtheorem]{Corollary}
\newtheorem{introproposition}[introtheorem]{Proposition}
\theoremstyle{definition}
\newtheorem{definition}[theorem]{Definition}
\newtheorem{example}[theorem]{Example}
\theoremstyle{remark}
\newtheorem{remark}[theorem]{Remark}

\newcommand{\Z}{\mathbb Z}
\newcommand{\Q}{\mathbb Q}
\newcommand{\N}{\mathbb N}
\newcommand{\Fp}{\mathbb F_p}
\newcommand{\Zp}{\mathbb Z_p}
\newcommand{\Qp}{\mathbb Q_p}
\newcommand{\vp}{v_p}
\newcommand{\xb}{\boldsymbol x}
\newcommand{\xt}{\tilde{\boldsymbol x}}
\newcommand{\Xb}{\boldsymbol X}
\newcommand{\nb}{\boldsymbol n}
\newcommand{\kb}{\boldsymbol k}
\newcommand{\ab}{\boldsymbol a}
\newcommand{\eb}{\boldsymbol e}
\newcommand{\ub}{\boldsymbol u}
\newcommand{\wb}{\boldsymbol w}
\newcommand{\Qb}{\boldsymbol Q}
\newcommand{\Sb}{\boldsymbol\Sigma}
\newcommand{\Fc}{\mathcal F}
\newcommand{\Bc}{\mathcal B}
\newcommand{\Yc}{\mathcal Y}
\newcommand{\Ac}{\mathcal A}
\newcommand{\Dig}{\mathcal D_p}
\newcommand{\Mlog}{\mathcal M_{\log}}
\newcommand{\LL}{\mathscr L}
\newcommand{\KK}{\mathscr K}
\newcommand{\MM}{\mathscr M}
\newcommand{\PP}{\mathscr P}
\newcommand{\EE}{\mathscr E}
\newcommand{\TT}{\mathscr T}
\newcommand{\Car}{\mathscr C_p}
\newcommand{\Op}{\operatorname{Op}}
\newcommand{\CT}{\operatorname{CT}}
\newcommand{\spz}{\operatorname{sp}}
\newcommand{\dq}{\eth}
\newcommand{\Jm}{\mathsf J}
\newcommand{\Pw}{\mathsf P}
\newcommand{\gu}{\mathfrak g_p}
\newcommand{\gbal}{\mathfrak g_p^{\mathrm{bal}}}
\newcommand{\hw}{\mathrm{hw}}
\newcommand{\HW}{\mathsf{HW}}
\newcommand{\Rord}{\mathcal R_{\mathrm{ord}}}
\newcommand{\Sy}{\mathfrak S}
\newcommand{\Wr}{\mathrm{Wr}}
\newcommand{\norm}[1]{\lVert#1\rVert}
\newcommand{\ideal}{\mathfrak m}
\newcommand{\fall}[2]{#1^{\underline{#2}}}
\newcommand{\Id}{\mathcal I_d}
\begin{document}

\title[Quadratic supercongruences and total-degree truncation]{Quadratic supercongruences for total-degree\\ truncations of factorial-ratio series}

\author{Santiago Pineda Montoya}
\address{Universidad Nacional de Colombia, Medell\'in, Colombia}
\email{sapinedamo@unal.edu.co}

\date{December 10, 2026}


\begin{abstract}
Let $m_1,\dots,m_r\ge2$ be integers with sum $c$. Consider the series $\Fc$ in $d$ variables with coefficients $\prod_\nu(m_\nu|\nb|)!/\prod_i(n_i!)^c$, where $|\nb|=\sum_i n_i$. Integral canonical coordinates define a Frobenius lift $\Sb$ by raising those coordinates to the $p$-th power. For every odd prime $p$ and every positive integer $N$ divisible by $p$, the quotient $\Fc/(\Fc\circ\Sb)$ agrees modulo $p^{2v_p(N)}$ with the corresponding quotient of total-degree truncations at $N$ and $N/p$. Specialization proves the truncation congruence of Beukers and Vlasenko for the hypercubic, simplicial and hyperoctahedral families, formally for every odd prime and in the completed ordinary ring under explicit geometric hypotheses. The proof combines exact interpolation of coefficients and logarithmic columns, bounded integral factorization through a canonical Hessian, and a carry estimate for terms crossing a total-degree boundary. The prime $3$ is treated separately. Explicit defects at $p=3$ and $p=5$ show that the exponent cannot be increased uniformly.
\end{abstract}

\maketitle

\section{Introduction}\label{sec:introduction}

Dwork's congruences compare a period with its truncations, and their strength depends on the Frobenius lift. For the balanced factorial-ratio series defined below, canonical coordinates produce a lift for which total-degree truncation quotients approximate the period quotient modulo $p^{2v_p(N)}$ at every truncation index $N$ divisible by $p$. The three symmetric families in the conjecture of Beukers and Vlasenko arise by specialization. For those families, the result doubles the exponent in the classical truncation congruence.

\subsection{Dwork congruences and the excellent lift}\label{subsec:problem}
The problem is stated first in one variable. Let $p$ be a prime, let $\vp$ denote the $p$-adic valuation with $\vp(p)=1$ and $\vp(0)=+\infty$, and let $|\cdot|_p=p^{-\vp(\cdot)}$. The symbols $\Zp$, $\Qp$ and $\Fp=\Z/p\Z$ denote the $p$-adic integers, their fraction field and their residue field, respectively. For elements $h,h'$ of a commutative ring $C$ and an integer $e\ge0$, the congruence $h\equiv h'\pmod{p^eC}$ means $h-h'\in p^eC$; when the ring is clear, it is written $h\equiv h'\pmod{p^e}$. A \emph{Frobenius lift} on $\Zp[[t]]$ is the substitution $h(t)\mapsto h(t^\sigma)$ by a series $t^\sigma\in t\,\Zp[[t]]$ with $t^\sigma\equiv t^p\pmod p$. For an integer $n\ge1$ and a Laurent polynomial $g\in\Z[u_1^{\pm1},\dots,u_n^{\pm1}]$, let $\CT$ denote the constant term, that is, the coefficient of $u_1^0\cdots u_n^0$, and put, for an integer $L\ge1$,
\begin{equation}\label{eq:period-and-cuts}
 F(t)=\sum_{k\ge0}\CT(g^k)\,t^k,\qquad F_L(t)=\sum_{0\le k<L}\CT(g^k)\,t^k .
\end{equation}
Dwork discovered that truncations of hypergeometric periods approximate the quotient $F(t)/F(t^p)$ $p$-adically. His prototype is the hypergeometric series ${}_2F_1\bigl(\tfrac12,\tfrac12;1\,\big|\,t\bigr)$ in~\cite{Dwork} (see~\cite[Section~1]{BV}), and his formal congruences theorem~\cite[Theorem~1.1]{DworkIV} derives approximations of this kind from congruences satisfied by the coefficients; a formulation adapted to factorial ratios is~\cite[Section~4, Proposition~1]{KRDuke}. Let the \emph{Newton polytope} of $g$ be the convex hull in $\mathbb R^n$ of the exponent vectors of the monomials of $g$ with nonzero coefficient. When the origin is the unique interior lattice point of the Newton polytope of $g$, Samol and van Straten~\cite{SvS} proved Dwork's congruences for the coefficients $\CT(g^k)$, and Mellit and Vlasenko~\cite[Theorem~1]{MV} proved the truncation congruence~\eqref{eq:Dwork-congruence} below for $L=1$ and $t^\sigma=t^p$. Beukers and Vlasenko extended it to every $L$ and every Frobenius lift~\cite[Theorem~3.2 and Corollary~4.4]{BVII}. In the form given in~\cite[Theorem~1.2]{BV}, under the same hypothesis on the Newton polytope, one has for every odd prime $p$, every Frobenius lift $\sigma$, and all integers $L,s\ge1$,
\begin{equation}\label{eq:Dwork-congruence}
 \frac{F(t)}{F(t^\sigma)}\equiv\frac{F_{Lp^s}(t)}{F_{Lp^{s-1}}(t^\sigma)}\pmod{p^s}.
\end{equation}
The modulus $p^s$ is the natural one for an arbitrary lift.

In their work on Dwork crystals~\cite{BVI,BVII,BV}, Beukers and Vlasenko single out a distinguished \emph{excellent Frobenius lift}. Dwork had studied such lifts for the Legendre family of elliptic curves in the last two sections of~\cite{Dwork}, and he used the name excellent lift in~\cite[Section~2]{DworkNPM}; see~\cite[Sections~6 and~8]{BV}. Under the symmetry, lattice and ordinarity hypotheses made explicit in Section~\ref{subsec:geometry}, the rank-two quotient in~\cite[Proposition~7.6]{BV} yields a linear differential operator of order two whose coefficients lie in the ordinary $p$-adic base ring of that proposition. This operator annihilates $F$ and has a solution of the form $F\log t+G$ with $G\in t\,\Q[[t]]$, the \emph{normalized logarithmic solution} of that proposition. No differential equation of order two with coefficients in $\Q(t)$ is asserted in general. Put $q(t)=t\exp(G(t)/F(t))$, the \emph{canonical coordinate} of~\cite[Remark~7.12]{BV}. Under the same hypotheses all vertices of the Newton polytope carry the same coefficient $\gamma$ in $g$, the \emph{vertex coefficient}. When $\gamma=1$, the excellent lift is defined by $q(t^\sigma)=q(t)^p$~\cite[Definition~7.14]{BV}. Their Cartier theorem supplies the additional divisibility associated with this lift~\cite[Theorem~7.3]{BV}; for the Legendre family a form of it occurs in~\cite[Theorem~8.1]{Dwork}, as noted in~\cite[Remark~7.4]{BV}. Its relation to the defining coordinate identity is explained in Remark~\ref{rem:Cartier-characterization}. For this lift and for three families of Laurent polynomials, displayed in~\eqref{eq:Laurent-families} below, they conjecture that~\eqref{eq:Dwork-congruence} holds modulo $p^{2s}$ for a specific value of $L$~\cite[Conjecture~7.5]{BV}. Their Cartier theorem yields a congruence modulo $p^{2s}$ for a different family of polynomials attached to the hypercubic family~\cite[Proposition~7.17]{BV}. The passage to the truncations $F_{Lp^s}$ is a separate problem, and it is the subject of Corollary~\ref{thm:BV} below.

\subsection{Factorial data, canonical coordinates and the canonical lift}\label{subsec:data}
The truncation congruences are consequences of a statement about factorial ratios in several variables, whose objects are now fixed. Put $\N=\{0,1,2,\ldots\}$. Fix integers $d,r\ge1$ and \emph{weights} $m_1,\ldots,m_r\ge2$, and put
\[
 c=\sum_{\nu=1}^{r}m_\nu,\qquad |\nb|=n_1+\cdots+n_d,\qquad \xb^{\nb}=\prod_{i=1}^{d}x_i^{n_i}\qquad(\nb=(n_1,\dots,n_d)\in\N^d).
\]
Empty products have value one. For a commutative ring $C$, the ideal of $C[[\xb]]=C[[x_1,\dots,x_d]]$ formed by the series without constant term is denoted $(\xb)C[[\xb]]$, and $(\xb)^kC[[\xb]]$ is its $k$-th power, the ideal of series whose monomials all have total degree at least $k$. Let $H_k=\sum_{j=1}^{k}j^{-1}$ be the harmonic numbers, with $H_0=0$. Define, for $\nb\in\N^d$ and $1\le i\le d$,
\begin{align}
 A(\nb)&=\frac{\prod_{\nu=1}^{r}(m_\nu|\nb|)!}{\prod_{i=1}^{d}(n_i!)^c},\label{eq:A}\\
 B_i(\nb)&=A(\nb)\Bigl(\sum_{\nu=1}^{r}m_\nu H_{m_\nu|\nb|}-c\,H_{n_i}\Bigr).\label{eq:B}
\end{align}
The \emph{period}, the analytic parts of its $d$ \emph{first logarithmic columns}, and the \emph{total-degree truncations} are
\begin{equation}\label{eq:series}
 \Fc(\xb)=\sum_{\nb\in\N^d}A(\nb)\xb^{\nb},\qquad
 \Bc_i(\xb)=\sum_{\nb\in\N^d}B_i(\nb)\xb^{\nb},\qquad
 \Fc_N(\xb)=\sum_{|\nb|<N}A(\nb)\xb^{\nb},
\end{equation}
for $1\le i\le d$ and integers $N\ge1$.
The full logarithmic columns are $\Fc\log x_i+\Bc_i$; they are treated formally in Section~\ref{sec:hessian}. The inequality in the definition of $\Fc_N$ bounds the total degree; it is not the box condition $n_i<N$ for every $i$.

The \emph{canonical coordinates} are
\begin{equation}\label{eq:coordinates}
 Q_i(\xb)=x_i\exp\Bigl(\frac{\Bc_i(\xb)}{\Fc(\xb)}\Bigr)\quad(1\le i\le d),\qquad \Qb=(Q_1,\ldots,Q_d).
\end{equation}
The exponential is formal: since $\Fc(0)=1$ and $\Bc_i(0)=0$, its argument lies in the ideal $(\xb)\Q[[\xb]]$. The coefficients $A(\nb)$ are integers, and Delaygue's criterion~\cite{Delaygue} gives $Q_i/x_i\in1+(\xb)\Z[[\xb]]$ (Proposition~\ref{prop:integrality}). Hence $\Qb$ has a compositional inverse $\Qb^{-1}$ with integer coefficients, that is, a $d$-tuple of series without constant term in new variables $\xt=(\tilde x_1,\dots,\tilde x_d)$ with $\Qb(\Qb^{-1}(\xt))=\xt$ and $\Qb^{-1}(\Qb(\xb))=\xb$ (Lemma~\ref{lem:inversion}), and for a prime $p$ one may define the \emph{canonical lift} and the \emph{period quotient}
\begin{equation}\label{eq:Sigma}
 \Sb(\xb)=\Qb^{-1}\bigl(Q_1(\xb)^p,\ldots,Q_d(\xb)^p\bigr),\qquad
 \lambda(\xb)=\frac{\Fc(\xb)}{\Fc(\Sb(\xb))}.
\end{equation}
Here $\Fc(\Sb)$ denotes composition in the variables. The components satisfy $\Sigma_i\equiv x_i^p\pmod p$ (Lemma~\ref{lem:lift}). Since $Q_i(\Sb)=Q_i^p$, the lift $\Sb$ becomes the substitution $\tilde x_i\mapsto\tilde x_i^p$ in the variables $\xt=\Qb(\xb)$. Canonical coordinates on formal moduli of ordinary varieties go back to Serre and Tate (see Katz~\cite{KatzST}); Deligne and Illusie developed them for ordinary crystals~\cite{DI}, Stienstra studied them for ordinary Calabi--Yau threefold crystals and proved $p$-adic integrality properties for them~\cite{Stienstra}, and in the $p$-adic B-model of Kontsevich, Schwarz and Vologodsky the Frobenius map acts by $q\mapsto q^p$ in canonical coordinates~\cite[Section~2]{KSV}. For the three families of Corollary~\ref{thm:BV}, the specialization of $\Sb$ to one variable determines the lift $t^\sigma$ of that corollary by~\eqref{eq:original-lift}, and under the hypotheses of its part~(ii) this is the excellent lift.

\subsection{Main results}\label{subsec:results}
Three statements are proved: a multivariable supercongruence, its consequence for the conjecture of Beukers and Vlasenko, and the optimality of the exponent. Each is followed by a comparison with the results it improves.

\begin{introtheorem}[Total-degree truncation supercongruences]\label{thm:main}
Let $d,r\ge1$, let $m_1,\dots,m_r\ge2$, and let $p$ be an odd prime. With the notation~\eqref{eq:A}--\eqref{eq:Sigma}, for every positive integer $N$ divisible by $p$,
\begin{equation}\label{eq:main}
 \frac{\Fc(\xb)}{\Fc(\Sb(\xb))}\equiv\frac{\Fc_N(\xb)}{\Fc_{N/p}(\Sb(\xb))}\pmod{p^{2\vp(N)}\,\Zp[[\xb]]}.
\end{equation}
Both denominators have constant term one. In particular, for $N=N_0p^s$ with $p\nmid N_0$ and $s\ge1$ the modulus is $p^{2s}$.
\end{introtheorem}

For the three Laurent-polynomial families of Corollary~\ref{thm:BV}, the classical congruence~\eqref{eq:Dwork-congruence} has modulus $p^s$ for an arbitrary Frobenius lift~\cite[Theorem~1.2]{BV}. Their specializations of Theorem~\ref{thm:main} have modulus $p^{2s}$ for the canonical lift. The multivariable theorem applies to every displayed choice of dimension and weights, every odd prime and every depth; it does not require a separate assertion of classical Dwork congruences for arbitrary factorial data. The integrality theory of mirror maps follows the $p$-adic approach of Dwork~\cite{Dwork,DworkIV}; it was developed by Lian and Yau~\cite{LianYau,LianYauRoot}, Zudilin~\cite{Zudilin}, Krattenthaler and Rivoal~\cite{KRDuke,KR}, Delaygue~\cite{Delaygue}, and Delaygue, Rivoal and Roques~\cite{DRR}. It yields that $Q_i$ has integer coefficients, which is what makes $\Sb$ available (Remark~\ref{rem:integrality-priority}), but it does not compare the period quotient with truncations. The prime $p=3$ is included, and it requires a separate estimate for the analytic unit factor (Lemma~\ref{lem:unit-log}).

The three symmetric families of~\cite[Section~7]{BV} are the following Laurent polynomials in $n\ge1$ variables, called \emph{hypercubic}, \emph{simplicial} and \emph{hyperoctahedral}:
\begin{equation}\label{eq:Laurent-families}
 g_{\mathrm c}(\ub)=\prod_{i=1}^{n}(u_i+u_i^{-1}),\qquad
 g_{\mathrm s}(\ub)=u_1+\cdots+u_n+\frac1{u_1\cdots u_n},\qquad
 g_{\mathrm o}(\ub)=\sum_{i=1}^{n}(u_i+u_i^{-1}).
\end{equation}
Put $\mu=2$ for $g_{\mathrm c}$ and $g_{\mathrm o}$, and $\mu=n+1$ for $g_{\mathrm s}$. For each of them, $F$ is defined by~\eqref{eq:period-and-cuts}, and $G(t)\in t\,\Q[[t]]$ is the series $G_{\mathrm c}$, $G_{\mathrm s}$ or $G_{\mathrm o}$, respectively, defined by
\begin{equation}\label{eq:G-families}
\begin{aligned}
 G_{\mathrm c}(t)&=\sum_{k\ge0}\binom{2k}{k}^{n}\Bigl(\sum_{j=k+1}^{2k}\frac nj\Bigr)t^{2k},\qquad
 G_{\mathrm s}(t)=\sum_{k\ge0}\frac{((n+1)k)!}{(k!)^{n+1}}\Bigl(\sum_{j=k+1}^{(n+1)k}\frac1j\Bigr)t^{(n+1)k},\\
 G_{\mathrm o}(t)&=\sum_{k\ge0}t^{2k}\sum_{\substack{k_1,\dots,k_n\ge0\\ k_1+\dots+k_n=k}}\frac{(2k)!}{\prod_i(k_i!)^2}\sum_{j=k_1+1}^{2k}\frac1j .
\end{aligned}
\end{equation}
Under the geometric hypotheses in part~(ii) below, these are the analytic parts of the normalized logarithmic solutions in~\cite[Proposition~7.6 and the formulas following it, pp.~22--23]{BV}; in part~(i) the formulas~\eqref{eq:G-families} serve as the definition of $G$. Put
\begin{equation}\label{eq:q-coordinate}
 q(t)=t\exp\bigl(G(t)/F(t)\bigr).
\end{equation}
For an odd prime $p$, the Hasse--Witt polynomial of level one of~\cite[Section~7]{BV} is $\hw^{(1)}(t)=\CT\bigl((1-tg)^{p-1}\bigr)\in\Z[t]$, and the normalized Hasse--Witt polynomial of level two is $\hw^{(2)}(t)=p^{-1}\det\HW_2(t)$, where $\HW_2(t)$ is the $2\times2$ Hasse--Witt matrix of level two of~\cite[Definition~5.1]{BV}, a matrix of polynomials in $t$ with integer coefficients written out in~\eqref{eq:HW-two}. Under the hypotheses of part~(ii) of Corollary~\ref{thm:BV} below, both lie in $\Zp[t]$ and have constant terms in $\Zp^\times$ (Lemma~\ref{lem:HW}), and the \emph{completed ordinary ring} is
\begin{equation}\label{eq:Rord-intro}
 \Rord=\varprojlim_k\ \Zp\bigl[t,\hw^{(1)}(t)^{-1},\hw^{(2)}(t)^{-1}\bigr]/p^k .
\end{equation}
Expansion at $t=0$ identifies $\Rord$ with a $p$-adically closed subring of $\Zp[[t]]$ (Lemma~\ref{lem:saturation}).

\begin{introcorollary}[The Beukers--Vlasenko truncation congruence]\label{thm:BV}
Let $n\ge1$, let $g$ be one of the Laurent polynomials in~\eqref{eq:Laurent-families}, and let $p$ be any odd prime.
\begin{enumerate}
\item[(i)] One has $q(t)\in t+t^2\Zp[[t]]$. Consequently there is a unique series $t^\sigma\in t\,\Zp[[t]]$ with $q(t^\sigma)=q(t)^p$; it satisfies $t^\sigma\equiv t^p\pmod p$, and for every $s\ge1$ and every positive integer $L$ divisible by $\mu$,
\begin{equation}\label{eq:BV-intro}
 \frac{F(t)}{F(t^\sigma)}\equiv\frac{F_{Lp^s}(t)}{F_{Lp^{s-1}}(t^\sigma)}\pmod{p^{2s}\,\Zp[[t]]}.
\end{equation}
\item[(ii)] Assume moreover that $p\nmid n$ in the hyperoctahedral case and $p\nmid n+1$ in the simplicial case. Then, after passage to the support lattice in the hypercubic case as explained in Remark~\ref{rem:lattice-change}, $g$ satisfies the hypotheses of~\cite[Section~7]{BV} at $p$, recalled in Section~\ref{subsec:geometry}, and $\sigma$ is the excellent Frobenius lift of~\cite[Definition~7.14]{BV}. For $L=\mu$ and every $s\ge1$, the series $F(t)/F(t^\sigma)$ and $F_{\mu p^s}(t)/F_{\mu p^{s-1}}(t^\sigma)$ belong to $\Rord$, the denominator $F_{\mu p^{s-1}}(t^\sigma)$ is a unit of $\Rord$, and
\begin{equation}\label{eq:BV-ordinary}
 \frac{F(t)}{F(t^\sigma)}\equiv\frac{F_{\mu p^s}(t)}{F_{\mu p^{s-1}}(t^\sigma)}\pmod{p^{2s}\,\Rord}.
\end{equation}
In particular, Conjecture~7.5 of~\cite{BV} holds for these primes.
\end{enumerate}
\end{introcorollary}

Corollary~\ref{thm:BV} raises the modulus in~\eqref{eq:Dwork-congruence} to $p^{2s}$ for the excellent lift, as requested in~\cite[Conjecture~7.5]{BV}. The conjecture concerns $L=\mu$, whereas part~(i) covers every multiple of $\mu$. Several earlier results overlap with this conclusion. Beukers~\cite[Section~2 and Theorems~1.4, 1.13]{BeukersModular} proves first-level congruences for a rationally parametrized example and for modular periods, with the lift induced by raising the uniformizing coordinate to the $p$-th power. The shared cases and their precise moduli are listed in Section~\ref{subsec:overlaps}; for the hypercubic and simplicial families with $n=3$, his modulus $p^3$ is stronger than $p^2$ at the first level. The discussion following~\cite[Theorem~1.29]{BeukersModular} also anticipates deeper truncation congruences. Theorem~1.1 of the preprint of Blanco G\'omez~\cite{BlancoGomez} states congruences for the three families with $n=4$ and primes $p\ge5$. Fu~\cite{Fu} studies $p$-adic rigidity and supercongruences at rank-two attractors. Neither work is used in the proof. Corollary~\ref{thm:BV} is obtained by a single argument for arbitrary dimension, every depth and the prime $3$, with an explicit passage to $\Rord$ in the geometric range. Part~(i) uses the rational formulas for $G$ from~\cite{BV}, together with the stated integrality results of Delaygue. Part~(ii) additionally uses~\cite[Theorem~7.15]{BV} for $t^\sigma\in\Rord$ and~\cite[Proposition~5.7 and Lemma~7.2]{BV} for the divisibility defining $\hw^{(2)}$.

The last result concerns the scalar specialization of Theorem~\ref{thm:main} in $d=1$ variable. Write $f(z)=\Fc(z)$ and $f_N(z)=\Fc_N(z)$, let $S(z)=\Sb(z)$ be the canonical lift, and define the \emph{defect}
\begin{equation}\label{eq:defect}
 D_N(z)=\frac{f(z)}{f(S(z))}-\frac{f_N(z)}{f_{N/p}(S(z))}\in\Zp[[z]]\qquad(p\mid N).
\end{equation}

\begin{introproposition}[Sharpness examples]\label{thm:sharp}
With the notation~\eqref{eq:defect}, the following hold.
\begin{enumerate}
\item[(i)] For $d=1$, the single weight $m_1=2$, $p=3$ and $N=3$, the coefficient of $z^3$ in $D_3$ is $18$, of $3$-adic valuation exactly $2$.
\item[(ii)] For $d=1$, the weights $(2,2)$, $p=5$ and $N=5$, the coefficient of $z^6$ in $D_5$ is $853600=5^2\cdot34144$, of $5$-adic valuation exactly $2$.
\item[(iii)] For $r=1$, $m_1=2$, any $d\ge2$, any odd prime $p$ and any $j\ge0$, the polynomial
\[
 O_{p^j}(\xb)=\sum_{\substack{\kb\in\N^d:\ \sum_i\lfloor k_i/p\rfloor<p^j\\ |\kb|\ge p^{j+1}}}A(\kb)\,\xb^{\kb}
\]
has a coefficient of $p$-adic valuation exactly $2j+2$.
\end{enumerate}
Consequently the exponent $2\vp(N)$ in Theorem~\ref{thm:main} cannot be replaced by $2\vp(N)+1$ for all data, not even for $d=1$ and $p\ge5$, and the bound $O_M\in p^{c(\vp(M)+1)}\Zp[\xb]$ of Lemma~\ref{lem:overflow-valuation} is attained at every depth.
\end{introproposition}

The sequences $\binom{2k}{k}$ and $\binom{2k}{k}^2$ of parts~(i) and~(ii) are the hypercubic family with $n=1$ and $n=2$, for which~\cite[Section~2 and Theorem~1.4]{BeukersModular}, respectively, gives the modulus $p^2$ at the first level; parts~(i) and~(ii) show that this modulus cannot be improved at the indicated primes. The modulus $p^3$ that~\cite[Theorem~1.13]{BeukersModular} obtains for $\binom{2k}{k}^3$ and $(4k)!/(k!)^4$ is therefore a feature of those cases and not of the general statement. The polynomial $O_M$ of part~(iii) is the \emph{boundary term} that appears when the truncation $\Fc_M$ is subdivided into base-$p$ digits (Section~\ref{subsec:overflow-identity}); part~(iii) shows that its divisibility, which is what the proof of Theorem~\ref{thm:main} uses, cannot be improved.

\subsection{Method of proof}\label{subsec:method}
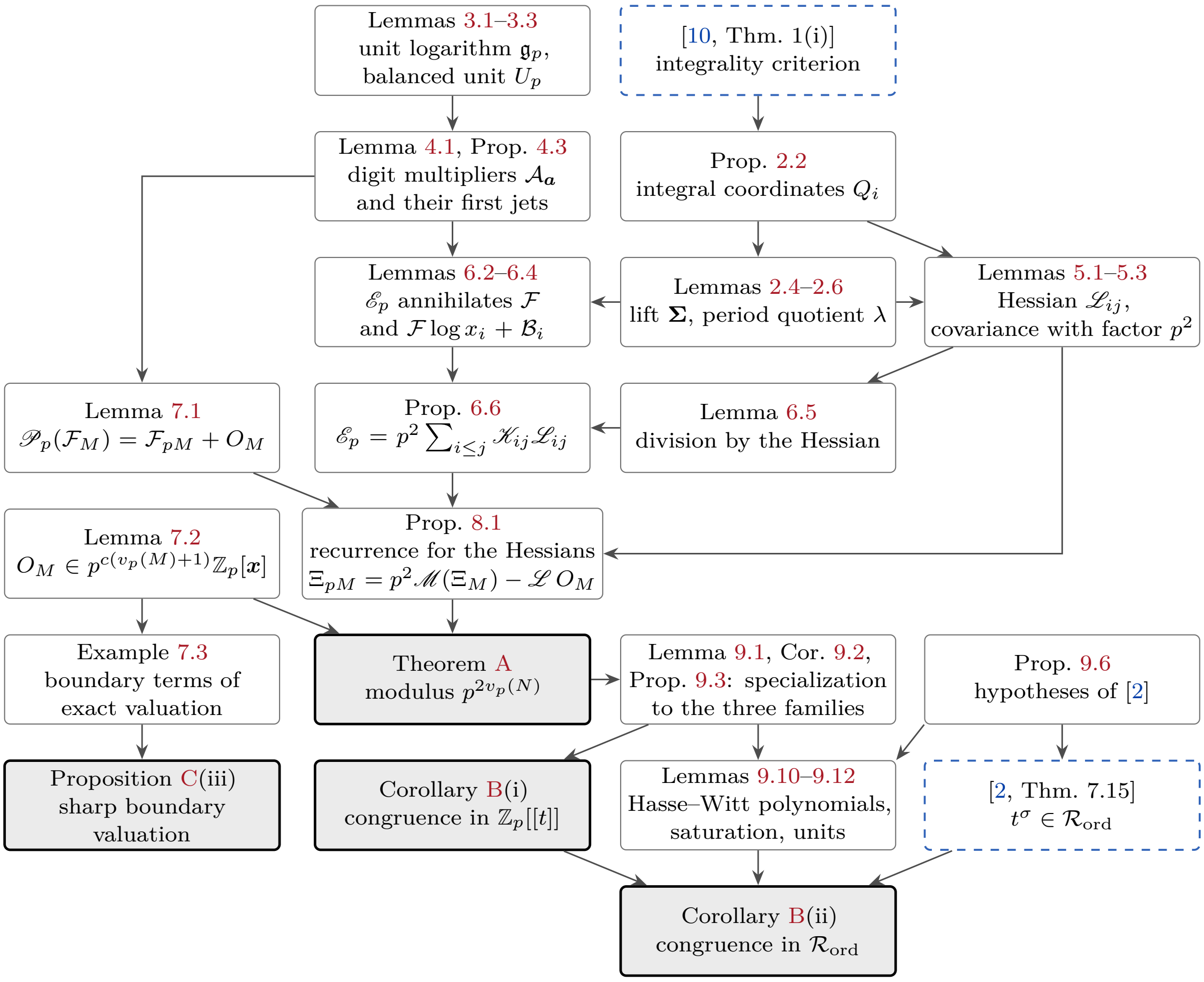
\begin{figure}[tp]
\centering
\begin{tikzpicture}[
  x=1cm,y=1cm,
  res/.style={draw=black!55,rounded corners=2pt,fill=white,align=center,
    text width=3.3cm,inner sep=2.2pt,minimum height=1.12cm,font=\scriptsize,
    execute at begin node={\hyphenpenalty=10000\exhyphenpenalty=10000}},
  thm/.style={res,draw=black,line width=0.9pt,fill=black!8},
  ext/.style={res,draw=citeblue!80,dashed,line width=0.7pt},
  dep/.style={-{Stealth[length=1.9mm,width=1.5mm]},draw=black!70,line width=0.55pt},
]
\def\T{0}\def\D{3.9}\def\S{7.74}\def\H{11.56}\def\r{1.58}
\node[res] (L3)    at (\D,0*\r)  {Lemmas~\ref{lem:power-sums}--\ref{lem:balanced-unit}\\ unit logarithm $\gu$,\\ balanced unit $U_p$};
\node[ext] (ext1)  at (\S,0*\r)  {\cite[Thm.~1(i)]{Delaygue}\\ integrality criterion};
\node[res] (P43)   at (\D,-1*\r) {Lemma~\ref{lem:digit-analytic}, Prop.~\ref{prop:jets}\\ digit multipliers $\Ac_{\ab}$\\ and their first jets};
\node[res] (P22)   at (\S,-1*\r) {Prop.~\ref{prop:integrality}\\ integral coordinates $Q_i$};
\node[res] (L64)   at (\D,-2*\r) {Lemmas~\ref{lem:Op}--\ref{lem:exact-annihilation}\\ $\EE_p$ annihilates $\Fc$\\ and $\Fc\log x_i+\Bc_i$};
\node[res] (L25)   at (\S,-2*\r) {Lemmas~\ref{lem:inversion}--\ref{lem:lift}\\ lift $\Sb$, period quotient $\lambda$};
\node[res] (H5)    at (\H,-2*\r) {Lemmas~\ref{lem:jacobian}--\ref{lem:hessian-covariance}\\ Hessian $\LL_{ij}$,\\ covariance with factor $p^2$};
\node[res] (L71)   at (\T,-3*\r) {Lemma~\ref{lem:overflow-identity}\\ $\PP_p(\Fc_M)=\Fc_{pM}+O_M$};
\node[res] (P66)   at (\D,-3*\r) {Prop.~\ref{prop:factorization}\\ $\EE_p=p^2\sum_{i\le j}\KK_{ij}\LL_{ij}$};
\node[res] (L65)   at (\S,-3*\r) {Lemma~\ref{lem:normal-order}\\ division by the Hessian};
\node[res] (L72)   at (\T,-4*\r) {Lemma~\ref{lem:overflow-valuation}\\ $O_M\in p^{c(\vp(M)+1)}\Zp[\xb]$};
\node[res,text width=3.62cm] (P81) at (\D,-4*\r) {Prop.~\ref{prop:propagation}\\ recurrence for the Hessians\\ $\Xi_{pM}=p^2\MM(\Xi_M)-\LL\,O_M$};
\node[res] (E73)   at (\T,-5*\r) {Example~\ref{ex:overflow-sharp}\\ boundary terms of\\ exact valuation};
\node[thm] (ThA)   at (\D,-5*\r) {Theorem~\ref{thm:main}\\ modulus $p^{2\vp(N)}$};
\node[res] (SF)    at (\S,-5*\r) {Lemma~\ref{lem:specialization}, Cor.~\ref{cor:specialized},\\ Prop.~\ref{prop:families}: specialization\\ to the three families};
\node[res] (P96)   at (\H,-5*\r) {Prop.~\ref{prop:geometry}\\ hypotheses of~\cite{BV}};
\node[thm] (ThC)   at (\T,-6*\r) {Proposition~\ref{thm:sharp}(iii)\\ sharp boundary valuation};
\node[thm] (ThBi)  at (\D,-6*\r) {Corollary~\ref{thm:BV}(i)\\ congruence in $\Zp[[t]]$};
\node[res] (L9)    at (\S,-6*\r) {Lemmas~\ref{lem:HW}--\ref{lem:truncation-units}\\ Hasse--Witt polynomials,\\ saturation, units};
\node[ext] (ext2)  at (\H,-6*\r) {\cite[Thm.~7.15]{BV}\\ \mbox{$t^\sigma\in\Rord$}};
\node[thm] (ThBii) at (\S,-7*\r) {Corollary~\ref{thm:BV}(ii)\\ congruence in $\Rord$};
\draw[dep] (L3) -- (P43);
\draw[dep] (ext1) -- (P22);
\draw[dep] (P43) -- (L64);
\draw[dep] (P43.west) -| (L71.north);
\draw[dep] (P22) -- (L25);
\draw[dep] (P22) -- (H5);
\draw[dep] (L25) -- (L64);
\draw[dep] (L25) -- (H5);
\draw[dep] (H5) -- (L65);
\draw[dep] (H5.south) |- (P81.east);
\draw[dep] (L64) -- (P66);
\draw[dep] (L65) -- (P66);
\draw[dep] (P66) -- (P81);
\draw[dep] (L71) -- (P81);
\draw[dep] (L72) -- (ThA);
\draw[dep] (L72) -- (E73);
\draw[dep] (P81) -- (ThA);
\draw[dep] (E73) -- (ThC);
\draw[dep] (ThA) -- (SF);
\draw[dep] (SF) -- (ThBi);
\draw[dep] (SF) -- (L9);
\draw[dep] (P96) -- (ext2);
\draw[dep] (P96.south west) -- (L9.north east);
\draw[dep] (ThBi) -- (ThBii);
\draw[dep] (L9) -- (ThBii);
\draw[dep] (ext2) -- (ThBii);
\end{tikzpicture}
\caption{Selected dependencies among the results. An arrow indicates an input to the proof; the diagram does not list every dependency. Thick frames mark the three introductory statements and dashed frames mark quoted results. The first step of the method of proof consists of Lemmas~\ref{lem:power-sums}--\ref{lem:balanced-unit}, Lemma~\ref{lem:digit-analytic} and Proposition~\ref{prop:jets}; the second of Lemmas~\ref{lem:Op}--\ref{lem:exact-annihilation}; the third of Lemmas~\ref{lem:jacobian}--\ref{lem:hessian-covariance}, Lemma~\ref{lem:normal-order} and Proposition~\ref{prop:factorization}; and the fourth of Lemmas~\ref{lem:overflow-identity} and~\ref{lem:overflow-valuation} and Proposition~\ref{prop:propagation}. Lemmas~\ref{lem:padic} and~\ref{lem:norms} enter almost every proof and are omitted, as are the uses of Lemmas~\ref{lem:inversion} and~\ref{lem:lift} in the parameter $t$ in the proof of Corollary~\ref{thm:BV}(i) and of Lemma~\ref{lem:lift}(b) in Proposition~\ref{thm:sharp}(i),(ii). The additional use of~\cite[Theorem~2(i)]{Delaygue} in Proposition~\ref{prop:families}, and of~\cite[Proposition~5.7 and Lemma~7.2]{BV} in Lemma~\ref{lem:HW}, are also omitted.}
\label{fig:dependencies}
\end{figure}

The proof of Theorem~\ref{thm:main} has four steps, and the first three do not involve the truncation. Figure~\ref{fig:dependencies} shows which results enter each step and on which results Corollary~\ref{thm:BV} and Proposition~\ref{thm:sharp} rest.

The first step interpolates the coefficients. Every $\kb\in\N^d$ is uniquely $p\nb+\ab$ with digits $0\le a_i<p$, and for each digit vector $\ab$ there is a restricted analytic function $\Ac_{\ab}$ on $\Zp^d$ with $A(p\nb+\ab)=A(\nb)\Ac_{\ab}(\nb)$ for all $\nb$, whose first partial derivatives interpolate the harmonic columns: $pB_i(p\nb+\ab)=B_i(\nb)\Ac_{\ab}(\nb)+A(\nb)\,\partial_{X_i}\Ac_{\ab}(\nb)$ (Proposition~\ref{prop:jets}). The balance $\sum_\nu m_\nu=c$ removes the linear part of the analytic unit factor, and the difference $\Ac_{\ab}(\Xb)-A(\ab)-p\sum_iB_i(\ab)X_i$ has no terms of degree zero or one and all its coefficients are divisible by $p^2$ (Lemma~\ref{lem:digit-analytic}).

In the second step the multipliers define a $\Zp$-linear operator $\PP_p$ on $\Zp[[\xb]]$ with $\PP_p(\Fc)=\Fc$ and $\PP_p(\Fc\log x_i+\Bc_i)=p\,(\Fc\log x_i+\Bc_i)$. The operator $h\mapsto\lambda\,h(\Sb)$ has the same two properties, so the difference $\EE_p$ annihilates the period and its $d$ first logarithmic columns (Lemma~\ref{lem:exact-annihilation}).

The third step factors this difference through a Hessian. After division by the period and passage to canonical coordinates, the period and its logarithmic columns become $1$ and the logarithms of the coordinates, which are annihilated by all second Euler derivatives. Transporting these derivatives to the variables $\xb$ gives commuting operators $\LL_{ij}$ with integral coefficients, covariant under the lift with the factor $p^2$: $\LL_{ij}(\lambda\,h(\Sb))=p^2\lambda\,(\LL_{ij}h)(\Sb)$ (Lemma~\ref{lem:hessian-covariance}). An integral division then shows that $\EE_p=p^2\sum_{i\le j}\KK_{ij}\LL_{ij}$ with operators $\KK_{ij}$ of norm at most one (Proposition~\ref{prop:factorization}).

The fourth step brings in the truncation, which the digit operator does not preserve: $\PP_p(\Fc_M)=\Fc_{pM}+O_M$, where $O_M$ collects the indices $p\nb+\ab$ with $|\nb|<M$ and $|p\nb+\ab|\ge pM$. A count of carries gives $O_M\in p^{c(\vp(M)+1)}\Zp[\xb]$ (Lemma~\ref{lem:overflow-valuation}). Since $c\ge2$, this is at least the precision required by one step of the resulting recurrence $\Xi_{pM}=p^2\MM(\Xi_M)-\LL O_M$ for the Hessians $\Xi_M=\LL\Fc_M$ of the truncations, in which $\MM$ is an operator of norm at most one (Proposition~\ref{prop:propagation}).

Corollary~\ref{thm:BV} follows by specializing all variables to one. The hypercubic and simplicial families correspond to $d=1$; the hyperoctahedral family requires $d=n$ variables, weight list $(2)$, and the specialization $x_1=\dots=x_n=z$. This is why Theorem~\ref{thm:main} is proved for total-degree truncations in several variables: the specialization of a total-degree truncation is the truncation of the specialization.

Several ingredients have classical antecedents, which are credited where they occur. Dwork's formal congruences theorem and its extensions~\cite{DworkIV,KR,DRR} derive congruences for the lift $\xb\mapsto\xb^p$ from congruences between quotients of coefficients; the first step replaces those congruences by exact multipliers whose derivatives also control the logarithmic columns (Remark~\ref{rem:jets-history}). The analytic unit factor is an expansion of Morita's $p$-adic gamma function, and its divisibility for $p\ge5$ rests on Wolstenholme's congruences (Remark~\ref{rem:Morita}). The carry count of the fourth step is Legendre's formula in the form of Kummer's theorem on carries (Lemma~\ref{lem:overflow-valuation}).

\subsection{Organization}\label{subsec:organization}
Section~\ref{sec:coordinates} proves the integrality of the canonical coordinates, constructs the lift, and fixes the two topologies in use: formal convergence by total degree and convergence in the Gauss norm. Section~\ref{sec:unit-interpolation} constructs the restricted analytic logarithm of factorial units, including the exceptional prime $3$. Section~\ref{sec:digit-multipliers} proves the first-jet interpolation. Section~\ref{sec:hessian} constructs the canonical Hessian. Section~\ref{sec:error} proves the integral factorization of the digit error. Section~\ref{sec:overflow} treats the boundary terms, and Section~\ref{sec:induction} proves Theorem~\ref{thm:main}. Section~\ref{sec:applications} proves Corollary~\ref{thm:BV}, Section~\ref{sec:scope} proves Proposition~\ref{thm:sharp} and compares the results with the modular case, and Section~\ref{sec:conclusions} records the scope of the result and possible extensions.

The only external input in the proof of Theorem~\ref{thm:main} is the integrality criterion~\cite[Theorem~1(i)]{Delaygue}. Earlier results that coincide with intermediate statements, or contain special cases of them, are recorded next to those statements, in particular in Remarks~\ref{rem:integrality-priority}, \ref{rem:Morita}, \ref{rem:jets-history}, \ref{rem:q-priority} and~\ref{rem:Lucas}. Numbered references to~\cite{BV}, \cite{KRDuke}, \cite{LianYau}, \cite{Delaygue}, \cite{KR}, \cite{BeukersModular} and~\cite{LR} follow the arXiv versions 2105.14841v3, 0907.2577v2, hep-th/9507151v1, 1108.4352v1, 0804.3049v3, 2403.03301v3 and 1403.5232v2 respectively.

\subsection{Notation}\label{subsec:notation}
The principal symbols are collected in the following table; their definitions, domains and constructions are given in the indicated sections.
{\small
\renewcommand{\arraystretch}{1.12}
\setlength{\LTpre}{6pt}\setlength{\LTpost}{6pt}
\begin{longtable}{@{}>{\raggedright\arraybackslash}p{0.30\textwidth}>{\raggedright\arraybackslash}p{0.66\textwidth}@{}}
\toprule
Symbol & Meaning\\
\midrule
\endfirsthead
\toprule
Symbol & Meaning\\
\midrule
\endhead
\bottomrule
\endfoot
\bottomrule
\endlastfoot
$d$; $r$; $m_\nu$; $c$ & number of variables; number of weights; weights; $c=\sum_\nu m_\nu$\\
$A(\nb)$, $B_i(\nb)$; $\Fc$, $\Bc_i$, $\Fc_N$ & coefficients~\eqref{eq:A}, \eqref{eq:B}; series and truncations~\eqref{eq:series}\\
$Q_i=x_iE_i$; $\Sb$; $\lambda$ & canonical coordinates; canonical lift; period quotient~\eqref{eq:Sigma}\\
$\xt=(\tilde x_1,\dots,\tilde x_d)$ & variables of the canonical coordinates (Lemma~\ref{lem:inversion})\\
$V_i$, $W_i$ & $\Sigma_i=x_i^pV_i$ and $W_i=\log V_i$ (Lemma~\ref{lem:lift})\\
$R$, $\ideal$, $\norm{\cdot}$ & $\Zp[[\xb]]$, its ideal $(x_1,\dots,x_d)$, the Gauss norm\\
$C\langle\Xb\rangle$ & restricted power series in $\Xb$ over $C\in\{\Zp,R\}$\\
$H_k$, $H^{(p)}_k$, $\eta_j$ & harmonic numbers; their prime-to-$p$ parts; $\eta_j=\sum_{l=1}^{p-1}l^{-j}$\\
$\Pw_j$; $\gu$; $\gbal$; $U_p$ & power-sum polynomials; unit logarithm~\eqref{eq:gp}; balanced logarithm and unit~\eqref{eq:balanced-log}\\
$\Dig$; $\Pi_{\ab}$; $\Ac_{\ab}$ & digit vectors $\{0,\dots,p-1\}^d$; digit ratio and digit multiplier~\eqref{eq:Ra}\\
$\theta_i$; $\dq_i$; $\nabla_i$; $\LL_{ij}$ & $x_i\partial/\partial x_i$; canonical derivations; conjugated operators; Hessian~\eqref{eq:hessian}\\
$\Jm$; $\omega_i$; $\Yc_i$ & logarithmic Jacobian; $\theta_i\Fc/\Fc$; logarithmic columns $\Fc\log x_i+\Bc_i$\\
$\Op_\Theta$; $\Phi$, $\Lambda$, $\Psi$ & operator of a symbol (Definition~\ref{def:Op}); digit, lift and error symbols\\
$\PP_p$, $\EE_p$; $\KK_{ij}$, $\KK$, $\MM$ & digit and error operators; operators of Propositions~\ref{prop:factorization} and~\ref{prop:propagation}\\
$O_M$; $\Xi_M$ & boundary term~\eqref{eq:overflow-polynomial}; Hessian $\LL\Fc_M$ of a truncation\\
$f$, $b$, $Q$, $S$, $f_N$; $\mathfrak a_k$, $\mathfrak b_k$ & one-variable specializations and their coefficients (Section~\ref{subsec:specialization})\\
$g$, $n$, $\mu$ & Laurent polynomial~\eqref{eq:Laurent-families}, its number of variables, and $\mu\in\{2,n+1\}$\\
$F$, $G$, $q$, $t^\sigma$ & period, logarithmic part, coordinate and lift in the parameter $t$\\
$\hw^{(1)}$, $\hw^{(2)}$; $\Rord$ & Hasse--Witt polynomials~\eqref{eq:HW-one}--\eqref{eq:HW-two}; completed ordinary ring~\eqref{eq:Rord-intro}\\
\end{longtable}}
Morita's $p$-adic gamma function $\Gamma_p$ appears only in Remark~\ref{rem:Morita} and is unrelated to the lattice $\Gamma$ of Section~\ref{subsec:geometry}. The calligraphic letters $\Fc$, $\Bc$, $\Yc$, $\Ac$ refer to the multivariable factorial data; the letters $f$, $b$, $Q$, $S$, written without index, refer to their specialization in the parameter $z$; and $F$, $G$, $q$, $t^\sigma$ refer to the geometric parameter $t$, with $z=t^\mu$. The letter $n$ without index denotes the number of Laurent variables, and $d$ the number of factorial variables; these are different in the hypercubic and simplicial cases. Boldface letters denote vectors or tuples, and the same letter in italic with a subscript denotes a component: $\nb=(n_1,\dots,n_d)$, $\ab=(a_1,\dots,a_d)$, $\Sb=(\Sigma_1,\dots,\Sigma_d)$. Summation and product indices are bound to the formula in which they occur.

\section{Integral canonical coordinates and the two topologies}\label{sec:coordinates}

The preliminaries are collected first: elementary $p$-adic estimates, the integrality of the canonical coordinates, the construction and shape of the canonical lift, and the normed rings in which the later operator estimates take place. Two notions of convergence are used throughout and must be kept apart: \emph{formal} convergence, in which each coefficient of a power series is determined by finitely many terms, and convergence in the \emph{Gauss norm}, which is uniform in all coefficients.

\subsection{Elementary \texorpdfstring{$p$}{p}-adic estimates}\label{subsec:padic}
The following standard facts are used repeatedly; see, for example,~\cite{Robert}. Throughout this subsection, $C$ is a commutative unital $\Zp$-algebra that is $p$-torsion free and $p$-adically complete and separated, such as $\Zp$, $\Zp[[\xb]]$ or the rings of restricted series of Section~\ref{subsec:norms}. The scalar action specifies the fractions whose scalar coefficients lie in $\Zp$; $p$-torsion freeness also allows calculations in $C[1/p]$. Commutativity is required for the exponential product identities below.

\begin{lemma}\label{lem:padic}
Let $p$ be a prime, let $C$ satisfy the preceding assumptions, and let $k\ge1$ be an integer.
\begin{enumerate}
\item[(a)] $\vp(k!)\le(k-1)/(p-1)$ and $\vp(k)\le\log_pk$.
\item[(b)] Let $p$ be odd, let $e\ge1$ be an integer, and let $y\in p^eC$ and $w\in1+p^eC$. The series
\[
 \exp(y)=\sum_{k\ge0}\frac{y^k}{k!},\qquad \log(w)=\sum_{k\ge1}\frac{(-1)^{k+1}(w-1)^k}{k}
\]
converge $p$-adically in $C$, with $\exp(y)\in1+p^eC$ and $\log(w)\in p^eC$. Moreover $\log(\exp(y))=y$, $\exp(\log(w))=w$, $\exp(y+y')=\exp(y)\exp(y')$ and $\log(ww')=\log(w)+\log(w')$ for $y,y'\in pC$ and $w,w'\in1+pC$.
\end{enumerate}
\end{lemma}
\begin{proof}
(a) Write $k=\sum_{i\ge0}k_ip^i$ with digits $0\le k_i<p$. For $j\ge1$ one has $\lfloor k/p^j\rfloor=\sum_{i\ge j}k_ip^{i-j}$, because the omitted part $\sum_{i<j}k_ip^{i-j}$ lies in $[0,1)$. Legendre's formula~\cite{Legendre} $\vp(k!)=\sum_{j\ge1}\lfloor k/p^j\rfloor$ and an exchange of the two finite sums give
\[
 \vp(k!)=\sum_{j\ge1}\sum_{i\ge j}k_ip^{i-j}=\sum_{i\ge1}k_i\sum_{j=1}^{i}p^{i-j}=\sum_{i\ge1}k_i\,\frac{p^i-1}{p-1}=\frac{k-\sum_{i\ge0}k_i}{p-1}.
\]
Since $k\ge1$, some digit is nonzero, so $\sum_ik_i\ge1$ and $\vp(k!)\le(k-1)/(p-1)$. For the second bound, $p^{\vp(k)}$ divides $k$, so $p^{\vp(k)}\le k$; taking $\log_p$ gives $\vp(k)\le\log_pk$.

(b) Write $y=p^ey_0$ and $w-1=p^ew_0$ with $y_0,w_0\in C$. For $k\ge1$, part~(a) and $p\ge3$ give $\vp(k!)\le(k-1)/2$ and $\vp(k)\le\log_3k$, hence
\begin{align*}
 \vp\Bigl(\frac{p^{ek}}{k!}\Bigr)&\ge ek-\frac{k-1}{2}=e+\Bigl(e-\frac12\Bigr)(k-1)\ge e,\\
 \vp\Bigl(\frac{p^{ek}}{k}\Bigr)&\ge ek-\log_3k=e+e(k-1)-\log_3k\ge e,
\end{align*}
where the last inequality uses $e\ge1$ and $3^{k-1}\ge k$, that is, $k-1\ge\log_3k$. Both lower bounds tend to infinity with $k$, since $(e-\frac12)(k-1)\to\infty$ and $e(k-1)-\log_3k\ge(k-1)-\log_3k\to\infty$. Hence $y^k/k!=(p^{ek}/k!)y_0^k$ and $(w-1)^k/k=(p^{ek}/k)w_0^k$ lie in $p^eC$ for $k\ge1$ and tend to zero $p$-adically. Since $C$ is $p$-adically complete and separated, both series converge; their terms of index $k\ge1$ lie in the closed subgroup $p^eC$, so $\exp(y)\in1+p^eC$ and $\log(w)\in p^eC$. In the following rearrangements a family of elements of $C$ is \emph{summable} if, for every integer $a\ge0$, only finitely many of its terms lie outside $p^aC$. Its partial sums along any exhaustion by finite subfamilies then have a unique limit by completeness and separatedness, and grouping its terms into subfamilies, each summed first, preserves that limit.

\emph{The product formula.} Let $y,y'\in pC$ and write $y=py_0$, $y'=py'_0$. For every integer $i\ge0$, part~(a) gives $\vp(i!)\le i/2$, so $\vp(p^i/i!)\ge i/2$ (for $i=0$ both sides are $0$). Hence
\[
 \frac{y^i(y')^j}{i!\,j!}=\frac{p^i}{i!}\cdot\frac{p^j}{j!}\cdot y_0^i(y'_0)^j,\qquad \vp\Bigl(\frac{p^i}{i!}\cdot\frac{p^j}{j!}\Bigr)\ge\frac{i+j}2 ,
\]
so the double family $\bigl(y^i(y')^j/(i!j!)\bigr)_{i,j\ge0}$ is summable: only the finitely many pairs with $i+j<2a$ can lie outside $p^aC$. Summing first over $i$ and then over $j$ gives the product $\exp(y)\exp(y')$; summing first over the pairs with $i+j=l$ and then over $l$, and using the binomial theorem in the commutative ring $C$, gives
\[
 \exp(y)\exp(y')
 =\sum_{l\ge0}\sum_{i+j=l}\frac{y^i(y')^j}{i!j!}
 =\sum_{l\ge0}\frac1{l!}\sum_{i+j=l}\binom{l}{i}y^i(y')^j
 =\sum_{l\ge0}\frac{(y+y')^l}{l!}
 =\exp(y+y').
\]

\emph{The identity $\exp(\log(w))=w$.} Let $w\in1+pC$ and write $w-1=pw_0$. Substituting the series $\log(w)$ into each power $\log(w)^k$ of the exponential series and expanding the product gives the family
\[
 \frac1{k!}\prod_{i=1}^{k}
       \frac{(-1)^{j_i+1}(w-1)^{j_i}}{j_i}
 =\frac1{k!}\prod_{i=1}^{k}\frac{(-1)^{j_i+1}p^{j_i}}{j_i}\cdot w_0^{\,j_1+\dots+j_k}
 \qquad(k\ge0,\ j_1,\dots,j_k\ge1),
\]
whose term with $k=0$ is one. For $k\ge1$, part~(a) gives $\vp(1/k!)\ge-(k-1)/2$ and $\vp(p^{j}/j)\ge j-\log_3j$, so the scalar coefficient has valuation at least
\[
 \sum_{i=1}^k(j_i-\log_3j_i)-\frac{k-1}{2}
 =\frac12+\sum_{i=1}^k
          \Bigl(j_i-\log_3j_i-\frac12\Bigr).
\]
The real function $y\mapsto y-\log_3y$ has derivative $1-1/(y\ln3)>0$ for $y\ge1$, because $\ln3>1$, and its value at $y=1$ is $1$. Hence every summand $j_i-\log_3j_i-\frac12$ is at least $\frac12$, and it tends to infinity with $j_i$. If the displayed valuation is below an integer $a$, then $k/2<a$ and every $j_i$ lies in the finite set $\{j\ge1:j-\log_3j<a+1\}$; so the family is summable, and it may be regrouped according to the total exponent $m=j_1+\dots+j_k$. For each $m$ the subfamily with $j_1+\dots+j_k=m$ is finite, since $1\le k\le m$, and its sum is $\mathfrak e_m\,(w-1)^m$, where $\mathfrak e_m\in\Q$ is the coefficient of $T^m$ in the formal series
\[
 \mathfrak e(T)=\exp\bigl(\log(1+T)\bigr)=\sum_{k\ge0}\frac1{k!}\Bigl(\sum_{j\ge1}\frac{(-1)^{j+1}T^j}{j}\Bigr)^k\in\Q[[T]],
\]
because the formal expansion of $\mathfrak e(T)$ produces exactly the same products with $T$ in place of $w-1$. In $\Q[[T]]$ the series $\mathfrak l(T)=\log(1+T)$ satisfies $\mathfrak l'(T)=\sum_{j\ge1}(-T)^{j-1}=(1+T)^{-1}$, so the chain rule for formal series gives $\mathfrak e'(T)=\mathfrak e(T)\,\mathfrak l'(T)=\mathfrak e(T)/(1+T)$. Therefore
\[
 \frac{d}{dT}\Bigl(\frac{\mathfrak e(T)}{1+T}\Bigr)=\frac{\mathfrak e'(T)(1+T)-\mathfrak e(T)}{(1+T)^2}=0 ,
\]
and since $\Q$ has characteristic zero, $\mathfrak e(T)/(1+T)$ equals its constant term $\mathfrak e(0)=1$. Thus $\mathfrak e(T)=1+T$, that is, $\mathfrak e_0=\mathfrak e_1=1$ and $\mathfrak e_m=0$ for $m\ge2$, and the regrouped family sums to $1+(w-1)=w$. This proves $\exp(\log(w))=w$.

\emph{Injectivity of the exponential on $pC$.} Let $z\in pC$ and write $z=pz_0$. Then
\[
 \exp(z)-1=z\,(1+\mathfrak s_z),\qquad \mathfrak s_z=\sum_{j\ge2}\frac{z^{j-1}}{j!}=\sum_{j\ge2}\frac{p^{j-1}}{j!}\,z_0^{j-1}.
\]
By part~(a), $\vp(p^{j-1}/j!)\ge(j-1)-(j-1)/2=(j-1)/2>0$; this valuation is an integer, hence at least one, and it tends to infinity with $j$. So the series $\mathfrak s_z$ converges and lies in $pC$, and $1+\mathfrak s_z$ is a unit of $C$ with inverse $\sum_{l\ge0}(-\mathfrak s_z)^l$. Consequently $\exp(z)=1$ implies $z=0$. If $z,z'\in pC$ and $\exp(z)=\exp(z')$, then the product formula gives $\exp(z-z')\exp(z')=\exp(z')$; multiplying by $\exp(-z')$ and using $\exp(z')\exp(-z')=\exp(0)=1$ gives $\exp(z-z')=1$, hence $z=z'$.

\emph{The identities $\log(\exp(y))=y$ and $\log(ww')=\log(w)+\log(w')$.} Let $y\in pC$ and put $w=\exp(y)\in1+pC$. By the identity just proved, $\exp(\log(w))=w=\exp(y)$, and both $\log(w)$ and $y$ lie in $pC$; injectivity gives $\log(\exp(y))=y$. Finally, for $w,w'\in1+pC$ the product formula and $\exp\circ\log=\mathrm{id}$ give
\[
 \exp\bigl(\log(w)+\log(w')\bigr)=\exp(\log(w))\exp(\log(w'))=ww'
 =\exp\bigl(\log(ww')\bigr),
\]
and $ww'\in1+pC$. Both arguments of the exponential belong to $pC$, so injectivity gives $\log(ww')=\log(w)+\log(w')$. This proves all four identities.
\end{proof}

\subsection{The integrality input}\label{subsec:integrality}
The integrality of the canonical coordinates is an application of a published criterion, which is recalled in the form needed. Let $\boldsymbol\xi=(\boldsymbol\xi_1,\dots,\boldsymbol\xi_{r_1})$ and $\boldsymbol\zeta=(\boldsymbol\zeta_1,\dots,\boldsymbol\zeta_{r_2})$ be two lists of nonzero vectors of $\N^d$ that are disjoint, in the sense that no vector occurs in both. For $\nb\in\N^d$ and $1\le i\le d$ put
\[
 A_{\boldsymbol\xi,\boldsymbol\zeta}(\nb)=\frac{\prod_{\nu}(\boldsymbol\xi_\nu\cdot\nb)!}{\prod_{\iota}(\boldsymbol\zeta_\iota\cdot\nb)!},\qquad
 B_{\boldsymbol\xi,\boldsymbol\zeta,i}(\nb)=A_{\boldsymbol\xi,\boldsymbol\zeta}(\nb)\Bigl(\sum_{\nu}\xi_{\nu,i}H_{\boldsymbol\xi_\nu\cdot\nb}-\sum_{\iota}\zeta_{\iota,i}H_{\boldsymbol\zeta_\iota\cdot\nb}\Bigr),
\]
where $\xi_{\nu,i}$ and $\zeta_{\iota,i}$ are the $i$-th components, and define the \emph{Landau function} on $\mathbb R^d$, named after Landau's criterion for the integrality of factorial ratios~\cite{Landau}, by
\[
 \operatorname{Lan}_{\boldsymbol\xi,\boldsymbol\zeta}(\wb)=\sum_{\nu}\lfloor\boldsymbol\xi_\nu\cdot\wb\rfloor-\sum_{\iota}\lfloor\boldsymbol\zeta_\iota\cdot\wb\rfloor .
\]
Delaygue's criterion~\cite[Theorem~1(i)]{Delaygue} states: \emph{if $\sum_\nu\boldsymbol\xi_\nu=\sum_\iota\boldsymbol\zeta_\iota$, if all $A_{\boldsymbol\xi,\boldsymbol\zeta}(\nb)$ are integers, and if $\operatorname{Lan}_{\boldsymbol\xi,\boldsymbol\zeta}(\wb)\ge1$ for every $\wb\in[0,1)^d$ such that $\boldsymbol\xi_\nu\cdot\wb\ge1$ for some $\nu$ or $\boldsymbol\zeta_\iota\cdot\wb\ge1$ for some $\iota$, then}
\begin{equation}\label{eq:Delaygue}
 x_i\exp\Bigl(\frac{\sum_{\nb}B_{\boldsymbol\xi,\boldsymbol\zeta,i}(\nb)\xb^{\nb}}{\sum_{\nb}A_{\boldsymbol\xi,\boldsymbol\zeta}(\nb)\xb^{\nb}}\Bigr)\in x_i\,\Z[[\xb]]\qquad(1\le i\le d).
\end{equation}
Only this sufficient direction is used.

\begin{proposition}[Integrality of the canonical coordinates]\label{prop:integrality}
The numbers $A(\nb)$ of~\eqref{eq:A} are integers, and the coordinates~\eqref{eq:coordinates} satisfy
\[
 E_i:=Q_i/x_i\in1+(\xb)\Z[[\xb]]\qquad(1\le i\le d).
\]
\end{proposition}
\begin{proof}
Let $\nb\in\N^d$. Since $\sum_\nu m_\nu=c$, one has $(|\nb|!)^{c}=\prod_\nu(|\nb|!)^{m_\nu}$; multiplying the numerator and the denominator of~\eqref{eq:A} by this number gives
\begin{equation}\label{eq:integer-factorization}
 A(\nb)=\prod_{\nu=1}^{r}\frac{(m_\nu|\nb|)!}{(|\nb|!)^{m_\nu}}\cdot\Bigl(\frac{|\nb|!}{n_1!\cdots n_d!}\Bigr)^{c}=\prod_{\nu=1}^{r}\binom{m_\nu|\nb|}{|\nb|,\ldots,|\nb|}\cdot\binom{|\nb|}{n_1,\ldots,n_d}^{c},
\end{equation}
where the first multinomial coefficient has $m_\nu$ lower entries equal to $|\nb|$. Multinomial coefficients are integers, so $A(\nb)\in\Z$.

Apply the criterion with numerator list $\boldsymbol\xi_\nu=m_\nu(1,\ldots,1)$, $1\le\nu\le r$, and with denominator list consisting of $c$ copies of each standard basis vector $\eb_1,\dots,\eb_d$. The lists are disjoint: for $d\ge2$ a vector $m_\nu(1,\dots,1)$ has more than one nonzero component, and for $d=1$ it is $(m_\nu)\ne(1)$ since $m_\nu\ge2$. Both lists have the same sum: $\sum_\nu\boldsymbol\xi_\nu=\bigl(\sum_\nu m_\nu\bigr)(1,\ldots,1)=c\,(1,\ldots,1)$ and $\sum_\iota\boldsymbol\zeta_\iota=c\,(\eb_1+\dots+\eb_d)=c\,(1,\ldots,1)$. Since $\boldsymbol\xi_\nu\cdot\nb=m_\nu|\nb|$ and $\eb_i\cdot\nb=n_i$, the ratio $A_{\boldsymbol\xi,\boldsymbol\zeta}(\nb)$ is $A(\nb)$, which is an integer. In the harmonic column of index $i$, each numerator vector contributes $m_\nu H_{m_\nu|\nb|}$, and among the denominator vectors only the $c$ copies of $\eb_i$ have nonzero $i$-th component, contributing $c\,H_{n_i}$ in total. Thus $B_{\boldsymbol\xi,\boldsymbol\zeta,i}(\nb)=B_i(\nb)$, and the series in~\eqref{eq:Delaygue} is $Q_i$.

It remains to check the condition on the Landau function. For $\wb\in[0,1)^d$ all floors $\lfloor\eb_i\cdot\wb\rfloor=\lfloor w_i\rfloor$ vanish, so
\[
 \operatorname{Lan}_{\boldsymbol\xi,\boldsymbol\zeta}(\wb)=\sum_{\nu=1}^{r}\bigl\lfloor m_\nu(w_1+\cdots+w_d)\bigr\rfloor,
\]
a sum of nonnegative integers. If some vector of either list has scalar product at least one with $\wb$, it is not a basis vector, because $w_i<1$; hence $m_\nu(w_1+\dots+w_d)\ge1$ for some $\nu$, and the corresponding summand is at least one. The criterion therefore gives $Q_i\in x_i\Z[[\xb]]$, and $E_i$ has constant term $\exp(0)=1$.
\end{proof}

\begin{remark}[Earlier integrality results]\label{rem:integrality-priority}
Proposition~\ref{prop:integrality} is an application of published results, and its special cases were obtained in the following order. For $d=1$, \eqref{eq:B} gives $B_1(k)=A(k)\sum_\nu m_\nu(H_{m_\nu k}-H_k)$, because $c=\sum_\nu m_\nu$; so $Q=Q_1$ is the classical canonical coordinate attached to the coefficients $A(k)=\prod_\nu(m_\nu k)!/(k!)^{m_\nu}$, which~\cite[Section~1.3, equations~(1.6)--(1.8)]{KRDuke} associates with the vector of weights $(m_1,\dots,m_r)$. As recorded there, Lian and Yau proved $Q\in z\Z[[z]]$ for $r=1$ and $m_1$ prime~\cite[Section~5, Theorem~5.5]{LianYau}, and Zudilin for equal weights $m_1=\dots=m_r$ that are a power of a prime~\cite[Theorem~3]{Zudilin}. For arbitrary weights and $d=1$ the integrality follows from~\cite[Theorem~1]{KRDuke}. Indeed, for $L\ge1$ put
\[
 \mathcal W_L(z)=\exp\Bigl(\frac{\sum_{k\ge1}H_{Lk}A(k)z^k}{\Fc(z)}\Bigr).
\]
Then $B_1(k)/A(k)=\sum_\nu m_\nu H_{m_\nu k}-cH_k$ gives
\[
 \frac{Q(z)}{z}=\exp\Bigl(\frac{\Bc_1(z)}{\Fc(z)}\Bigr)=\prod_{\nu=1}^{r}\mathcal W_{m_\nu}(z)^{m_\nu}\cdot\mathcal W_1(z)^{-c}.
\]
Each ratio $(mk)!/(k!)^m$ is the product, over the divisors of $m$, of the integer-valued factorial ratios of~\cite[equation~(1.3)]{KRDuke}, as noted in~\cite[Section~1.3, equations~(1.6)--(1.8)]{KRDuke}. So $\Fc(z)$ is the series built in~\cite[Theorem~1]{KRDuke} from the list of the divisors of $m_1,\dots,m_r$, whose largest entry is $\max_\nu m_\nu$. That theorem gives $\mathcal W_L\in1+z\Z[[z]]$ for $1\le L\le\max_\nu m_\nu$, hence for $L\in\{1,m_1,\dots,m_r\}$. In several variables, the integrality for balanced factorial ratios whose denominator vectors are all standard basis vectors, a class that includes Proposition~\ref{prop:integrality}, is contained in~\cite[Corollary~1]{KR}, as observed in~\cite{Delaygue}. These integrality results supply the coordinates, but do not by themselves establish the truncation congruence~\eqref{eq:main}.
\end{remark}

\subsection{Formal inversion and the canonical lift}\label{subsec:lift}
The canonical lift~\eqref{eq:Sigma} requires a compositional inverse with integral coefficients. The next three lemmas construct it, reduce $p$-th powers modulo $p$, and describe the shape of the lift.

\begin{lemma}[Formal inversion]\label{lem:inversion}
Let $\mathbb A$ be a commutative ring, and let $\Qb=(Q_1,\dots,Q_d)$ be a tuple of series $Q_i\in\mathbb A[[\xb]]$ such that $E_i:=Q_i/x_i$ lies in $1+(\xb)\mathbb A[[\xb]]$ for every $i$. Let $\xt=(\tilde x_1,\dots,\tilde x_d)$ be new variables. There is a unique $d$-tuple $\boldsymbol Z=(Z_1,\dots,Z_d)$ of series $Z_i\in(\xt)\mathbb A[[\xt]]$ such that $Q_i(\boldsymbol Z(\xt))=\tilde x_i$ for all $i$. It satisfies $Z_i\in\tilde x_i\bigl(1+(\xt)\mathbb A[[\xt]]\bigr)$ and $Z_i(\Qb(\xb))=x_i$.
\end{lemma}
\begin{proof}
Since $1-E_i\in(\xb)\mathbb A[[\xb]]$, its $j$-th power lies in $(\xb)^j\mathbb A[[\xb]]$, so the series $\widehat E_i=\sum_{j\ge0}(1-E_i)^j$ is well defined: each coefficient receives contributions from finitely many $j$. Multiplying by $E_i=1-(1-E_i)$ telescopes, $E_i\sum_{j=0}^{J}(1-E_i)^j=1-(1-E_i)^{J+1}$, so $E_i\widehat E_i=1$. For a tuple $\boldsymbol Z$ of series without constant term, the equation $Q_i(\boldsymbol Z)=\tilde x_i$ reads $Z_i\,E_i(\boldsymbol Z)=\tilde x_i$, that is,
\begin{equation}\label{eq:fixed-point}
 Z_i=\tilde x_i\,\widehat E_i(\boldsymbol Z)\qquad(1\le i\le d).
\end{equation}
If two tuples $\boldsymbol Z,\boldsymbol Z'$ without constant term are congruent modulo $(\xt)^k$ for some $k\ge1$, then $\widehat E_i(\boldsymbol Z)\equiv\widehat E_i(\boldsymbol Z')$ modulo $(\xt)^k$. Indeed, for every $\nb\in\N^d$ the telescoping identity
\[
 \boldsymbol Z^{\nb}-\boldsymbol Z'^{\nb}=\sum_{j=1}^{d}\Bigl(\prod_{l<j}Z_l'^{\,n_l}\Bigr)\bigl(Z_j^{n_j}-Z_j'^{\,n_j}\bigr)\Bigl(\prod_{l>j}Z_l^{n_l}\Bigr),\qquad Z_j^{n_j}-Z_j'^{\,n_j}=(Z_j-Z_j')\sum_{a+b=n_j-1}Z_j^aZ_j'^{\,b},
\]
shows that $\boldsymbol Z^{\nb}-\boldsymbol Z'^{\nb}$ lies in the ideal generated by the differences $Z_j-Z_j'\in(\xt)^k$, hence in $(\xt)^k$. Writing $\widehat E_i=\sum_{\nb}\hat e_{\nb}\xb^{\nb}$, the difference $\widehat E_i(\boldsymbol Z)-\widehat E_i(\boldsymbol Z')=\sum_{\nb}\hat e_{\nb}(\boldsymbol Z^{\nb}-\boldsymbol Z'^{\nb})$ is a formally convergent sum, because $\boldsymbol Z^{\nb},\boldsymbol Z'^{\nb}\in(\xt)^{|\nb|}$, of elements of $(\xt)^k$, and therefore lies in $(\xt)^k$. Consequently $\tilde x_i\widehat E_i(\boldsymbol Z)\equiv\tilde x_i\widehat E_i(\boldsymbol Z')$ modulo $(\xt)^{k+1}$.

Define $\boldsymbol Z^{(0)}=0$ and $Z^{(k+1)}_i=\tilde x_i\widehat E_i(\boldsymbol Z^{(k)})$. Then $\boldsymbol Z^{(1)}=\xt\equiv\boldsymbol Z^{(0)}$ modulo $(\xt)$, and by the previous paragraph and induction $\boldsymbol Z^{(k+1)}\equiv\boldsymbol Z^{(k)}$ modulo $(\xt)^{k+1}$ for all $k$. Thus every coefficient of fixed total degree eventually stabilizes. Define $\boldsymbol Z$ by these stabilized coefficients; no topology on $\mathbb A$ is required. Each coefficient of the right side of~\eqref{eq:fixed-point} depends on finitely many coefficients of its input, so passing to the stabilized coefficients proves~\eqref{eq:fixed-point}. This gives existence and the form $Z_i\in\tilde x_i(1+(\xt)\mathbb A[[\xt]])$. If $\boldsymbol Z$ and $\boldsymbol Z'$ both satisfy~\eqref{eq:fixed-point}, they are congruent modulo $(\xt)$, and the first paragraph shows inductively that they are congruent modulo $(\xt)^k$ for every $k$; hence $\boldsymbol Z=\boldsymbol Z'$.

Since $\boldsymbol Z$ has the same form as $\Qb$, with the roles of $\xb$ and $\xt$ exchanged, the existence part applied to $\boldsymbol Z$ gives a tuple $\Qb'$ of series in $\xb$ with $\boldsymbol Z(\Qb'(\xb))=\xb$. Substituting $\xt=\Qb'(\xb)$ in $\Qb(\boldsymbol Z(\xt))=\xt$ gives $\Qb(\xb)=\Qb'(\xb)$, so $\boldsymbol Z(\Qb(\xb))=\xb$.
\end{proof}

The tuple $\boldsymbol Z$ is denoted $\Qb^{-1}$, and $\xt$ are called the \emph{canonical variables}. For the canonical coordinates, Proposition~\ref{prop:integrality} allows $\mathbb A=\Z$.

\begin{lemma}[Frobenius congruence]\label{lem:frobenius}
For every prime $p$ and every $h\in\Zp[[\xb]]$, one has $h(\xb)^p\equiv h(\xb^p)\pmod{p\,\Zp[[\xb]]}$, where $\xb^p=(x_1^p,\dots,x_d^p)$.
\end{lemma}
\begin{proof}
For a polynomial $h=\sum_{j=1}^{k}h_j\xb^{\nb_j}$ with distinct exponents $\nb_j$, the multinomial theorem gives
\[
 h^p=\sum_{i_1+\dots+i_k=p}\frac{p!}{i_1!\cdots i_k!}\prod_{j=1}^{k}h_j^{i_j}\xb^{i_j\nb_j}.
\]
If every $i_j$ is smaller than $p$, the numerator $p!$ is divisible by $p$ and the denominator is not, so the coefficient $p!/(i_1!\cdots i_k!)$ is divisible by $p$. The remaining terms are those in which one $i_j$ equals $p$ and the others vanish; hence $h^p\equiv\sum_jh_j^p\xb^{p\nb_j}\pmod{p\,\Zp[\xb]}$. Since $\Zp/p\Zp=\Fp$ and $a^p=a$ for $a\in\Fp$, one has $h_j^p\equiv h_j\pmod p$, and therefore $h^p\equiv h(\xb^p)\pmod{p\,\Zp[\xb]}$. For a series $h$ and an integer $K\ge0$, let $h_{\le K}$ be the sum of the terms of total degree at most $K$. Then
\[
 h^p-h_{\le K}^p=(h-h_{\le K})\sum_{a+b=p-1}h^a\,h_{\le K}^b
\]
is a multiple of $h-h_{\le K}$, whose monomials have total degree greater than $K$; and every monomial of $h(\xb^p)-h_{\le K}(\xb^p)$ has total degree greater than $pK\ge K$. So in total degree at most $K$ the coefficients of $h^p-h(\xb^p)$ are those of $h_{\le K}^p-h_{\le K}(\xb^p)$, which lie in $p\,\Zp$ by the polynomial case. Since $K$ is arbitrary, $h^p-h(\xb^p)\in p\,\Zp[[\xb]]$.
\end{proof}

From now on $p$ is an odd prime, and
\[
 R=\Zp[[x_1,\ldots,x_d]],\qquad \ideal=(x_1,\ldots,x_d)R .
\]

\begin{lemma}[Shape of the lift]\label{lem:lift}
Let $\Qb=(Q_1,\dots,Q_d)$ be a tuple of elements of $R$ such that $E_i:=Q_i/x_i$ lies in $1+\ideal$ for every $i$, and put $\Sb=\Qb^{-1}(Q_1^p,\dots,Q_d^p)$. Then:
\begin{enumerate}
\item[(a)] $\Sb$ is the unique tuple of elements of $\ideal$ with $Q_i(\Sb)=Q_i^p$ for all $i$.
\item[(b)] $\Sigma_i=x_i^pV_i$ with $V_i=E_i^p/E_i(\Sb)\in1+p\,\ideal$; in particular $\Sigma_i\equiv x_i^p\pmod{pR}$.
\item[(c)] $W_i:=\log V_i$ converges in $R$, lies in $p\,\ideal$, and $\exp(W_i)=V_i$. For every $\nb\in\N^d$,
\begin{equation}\label{eq:Sigma-monomial}
 \Sb^{\nb}=\xb^{p\nb}\exp\Bigl(\sum_{i=1}^{d}n_iW_i\Bigr).
\end{equation}
\item[(d)] For the canonical coordinates~\eqref{eq:coordinates}, one has in $\Qp[[\xb]]$
\begin{equation}\label{eq:W-identity}
 W_i+\frac{\Bc_i}{\Fc}(\Sb)=p\,\frac{\Bc_i}{\Fc}\qquad(1\le i\le d).
\end{equation}
\end{enumerate}
\end{lemma}
\begin{proof}
(a) The tuple $(Q_1^p,\dots,Q_d^p)$ consists of elements of $\ideal$, so the substitution is defined and $\Qb(\Sb)=(Q_1^p,\dots,Q_d^p)$ by Lemma~\ref{lem:inversion}. If $\Sb'$ is another tuple of elements of $\ideal$ with $\Qb(\Sb')=(Q_1^p,\dots,Q_d^p)$, then substituting $\xb=\Sb'$ in the identity $\Qb^{-1}(\Qb(\xb))=\xb$ of Lemma~\ref{lem:inversion} gives $\Sb'=\Qb^{-1}(Q_1^p,\dots,Q_d^p)=\Sb$.

(b) Since $Q_i=x_iE_i$, the equation $Q_i(\Sb)=Q_i^p$ reads $\Sigma_i\,E_i(\Sb)=x_i^pE_i^p$. The series $E_i(\Sb)$ lies in $1+\ideal$, because $E_i\in1+\ideal$ and the components of $\Sb$ lie in $\ideal$; so it is a unit of $R$, and $\Sigma_i=x_i^p\,E_i^p/E_i(\Sb)=x_i^pV_i$. Both $E_i^p$ and $E_i(\Sb)^{-1}$ lie in $1+\ideal$, hence so does $V_i$. By Lemma~\ref{lem:frobenius}, $Q_i(\xb)^p\equiv Q_i(\xb^p)\pmod{pR}$ for every $i$. The series $\Qb^{-1}$ has coefficients in $\Zp$, so substituting tuples that are congruent modulo $p$ gives results that are congruent modulo $p$; hence
\[
 \Sb=\Qb^{-1}(Q_1^p,\dots,Q_d^p)\equiv\Qb^{-1}\bigl(\Qb(\xb^p)\bigr)=\xb^p\pmod{pR}.
\]
Thus $x_i^p(V_i-1)=\Sigma_i-x_i^p\in pR$. Multiplication by $x_i^p$ sends the coefficient of $\xb^{\nb}$ to that of $\xb^{\nb+p\eb_i}$, where $\eb_i$ is the $i$-th standard basis vector, without changing it, so $V_i-1\in pR$; as its constant term is zero, $V_i-1\in p\,\ideal$.

(c) By~(b), $V_i\in1+pR$. By Lemma~\ref{lem:padic}(b) with $C=R$, the logarithm converges, $W_i\in pR$ and $\exp(W_i)=V_i$. Each term $(-1)^{k+1}(V_i-1)^k/k$ is a series without constant term, so $W_i\in pR\cap\ideal=p\,\ideal$. Finally $\Sb^{\nb}=\prod_i(x_i^pV_i)^{n_i}=\xb^{p\nb}\prod_i\exp(W_i)^{n_i}$, and the product of exponentials is the exponential of the sum by Lemma~\ref{lem:padic}(b).

(d) Here $E_i=\exp(\Bc_i/\Fc)$ is a formal exponential in $\Qp[[\xb]]$ of a series without constant term. Substitution of $\Sb$ commutes with the formal exponential, so $E_i(\Sb)=\exp((\Bc_i/\Fc)(\Sb))$, and therefore $V_i=\exp\bigl(p\,\Bc_i/\Fc-(\Bc_i/\Fc)(\Sb)\bigr)$ as formal series. The series $\sum_{k\ge1}(-1)^{k+1}(V_i-1)^k/k$ converges both $p$-adically, to $W_i$, and formally. Indeed, $(V_i-1)^k\in\ideal^k$, so a coefficient of total degree $K$ receives no contribution from $k>K$; both limits therefore have, in each total degree, the coefficient of the same finite sum. In $\Q[[T]]$ one has $\log(\exp(T))=T$: the derivative of $\log(\exp(T))$ is $\exp(T)'/\exp(T)=1$ and its constant term is zero. Substituting the series $p\,\Bc_i/\Fc-(\Bc_i/\Fc)(\Sb)$, which has no constant term, for $T$ gives $W_i=\log V_i=p\,\Bc_i/\Fc-(\Bc_i/\Fc)(\Sb)$, which is~\eqref{eq:W-identity}. This argument does not assume that $\Bc_i/\Fc$ has finite Gauss norm.
\end{proof}

\subsection{Gauss norms and restricted series}\label{subsec:norms}
The operator estimates of Sections~\ref{sec:unit-interpolation}--\ref{sec:induction} are norm estimates in two families of complete rings, which are introduced now. For $h=\sum_{\nb}h_{\nb}\xb^{\nb}\in\Qp[[\xb]]$ put
\[
 \norm h=\sup_{\nb}|h_{\nb}|_p\in[0,+\infty].
\]
The series of finite norm form the $\Qp$-algebra $R[1/p]$, with unit ball $R$; the norm of every monomial is one, whatever its degree, so a series of finite norm need not have coefficients tending to zero. For $C\in\{\Zp,R\}$ and auxiliary variables $\Xb=(X_1,\dots,X_d)$, the ring of \emph{restricted series} is
\[
 C\langle\Xb\rangle=\Bigl\{\Theta=\sum_{\alpha\in\N^d}\tau_\alpha\Xb^\alpha:\ \tau_\alpha\in C,\ \norm{\tau_\alpha}\to0\text{ as }|\alpha|\to\infty\Bigr\},\qquad \norm\Theta=\max_\alpha\norm{\tau_\alpha},
\]
where $\norm{\tau}=|\tau|_p$ for $\tau\in\Zp$. For $C=\Zp$ these are Tate's restricted power series~\cite{Tate} with coefficients in $\Zp$; see also~\cite{Robert}. For an integer $e\ge0$, the notation $p^e(\Xb)^2C\langle\Xb\rangle$ stands for the set of restricted series all of whose coefficients lie in $p^eC$ and whose coefficients of total degree $0$ and $1$ vanish. Partial derivatives are written $\partial_{X_i}$, and $|\Xb|=X_1+\dots+X_d$. For a linear map $T$ between any of these normed modules, its operator norm is
\[
 \norm T=\sup_{h\ne0}\frac{\norm{Th}}{\norm h}.
\]
A bound $\norm T\le1$ means $\norm{Th}\le\norm h$ for every input $h$.

\begin{lemma}[Norm properties]\label{lem:norms}
The following statements hold.
\begin{enumerate}
\item[(a)] $R$ is complete for the Gauss norm, $R[1/p]$ is a Banach $\Qp$-algebra, and $\norm{hh'}\le\norm h\norm{h'}$ for $h,h'\in R[1/p]$. Multiplication by an element of $R$, the Euler derivations $x_i\partial/\partial x_i$, and substitution of a tuple of elements of $\ideal$ are maps $R\to R$ of norm at most one.
\item[(b)] $C\langle\Xb\rangle$ is a ring, complete for its norm, with $\norm{\Theta\Theta'}\le\norm\Theta\norm{\Theta'}$, and it is $p$-torsion free and $p$-adically complete and separated.
\item[(c)] Each $\partial_{X_i}$ is a derivation of $C\langle\Xb\rangle$ of norm at most one.
\item[(d)] For every $\boldsymbol y\in\Zp^d$, evaluation
$\Theta\mapsto\Theta(\boldsymbol y)=\sum_\alpha\tau_\alpha\boldsymbol y^\alpha$ is a ring homomorphism $C\langle\Xb\rangle\to C$ of norm at most one. In particular this applies to every nonnegative integer vector.
\item[(e)] For integers $l_1,\dots,l_d$ and $\mathfrak h\in\Zp\langle X\rangle$ in one variable, the series $\mathfrak h(l_1X_1+\dots+l_dX_d)$ and $\mathfrak h(X+1)$ are restricted, of norm at most $\norm{\mathfrak h}$. These substitutions are ring homomorphisms; their values at $\nb\in\N^d$ and at $k\in\N$ are $\mathfrak h(l_1n_1+\dots+l_dn_d)$ and $\mathfrak h(k+1)$; and, with $\mathfrak h'=d\mathfrak h/dX$,
\[
 \partial_{X_i}\bigl[\mathfrak h(l_1X_1+\dots+l_dX_d)\bigr]=l_i\,\mathfrak h'(l_1X_1+\dots+l_dX_d),\qquad \frac{d}{dX}\bigl[\mathfrak h(X+1)\bigr]=\mathfrak h'(X+1).
\]
\end{enumerate}
\end{lemma}
\begin{proof}
(a) A sequence in $R$ that is Cauchy for the Gauss norm is Cauchy in each coefficient, uniformly. Completeness of $\Zp$ gives coefficient limits in $\Zp$, and the uniform Cauchy estimate passes to those limits, proving convergence in norm. A Cauchy sequence in $R[1/p]$ is bounded: its tail is bounded by the ultrametric inequality, and its finite initial segment is bounded. Multiplication by a sufficiently large fixed power of $p$ puts the entire sequence in $R$, where the preceding argument applies. Hence $R[1/p]$ is complete. A coefficient of $hh'$ is a finite sum of products of coefficients, so the ultrametric inequality gives submultiplicativity. The Euler derivation multiplies the coefficient of $\xb^{\nb}$ by the integer $n_i$. If $y_1,\dots,y_d\in\ideal$, each coefficient of $h(y_1,\dots,y_d)=\sum_{\nb}h_{\nb}\,y_1^{n_1}\cdots y_d^{n_d}$ is a finite sum of terms $h_{\nb}$ times an element of $\Zp$, because $y_1^{n_1}\cdots y_d^{n_d}$ has integral coefficients and lies in $\ideal^{|\nb|}$; so its norm is at most $\norm h$.

(b) Let $\Theta=\sum_\alpha\tau_\alpha\Xb^\alpha$ and $\Theta'=\sum_\alpha\tau'_\alpha\Xb^\alpha$. The coefficient of $\Xb^{\alpha}$ in the product is the finite sum $\sum_{\alpha'+\alpha''=\alpha}\tau_{\alpha'}\tau'_{\alpha''}$, of norm at most $\norm\Theta\norm{\Theta'}$. In each term $|\alpha'|\ge|\alpha|/2$ or $|\alpha''|\ge|\alpha|/2$, so the norm of this coefficient is at most
\[
 \max\Bigl(\norm{\Theta'}\sup_{|\alpha'|\ge|\alpha|/2}\norm{\tau_{\alpha'}},\ \norm{\Theta}\sup_{|\alpha''|\ge|\alpha|/2}\norm{\tau'_{\alpha''}}\Bigr),
\]
which tends to zero as $|\alpha|\to\infty$. The norm takes its values in $\{0\}\cup\{p^{-e}:e\ge0\}$, and $\norm{\Theta}\le p^{-e}$ if and only if $\Theta\in p^eC\langle\Xb\rangle$; so the norm topology is the $p$-adic topology, and $C\langle\Xb\rangle$ is $p$-torsion free and separated because $C$ is. Let $(\Theta_k)$ be a Cauchy sequence. Its coefficients converge in $C$, uniformly in $\alpha$, to the coefficients of a series $\Theta_\infty$. Given $e\ge0$, choose $k$ with $\norm{\Theta_l-\Theta_k}\le p^{-e}$ for all $l\ge k$, and then $K$ such that the coefficients of $\Theta_k$ of degree greater than $K$ have norm at most $p^{-e}$; the same bound then holds for those of $\Theta_\infty$. Hence $\Theta_\infty$ is restricted and is the limit of the sequence.

(c) The coefficient of $\Xb^{\alpha}$ in $\partial_{X_i}\Theta$ is $(\alpha_i+1)\tau_{\alpha+\eb_i}$, where $\eb_i$ is the $i$-th standard basis vector. Since $|\alpha_i+1|_p\le1$, its norm is at most $\norm{\tau_{\alpha+\eb_i}}$, giving both the operator-norm bound and decay of the differentiated coefficients. The Leibniz rule $\partial_{X_i}(\Theta\Theta')=(\partial_{X_i}\Theta)\Theta'+\Theta\,\partial_{X_i}\Theta'$ holds for polynomials. For general $\Theta,\Theta'$ let $\Theta_K,\Theta'_K$ be their truncations to total degree at most $K$; then $\norm{\Theta-\Theta_K}\to0$ and $\norm{\Theta'-\Theta'_K}\to0$, because the coefficients tend to zero. By~(b),
\begin{align*}
 \norm{\Theta\Theta'-\Theta_K\Theta'_K}&=\norm{(\Theta-\Theta_K)\Theta'+\Theta_K(\Theta'-\Theta'_K)}\\
 &\le\max\bigl(\norm{\Theta-\Theta_K}\norm{\Theta'},\ \norm{\Theta_K}\norm{\Theta'-\Theta'_K}\bigr)\longrightarrow0,
\end{align*}
and $\partial_{X_i}$ has norm at most one; so both sides of the Leibniz rule for $\Theta_K,\Theta'_K$ converge to the corresponding sides for $\Theta,\Theta'$.

(d) For $\boldsymbol y\in\Zp^d$, the factors $\boldsymbol y^\alpha$ belong to $\Zp$ and have norm at most one. The family $\tau_\alpha\boldsymbol y^\alpha$ therefore tends to zero as $|\alpha|\to\infty$, and only finitely many multi-indices have bounded total degree. Its sum converges in $C$ with norm at most $\norm\Theta$. Evaluation is multiplicative on polynomials and extends to a ring homomorphism by continuity. In particular, the evaluations in~(e) are defined even when some $l_i$ are negative.

(e) If $\mathfrak h=\sum_ky_kX^k$ with $y_k\in\Zp$, then $y_k(l_1X_1+\dots+l_dX_d)^k$ is a homogeneous polynomial of degree $k$ with coefficients in $y_k\Z$, and $y_k(X+1)^k$ is a polynomial of degree $k$ with coefficients in $y_k\Z$. Since $|y_k|_p\to0$, the sums over $k$ converge in norm to restricted series of norm at most $\norm{\mathfrak h}$. Let $\mathfrak h_K=\sum_{k=0}^Ky_kX^k$ and write $\boldsymbol l\cdot\Xb=l_1X_1+\dots+l_dX_d$. For every $K$, polynomial differentiation gives
$\partial_{X_i}[\mathfrak h_K(\boldsymbol l\cdot\Xb)]=l_i\mathfrak h_K'(\boldsymbol l\cdot\Xb)$ and
$(\mathfrak h_K(X+1))'=\mathfrak h_K'(X+1)$.
The tails $\mathfrak h-\mathfrak h_K$ have norm at most $\sup_{k>K}|y_k|_p\to0$; by~(c) the derivative tails have the same bound, and the two substitutions just constructed do not increase these norms. Passing to the norm limits proves both chain rules. The two substitutions are additive and multiplicative on polynomials, and they do not increase norms; the approximation argument of~(c), with the estimate for $\norm{\Theta\Theta'-\Theta_K\Theta'_K}$ given there, shows that they are multiplicative on all of $\Zp\langle X\rangle$, so they are ring homomorphisms. For the values, evaluation at $\nb$ is a ring homomorphism of norm at most one by~(d), and it sends $\mathfrak h_K(l_1X_1+\dots+l_dX_d)$ to $\mathfrak h_K(l_1n_1+\dots+l_dn_d)$; as $K\to\infty$ the left side tends to the value of $\mathfrak h(l_1X_1+\dots+l_dX_d)$ at $\nb$, and the right side tends to $\mathfrak h(l_1n_1+\dots+l_dn_d)$ by~(d) in one variable. The value of $\mathfrak h(X+1)$ at $k$ is treated in the same way.
\end{proof}

The series $\Bc_i$ do not belong to $R[1/p]$ in general. This is the reason for treating the logarithmic columns coefficient by coefficient in Section~\ref{sec:error}.

\begin{example}[An unbounded logarithmic column]\label{ex:unbounded}
Let $d=1$, $r=1$ and $m_1=2$, so that $c=2$, $A(k)=(2k)!/(k!)^2=\binom{2k}{k}$ and, by~\eqref{eq:B},
\[
 B_1(k)=\binom{2k}{k}\bigl(2H_{2k}-2H_k\bigr)=2\binom{2k}{k}\sum_{j=k+1}^{2k}\frac1j .
\]
For every odd prime $p$ and every $s\ge1$,
\[
 \vp\bigl(B_1(p^s)\bigr)=-s .
\]
Indeed, by Legendre's formula $\vp\binom{2p^s}{p^s}=\sum_{j\ge1}\bigl(\lfloor2p^s/p^j\rfloor-2\lfloor p^s/p^j\rfloor\bigr)$. For $1\le j\le s$ both floors are integers, $2p^{s-j}$ and $p^{s-j}$, and the summand vanishes; for $j>s$ one has $2p^{s-j}\le2/p<1$, so both floors vanish. Hence $\binom{2p^s}{p^s}$ is a $p$-adic unit. In the sum $\sum_{j=p^s+1}^{2p^s}j^{-1}$ the term $j=2p^s$ has valuation $-s$, since $p$ is odd. Every other index satisfies $p^s<j<2p^s$; if $\vp(j)\ge s$, then $j$ would be a multiple of $p^s$ strictly between $p^s$ and $2p^s$, which does not exist, so $\vp(j)\le s-1$ and $\vp(1/j)\ge1-s$. By the ultrametric inequality, with one term of valuation exactly $-s$ and all others of valuation at least $1-s$, the sum has valuation exactly $-s$. Since $\vp(2)=0$, $\vp(B_1(p^s))=-s$. As $s$ is arbitrary, the coefficients of $\Bc_1$ are unbounded, that is, $\norm{\Bc_1}=+\infty$.
\end{example}

\section{Restricted analytic interpolation of factorial units}\label{sec:unit-interpolation}

The first-jet interpolation of Section~\ref{sec:digit-multipliers} needs derivatives of the digit multipliers, not only their values at integers. The prime-to-$p$ part of a factorial is therefore interpolated by a restricted power series whose coefficients are controlled, so that it can be differentiated term by term. For an integer $k\ge0$ put
\[
 k!_p=\prod_{\substack{1\le l\le k\\ p\nmid l}}l,\qquad
 H^{(p)}_k=\sum_{\substack{1\le l\le k\\ p\nmid l}}\frac1l,
\]
with value $1$, respectively $0$, for $k=0$; and for $j\ge1$ put
\[
 \eta_j=\sum_{l=1}^{p-1}l^{-j}\in\Zp .
\]

\subsection{Power-sum polynomials}\label{subsec:power-sums}
The interpolation is built from the polynomials that sum $j$-th powers; only a bound for their denominators is needed.

\begin{lemma}[Power-sum polynomials]\label{lem:power-sums}
For every $j\ge1$ there is a unique polynomial $\Pw_j\in\Q[X]$ with $\Pw_j(k)=\sum_{b=0}^{k-1}b^j$ for all $k\in\N$. It satisfies
\[
 \Pw_j(X+1)-\Pw_j(X)=X^j,\qquad \Pw_j(0)=0,
\]
and every coefficient of $\Pw_j$ has $p$-adic valuation at least $-\lfloor\log_p(j+1)\rfloor$.
\end{lemma}
\begin{proof}
Let $\fall Xi=X(X-1)\cdots(X-i+1)$ be the falling factorial, with $\fall X0=1$, and let $\genfrac{\{}{\}}{0pt}{}{j}{i}$ denote the Stirling numbers of the second kind, which are the integers defined by $X^j=\sum_{i=0}^{j}\genfrac{\{}{\}}{0pt}{}{j}{i}\fall Xi$. Since
\[
 \fall{(X+1)}{i+1}-\fall X{i+1}=\fall Xi\bigl((X+1)-(X-i)\bigr)=(i+1)\fall Xi,
\]
the polynomial
\begin{equation}\label{eq:power-sum-stirling}
 \Pw_j(X)=\sum_{i=0}^{j}\genfrac{\{}{\}}{0pt}{}{j}{i}\frac{\fall X{i+1}}{i+1}
\end{equation}
satisfies $\Pw_j(X+1)-\Pw_j(X)=X^j$, and $\Pw_j(0)=0$ because $X$ divides $\fall X{i+1}$. Summing the difference equation over $X=0,\dots,k-1$ gives $\Pw_j(k)=\sum_{b=0}^{k-1}b^j$, and a polynomial is determined by its values on $\N$. The falling factorials have integer coefficients, and $1\le i+1\le j+1$ gives $\vp(i+1)\le\lfloor\log_p(j+1)\rfloor$ by Lemma~\ref{lem:padic}(a).
\end{proof}

\subsection{The unit logarithm}\label{subsec:unit-log}
The shape of the interpolating series is dictated by splitting a factorial into blocks of length $p$. For $k\in\N$, the integers in $[1,pk]$ prime to $p$ are the numbers $pb+l$ with $0\le b\le k-1$ and $1\le l\le p-1$, each obtained once; dividing the $k$ blocks by $(p-1)!=\prod_{l=1}^{p-1}l$ gives
\begin{equation}\label{eq:blocks}
 \frac{(pk)!_p}{((p-1)!)^k}=\prod_{b=0}^{k-1}\prod_{l=1}^{p-1}\frac{pb+l}{l}=\prod_{b=0}^{k-1}\prod_{l=1}^{p-1}\Bigl(1+\frac{pb}{l}\Bigr)\in1+p\Zp,
\end{equation}
since each factor $1+pb/l$ lies in $1+p\Zp$. Expanding the logarithm of each factor by Lemma~\ref{lem:padic}(b) and exchanging the finite sums over $b$ and $l$ with the sum over $j$ gives $\sum_{b}\sum_{l}\log(1+pb/l)=\sum_{j\ge1}\frac{(-1)^{j+1}p^j\eta_j}{j}\Pw_j(k)$. Replacing $k$ by a variable leads to the series~\eqref{eq:gp}.

\begin{lemma}[Analytic unit logarithm]\label{lem:unit-log}
For every odd prime $p$, the series
\begin{equation}\label{eq:gp}
 \gu(X)=\sum_{j\ge1}\frac{(-1)^{j+1}p^j\eta_j}{j}\,\Pw_j(X)
\end{equation}
converges in $\Zp\langle X\rangle$, and $\gu(0)=0$. Moreover:
\begin{enumerate}
\item[(a)] If $p\ge5$, then $\gu\in p^3\Zp\langle X\rangle$. If $p=3$, then
\begin{equation}\label{eq:g-three}
 \mathfrak g_3\in3\,\Z_3\langle X\rangle\qquad\text{and}\qquad \mathfrak g_3(X)\equiv3(X-X^3)\pmod{9\,\Z_3\langle X\rangle}.
\end{equation}
\item[(b)] For every $k\in\N$,
\begin{equation}\label{eq:gp-values}
 \gu(k)=\log\frac{(pk)!_p}{((p-1)!)^k},
\end{equation}
where the logarithm is that of Lemma~\ref{lem:padic}\textup{(b)} on $1+p\Zp$.
\item[(c)] For every $k\in\N$, the derivative $\gu'=d\gu/dX$ satisfies
\begin{equation}\label{eq:gp-derivative}
 \gu'(k)-\gu'(0)=p\,H^{(p)}_{pk}.
\end{equation}
\end{enumerate}
\end{lemma}
\begin{proof}
\emph{Convergence.} By Lemma~\ref{lem:power-sums} and $\eta_j\in\Zp$, every coefficient of the $j$-th term of~\eqref{eq:gp} has valuation at least
\begin{equation}\label{eq:unit-bound}
 \mathsf e_p(j):=j-\vp(j)-\lfloor\log_p(j+1)\rfloor\ \ge\ j-2\log_p(j+1),
\end{equation}
where Lemma~\ref{lem:padic}(a) was used. The right side tends to infinity. For $j=1$, $\vp(1)=0$ and $\lfloor\log_p2\rfloor=0$ because $p\ge3$, so $\mathsf e_p(1)=1$. For $j=2$, $\vp(2)=0$ and $\lfloor\log_p3\rfloor$ equals $1$ if $p=3$ and $0$ if $p\ge5$, so $\mathsf e_p(2)\in\{1,2\}$. For $j\ge3$, $\mathsf e_p(j)\ge1$ by the next paragraph; so every term lies in $p\,\Zp[X]$ and the terms tend to zero in norm. By Lemma~\ref{lem:norms}(b) the series converges in $\Zp\langle X\rangle$, to an element of $p\,\Zp\langle X\rangle$. Since $\Pw_j(0)=0$ for all $j$ and evaluation is continuous, $\gu(0)=0$.

\emph{Lower bounds for $\mathsf e_p(j)$, $j\ge3$.} Let first $p\ge5$; then $\mathsf e_p(j)\ge3$ for all $j\ge3$. If $3\le j\le p-2$, then $\vp(j)=0$ and $j+1<p$, so $\mathsf e_p(j)=j\ge3$. If $j=p-1$, then $\mathsf e_p(j)=p-1-0-1=p-2\ge3$. If $j=p$, then $\mathsf e_p(j)=p-1-1=p-2\ge3$. If $j\ge p+1$, then $j\ge6$ and $\mathsf e_p(j)\ge j-2\log_5(j+1)$; the function $y\mapsto y-2\log_5(y+1)$ is increasing for $y\ge1$ and its value at $6$ is $6-2\log_57>3$. Let now $p=3$. Directly, $\mathsf e_3(3)=3-1-1=1$, $\mathsf e_3(4)=4-0-1=3$, $\mathsf e_3(5)=5-0-1=4$ and $\mathsf e_3(6)=6-1-1=4$; for $j\ge7$, $\mathsf e_3(j)\ge j-2\log_3(j+1)$, which is increasing in $j$ with value $7-2\log_38>3$ at $j=7$. Hence $\mathsf e_3(j)\ge3$ for $j\ge4$; the term $j=3$ at $p=3$ is computed separately below.

\emph{Part~(a) for $p\ge5$.} The map $l\mapsto l^{-1}$ permutes $\Fp^\times$, so $\eta_2=\sum_{l=1}^{p-1}l^{-2}\equiv\sum_{l=1}^{p-1}l^2=(p-1)p(2p-1)/6\equiv0\pmod p$, because $6$ is a unit for $p\ge5$. Next, the substitution $l\mapsto p-l$ permutes $\{1,\dots,p-1\}$, so
\[
 2\eta_1=\sum_{l=1}^{p-1}\Bigl(\frac1l+\frac1{p-l}\Bigr)=\sum_{l=1}^{p-1}\frac{p}{l(p-l)} .
\]
Since $l(p-l)\equiv-l^2\pmod p$ and $l$ is a unit, $\frac1{l(p-l)}\equiv-\frac1{l^2}\pmod{p}$; multiplying by $p$ and summing,
\[
 2\eta_1\equiv-p\sum_{l=1}^{p-1}\frac1{l^2}=-p\,\eta_2\equiv0\pmod{p^2},
\]
because $\eta_2\in p\Zp$. As $2$ is a unit, $\eta_1\in p^2\Zp$. The congruences $\eta_1\equiv0\pmod{p^2}$ and $\eta_2\equiv0\pmod p$ for $p\ge5$ are Wolstenholme's theorem~\cite{Wolstenholme}, and the pairing of $l$ with $p-l$ used above is a standard proof of it. By~\eqref{eq:power-sum-stirling}, $\Pw_1=X(X-1)/2$ and $\Pw_2=X(X-1)(2X-1)/6$; their coefficients lie in $\Zp$ because $2$ and $6$ are units. Hence the terms $j=1$ and $j=2$ of~\eqref{eq:gp}, namely $p\,\eta_1\Pw_1$ and $-\frac12p^2\eta_2\Pw_2$, lie in $p^3\Zp[X]$, since $\vp(p\eta_1)\ge3$ and $\vp(p^2\eta_2)\ge3$. The terms with $j\ge3$ lie in $p^3\Zp[X]$ by the bound just proved. Therefore $\gu\in p^3\Zp\langle X\rangle$.

\emph{Part~(a) for $p=3$.} Here $\eta_1=1+\frac12=\frac32$, $\eta_2=1+\frac14=\frac54$, $\eta_3=1+\frac18=\frac98$; thus $\eta_1$ has valuation one and $\eta_2$ is a unit, so both of Wolstenholme's congruences fail at $p=3$, and the first terms are computed directly. By~\eqref{eq:power-sum-stirling}, $\Pw_1=X(X-1)/2$, $\Pw_2=(2X^3-3X^2+X)/6$ and $\Pw_3=X^2(X-1)^2/4$. The first three terms of~\eqref{eq:gp} are
\begin{align*}
 j=1:&\quad 3\cdot\tfrac32\cdot\tfrac{X^2-X}{2}=\tfrac94\,(X^2-X),\\
 j=2:&\quad -\tfrac{9}{2}\cdot\tfrac54\cdot\tfrac{2X^3-3X^2+X}{6}=-\tfrac{15}{16}\,(2X^3-3X^2+X),\\
 j=3:&\quad \tfrac{27}{3}\cdot\tfrac98\cdot\tfrac{X^2(X-1)^2}{4}=\tfrac{81}{32}\,X^2(X-1)^2 .
\end{align*}
The scalar factors have $3$-adic valuations $\vp(\frac94)=2$, $\vp(\frac{15}{16})=1$ and $\vp(\frac{81}{32})=4$, and the polynomials they multiply have integer coefficients. So the first and third terms lie in $9\,\Z_3[X]$ and the second in $3\,\Z_3[X]$; all later terms lie in $27\,\Z_3[X]$ because $\mathsf e_3(j)\ge3$ for $j\ge4$. This proves $\mathfrak g_3\in3\,\Z_3\langle X\rangle$. Modulo $9$ only the second term remains. Since $-\frac{15}{16}-3=-\frac{63}{16}\in9\,\Z_3$,
\[
 \mathfrak g_3(X)\equiv3(2X^3-3X^2+X)=6X^3-9X^2+3X\equiv3(X-X^3)\pmod{9\,\Z_3\langle X\rangle}.
\]
This is a congruence between restricted series, coefficient by coefficient, and not only between values at integers.

\emph{Part~(b).} Fix $k\in\N$. By Lemma~\ref{lem:norms}(d), evaluation at $k$ commutes with the sum~\eqref{eq:gp}, and $\Pw_j(k)=\sum_{b=0}^{k-1}b^j$. The sums over $b$ and $l$ are finite, so they can be exchanged with the convergent sum over $j$:
\[
 \gu(k)=\sum_{j\ge1}\frac{(-1)^{j+1}p^j}{j}\sum_{l=1}^{p-1}l^{-j}\sum_{b=0}^{k-1}b^j
 =\sum_{b=0}^{k-1}\sum_{l=1}^{p-1}\sum_{j\ge1}\frac{(-1)^{j+1}}{j}\Bigl(\frac{pb}{l}\Bigr)^j
 =\sum_{b=0}^{k-1}\sum_{l=1}^{p-1}\log\Bigl(1+\frac{pb}{l}\Bigr).
\]
By Lemma~\ref{lem:padic}(b) the logarithm is additive on $1+p\Zp$, and~\eqref{eq:blocks} gives~\eqref{eq:gp-values}.

\emph{Part~(c).} By Lemma~\ref{lem:norms}(e), translation $\mathfrak h(X)\mapsto\mathfrak h(X+1)$ is a continuous ring endomorphism of $\Zp\langle X\rangle$. Applying it termwise to~\eqref{eq:gp} and using the difference equation of Lemma~\ref{lem:power-sums},
\begin{equation}\label{eq:gp-difference}
 \gu(X+1)-\gu(X)=\sum_{j\ge1}\frac{(-1)^{j+1}p^j\eta_j}{j}X^j\qquad\text{in }\Zp\langle X\rangle ;
\end{equation}
the right side is restricted because $\vp(p^j/j)\ge j-\log_pj\to\infty$. Differentiation is continuous and commutes with translation (Lemma~\ref{lem:norms}(c),(e)), so
\[
 \gu'(X+1)-\gu'(X)=\sum_{j\ge1}(-1)^{j+1}p^j\eta_jX^{j-1}
 =\sum_{l=1}^{p-1}\frac pl\sum_{i\ge0}\Bigl(-\frac{pX}{l}\Bigr)^{i}.
\]
For each $l$ the inner series is the inverse of $1+pX/l$ in $\Zp\langle X\rangle$. Evaluating at $X=b\in\N$, which is a ring homomorphism, gives
\[
 \gu'(b+1)-\gu'(b)=\sum_{l=1}^{p-1}\frac pl\Bigl(1+\frac{pb}{l}\Bigr)^{-1}=\sum_{l=1}^{p-1}\frac{p}{pb+l}.
\]
Summing over $b=0,\dots,k-1$ telescopes on the left, and on the right $pb+l$ runs over the integers in $[1,pk]$ prime to $p$. This is~\eqref{eq:gp-derivative}.
\end{proof}

\subsection{Balanced multivariable units}\label{subsec:balanced}
The balance condition $\sum_\nu m_\nu=c$ built into~\eqref{eq:A} now enters in three ways: it cancels the powers of $p$ and of $(p-1)!$ when the factorial units are separated (Proposition~\ref{prop:jets}), it removes the linear part of the logarithm below, and it cancels the constant $\gu'(0)$ from the first derivatives. For the weights of~\eqref{eq:A} put
\begin{equation}\label{eq:balanced-log}
 \gbal(\Xb)=\sum_{\nu=1}^{r}\gu\bigl(m_\nu|\Xb|\bigr)-c\sum_{i=1}^{d}\gu(X_i),\qquad U_p(\Xb)=\exp\bigl(\gbal(\Xb)\bigr),
\end{equation}
where $|\Xb|=X_1+\dots+X_d$. By Lemma~\ref{lem:norms}(e), $\gbal\in\Zp\langle\Xb\rangle$; the next lemma proves that the exponential defining $U_p$ converges in $\Zp\langle\Xb\rangle$.

\begin{lemma}[Balanced unit]\label{lem:balanced-unit}
For every odd prime $p$,
\begin{equation}\label{eq:unit-quadratic}
 \gbal\in p^2(\Xb)^2\Zp\langle\Xb\rangle,\qquad U_p-1\in p^2(\Xb)^2\Zp\langle\Xb\rangle .
\end{equation}
The series $U_p$ is well defined, $\partial_{X_i}U_p=U_p\,\partial_{X_i}\gbal$ for every $i$, and $U_p(\nb)=\exp(\gbal(\nb))$ for every $\nb\in\N^d$. For $p\ge5$, both inclusions in~\eqref{eq:unit-quadratic} hold with $p^3$ in place of $p^2$.
\end{lemma}
\begin{proof}
\emph{Constant and linear terms.} The constant term is $\gbal(0)=r\,\gu(0)-cd\,\gu(0)=0$. By the chain rule of Lemma~\ref{lem:norms}(e),
\begin{equation}\label{eq:balanced-derivative}
 \partial_{X_i}\gbal(\Xb)=\sum_{\nu=1}^{r}m_\nu\,\gu'\bigl(m_\nu|\Xb|\bigr)-c\,\gu'(X_i),
\end{equation}
so the coefficient of $X_i$ in $\gbal$ is $\partial_{X_i}\gbal(0)=\bigl(\sum_\nu m_\nu-c\bigr)\gu'(0)=0$.

\emph{Divisibility.} If $p\ge5$, Lemma~\ref{lem:unit-log}(a) and Lemma~\ref{lem:norms}(e) give $\gbal\in p^3\Zp\langle\Xb\rangle$. Let $p=3$ and write $\mathfrak g_3=3(X-X^3)+9\,\mathfrak r$ with $\mathfrak r\in\Z_3\langle X\rangle$. Substituting into~\eqref{eq:balanced-log},
\begin{align*}
 \mathfrak g_3^{\mathrm{bal}}(\Xb)&\equiv3\Bigl(\sum_{\nu}\bigl(m_\nu|\Xb|-m_\nu^3|\Xb|^3\bigr)-c\sum_i\bigl(X_i-X_i^3\bigr)\Bigr)\\
 &=3\Bigl(c\sum_iX_i^3-\Bigl(\sum_\nu m_\nu^3\Bigr)|\Xb|^3\Bigr)\pmod{9\,\Z_3\langle\Xb\rangle},
\end{align*}
where the linear terms cancel because $\sum_\nu m_\nu=c$. Modulo $3$, Fermat's congruence gives $\sum_\nu m_\nu^3\equiv\sum_\nu m_\nu=c$, and $|\Xb|^3\equiv\sum_iX_i^3$ in $\Z[\Xb]$. Hence the polynomial in parentheses lies in $3\,\Z[\Xb]$ and $\mathfrak g_3^{\mathrm{bal}}\in9\,\Z_3\langle\Xb\rangle$. Together with the vanishing of the constant and linear terms this proves the first inclusion in~\eqref{eq:unit-quadratic}, with $p^3$ when $p\ge5$.

\emph{The exponential.} By Lemma~\ref{lem:norms}(b), Lemma~\ref{lem:padic}(b) applies to $C=\Zp\langle\Xb\rangle$ and $y=\gbal\in p^eC$, with $e=2$, or $e=3$ if $p\ge5$: the exponential converges and $U_p-1\in p^eC$. Each term $(\gbal)^k/k!$ with $k\ge1$ has no monomials of degree less than $2k\ge2$, so $U_p-1$ has no constant or linear term. Differentiating the convergent series term by term, which is allowed by Lemma~\ref{lem:norms}(c), gives $\partial_{X_i}U_p=\sum_{k\ge1}(\gbal)^{k-1}\partial_{X_i}\gbal/(k-1)!=U_p\,\partial_{X_i}\gbal$. Evaluation at $\nb$ is a continuous ring homomorphism (Lemma~\ref{lem:norms}(d)), hence commutes with the exponential series.
\end{proof}

\begin{remark}[Morita's $p$-adic gamma function]\label{rem:Morita}
Morita's $p$-adic gamma function~\cite{Morita} is the continuous function $\Gamma_p\colon\Zp\to\Zp^\times$ with $\Gamma_p(k)=(-1)^k\prod_{1\le j<k,\ p\nmid j}j$ for integers $k\ge1$. For $k\in\N$ the product defining $\Gamma_p(pk+1)$ runs over the integers in $[1,pk]$ prime to $p$, so $(pk)!_p=(-1)^{pk+1}\Gamma_p(pk+1)$; and the product defining $\Gamma_p(p)$ runs over $1,\dots,p-1$, so $(p-1)!=(-1)^p\Gamma_p(p)=-\Gamma_p(p)$, because $p$ is odd. Since $(p-1)k$ is even,
\[
 \frac{(pk)!_p}{((p-1)!)^k}=\frac{(-1)^{pk+1}\Gamma_p(1+pk)}{(-1)^k\Gamma_p(p)^k}=\frac{-\Gamma_p(1+pk)}{\Gamma_p(p)^k}.
\]
By Wilson's theorem $\Gamma_p(p)=-(p-1)!\in1+p\Zp$, and the left side lies in $1+p\Zp$ by~\eqref{eq:blocks}; hence $-\Gamma_p(1+pk)\in1+p\Zp$. Taking logarithms with Lemma~\ref{lem:padic}(b), \eqref{eq:gp-values} becomes
\[
 \gu(k)=\log\bigl(-\Gamma_p(1+pk)\bigr)-k\log\Gamma_p(p)\qquad(k\in\N).
\]
Both sides extend to continuous functions of $y\in\Zp$. On the left, $y\mapsto\gu(y)$ is the value of the restricted series, and $|\gu(y)-\gu(y')|_p\le|y-y'|_p$ for $y,y'\in\Zp$, because the coefficients of $\gu$ lie in $\Zp$ and $|y^j-y'^j|_p\le|y-y'|_p$ for every $j$. On the right, $y\mapsto-\Gamma_p(1+py)$ is continuous because $\Gamma_p$ is~\cite{Morita}; it takes values in the closed set $1+p\Zp$, since it does so on the dense subset $\N$; and the logarithm is continuous on $1+p\Zp$. Hence the identity holds for every $y\in\Zp$:
\[
 \gu(y)=\log\bigl(-\Gamma_p(1+py)\bigr)-y\log\Gamma_p(p)\qquad(y\in\Zp),
\]
so $\gu$ is a restricted power series expansion of the right side on $\Zp$. The local analyticity of $\Gamma_p$ is due to Morita and Barsky~\cite{Morita,Barsky} (see~\cite[Theorem~5]{LR}), and truncated Taylor expansions of quotients $\Gamma_p(a+mp^r)/\Gamma_p(a)$ are a standard tool for supercongruences; see~\cite[Theorem~14]{LR} for $p\ge5$. Lemma~\ref{lem:unit-log} is proved directly from~\eqref{eq:blocks} because the later sections use its explicit divisibility, including the case $p=3$, and the derivative identity~\eqref{eq:gp-derivative}.
\end{remark}

\section{Digit multipliers and exact first-jet interpolation}\label{sec:digit-multipliers}

Every index $\kb\in\N^d$ has a unique expression $\kb=p\nb+\ab$ with $\nb\in\N^d$ and $\ab$ in the set of \emph{digit vectors}
\[
 \Dig=\{0,1,\ldots,p-1\}^d .
\]
The goal is to construct, for each digit vector, one restricted analytic function that carries $A(\nb)$ to $A(p\nb+\ab)$ and whose first partial derivatives carry the harmonic columns $B_i(\nb)$ to $B_i(p\nb+\ab)$. For $\ab\in\Dig$ define the \emph{digit ratio} and the \emph{digit multiplier}
\begin{equation}\label{eq:Ra}
 \Pi_{\ab}(\Xb)=\frac{\displaystyle\prod_{\nu=1}^{r}\prod_{j=1}^{m_\nu|\ab|}\bigl(m_\nu|\Xb|+j\bigr)}{\displaystyle\prod_{i=1}^{d}\prod_{j=1}^{a_i}(X_i+j)^c},\qquad
 \Ac_{\ab}(\Xb)=U_p(\Xb)\,\Pi_{\ab}(p\Xb).
\end{equation}
The digit sum $|\ab|=a_1+\dots+a_d$ is not bounded by $p$; it can be as large as $d(p-1)$, and the numerator of $\Pi_{\ab}$ may contain factors $m_\nu|\Xb|+j$ with $p\mid j$. Only the denominator factors, in which $1\le j\le a_i<p$, are inverted.

\subsection{Analyticity and the first two orders}\label{subsec:digit-analytic}
The first statement locates the multipliers in $\Zp\langle\Xb\rangle$ and identifies their constant and linear terms. Part~(b) is where the balance of the weights yields a remainder divisible by $p^2$.

\begin{lemma}[Analyticity and the first two orders]\label{lem:digit-analytic}
Let $\ab\in\Dig$.
\begin{enumerate}
\item[(a)] $\Pi_{\ab}\in\Zp[[\Xb]]$, with $\Pi_{\ab}(0)=A(\ab)$ and $\partial_{X_i}\Pi_{\ab}(0)=B_i(\ab)$. In particular $B_i(\ab)\in\Zp$, even when $|\ab|\ge p$.
\item[(b)] $\Pi_{\ab}(p\Xb)\in\Zp\langle\Xb\rangle$, $\Ac_{\ab}\in\Zp\langle\Xb\rangle$, and
\begin{equation}\label{eq:digit-affine}
 \Ac_{\ab}(\Xb)-A(\ab)-p\sum_{i=1}^{d}B_i(\ab)X_i\in p^2(\Xb)^2\Zp\langle\Xb\rangle .
\end{equation}
\item[(c)] For every $\nb\in\N^d$, the value of the restricted series $\Pi_{\ab}(p\Xb)$ at $\nb$ is the rational number obtained by substituting $\Xb=p\nb$ in~\eqref{eq:Ra}; it is nonzero, and
\begin{equation}\label{eq:digit-logder}
 \bigl(\partial_{X_i}[\Pi_{\ab}(p\Xb)]\bigr)(\nb)=\Pi_{\ab}(p\nb)\cdot p\Bigl(\sum_{\nu=1}^{r}m_\nu\sum_{j=1}^{m_\nu|\ab|}\frac{1}{pm_\nu|\nb|+j}-c\sum_{j=1}^{a_i}\frac1{pn_i+j}\Bigr).
\end{equation}
\end{enumerate}
\end{lemma}
\begin{proof}
(a) For $1\le j\le p-1$ the integer $j$ is a unit of $\Zp$ and $(X_i+j)^{-1}=j^{-1}\sum_{k\ge0}(-X_i/j)^k\in\Zp[[X_i]]$. The numerator of $\Pi_{\ab}$ is a polynomial with integer coefficients, so $\Pi_{\ab}\in\Zp[[\Xb]]$. At $\Xb=0$ the numerator is $\prod_\nu(m_\nu|\ab|)!$ and the denominator is $\prod_i(a_i!)^c$, so $\Pi_{\ab}(0)=A(\ab)$. All factors of $\Pi_{\ab}$ are nonzero at $\Xb=0$, and logarithmic differentiation of the finite product gives
\[
 \frac{\partial_{X_i}\Pi_{\ab}(0)}{\Pi_{\ab}(0)}=\sum_{\nu}\sum_{j=1}^{m_\nu|\ab|}\frac{m_\nu}{j}-c\sum_{j=1}^{a_i}\frac1j=\sum_\nu m_\nu H_{m_\nu|\ab|}-c\,H_{a_i},
\]
hence $\partial_{X_i}\Pi_{\ab}(0)=B_i(\ab)$ by~\eqref{eq:B}. This is a coefficient of an element of $\Zp[[\Xb]]$, hence a $p$-adic integer.

(b) Write $\Pi_{\ab}(\Xb)=\sum_{\alpha}\pi_\alpha\Xb^\alpha$ with $\pi_\alpha\in\Zp$. Then $\Pi_{\ab}(p\Xb)=\sum_\alpha p^{|\alpha|}\pi_\alpha\Xb^\alpha$ is restricted, its coefficients of total degree at least two are divisible by $p^2$, and by~(a)
\[
 \Pi_{\ab}(p\Xb)-A(\ab)-p\sum_iB_i(\ab)X_i\in p^2(\Xb)^2\Zp\langle\Xb\rangle .
\]
By Lemma~\ref{lem:balanced-unit}, $U_p=1+p^2\mathfrak u$ with $\mathfrak u\in(\Xb)^2\Zp\langle\Xb\rangle$. Multiplying, $\Ac_{\ab}=\Pi_{\ab}(p\Xb)+p^2\mathfrak u\,\Pi_{\ab}(p\Xb)$, and the second summand lies in $p^2(\Xb)^2\Zp\langle\Xb\rangle$. This proves~\eqref{eq:digit-affine}.

(c) The substitution $\Xb\mapsto p\Xb$, that is, $\sum_\alpha\pi_\alpha\Xb^\alpha\mapsto\sum_\alpha p^{|\alpha|}\pi_\alpha\Xb^\alpha$, is a ring homomorphism $\Zp[[\Xb]]\to\Zp\langle\Xb\rangle$: the image is restricted because $|p^{|\alpha|}\pi_\alpha|_p\le p^{-|\alpha|}$, and products are preserved coefficientwise because $p^{|\alpha'|}p^{|\alpha''|}=p^{|\alpha'+\alpha''|}$. It maps $m_\nu|\Xb|+j$ to $pm_\nu|\Xb|+j$ and $X_i+j$ to $pX_i+j$, hence $(X_i+j)^{-1}$ to the inverse of $pX_i+j$ in $\Zp\langle\Xb\rangle$. So $\Pi_{\ab}(p\Xb)$ is the product of the polynomials $pm_\nu|\Xb|+j$ and of the inverses of the polynomials $pX_i+j$, $1\le j\le a_i$. Evaluation at $\nb$ is a ring homomorphism (Lemma~\ref{lem:norms}(d)), so it sends the inverse of $pX_i+j$ to $(pn_i+j)^{-1}$, and the value of the product is the stated rational number, a quotient of positive integers. The operator $\partial_{X_i}$ is a derivation (Lemma~\ref{lem:norms}(c)), so the product rule applies to this finite product, with $\partial_{X_i}(pm_\nu|\Xb|+j)=pm_\nu$ and $\partial_{X_i}\bigl((pX_k+j)^{-1}\bigr)=-p\,\delta_{ik}(pX_k+j)^{-2}$, where $\delta_{ik}$ equals one for $i=k$ and zero otherwise. Evaluating at $\nb$, where every factor is nonzero, and factoring out $\Pi_{\ab}(p\nb)$ in $\Qp$ gives~\eqref{eq:digit-logder}. Numerator factors divisible by $p$ are not inverted in the restricted integral algebra; only their nonzero evaluated values are divided in $\Qp$.
\end{proof}

\begin{remark}[The harmonic columns as first derivatives]\label{rem:shift}
For fixed $\nb$ and $i$, the rational function
\[
 y\longmapsto\frac{\prod_\nu\prod_{j=1}^{m_\nu|\nb|}(j+m_\nu y)}{\prod_{k=1}^{d}\prod_{j=1}^{n_k}(j+\delta_{ik}y)^c}
\]
has value $A(\nb)$ and derivative $B_i(\nb)$ at $y=0$, by the computation in the proof of part~(a). This explains why the first derivatives of an interpolation of $A$ are the natural candidates to interpolate the $B_i$. The proof below does not use this rational function; it uses the analytic identity~\eqref{eq:gp-derivative}.
\end{remark}

\subsection{The interpolation identities}\label{subsec:jets}
The next proposition is exact: it is an equality of rational numbers for every index, at every $p$-adic precision. It is the source of the two eigen-relations of the digit operator in Section~\ref{sec:error}.

\begin{proposition}[Exact first-jet interpolation]\label{prop:jets}
For every $\nb\in\N^d$, every $\ab\in\Dig$ and every $1\le i\le d$,
\begin{align}
 A(p\nb+\ab)&=A(\nb)\,\Ac_{\ab}(\nb),\label{eq:exact-scalar}\\
 p\,B_i(p\nb+\ab)&=B_i(\nb)\,\Ac_{\ab}(\nb)+A(\nb)\,\bigl(\partial_{X_i}\Ac_{\ab}\bigr)(\nb).\label{eq:exact-jet}
\end{align}
\end{proposition}
\begin{proof}
\emph{Step 1: $A(p\nb)=A(\nb)\,U_p(\nb)$.} For $k\in\N$ the multiples of $p$ in $[1,pk]$ are $pl$ with $1\le l\le k$, so $(pk)!=p^k\,k!\,(pk)!_p$. Therefore
\[
 \frac{A(p\nb)}{A(\nb)}=\frac{\prod_\nu p^{m_\nu|\nb|}\,(pm_\nu|\nb|)!_p}{\prod_i\bigl(p^{n_i}\,(pn_i)!_p\bigr)^c}=\frac{\prod_\nu(pm_\nu|\nb|)!_p}{\prod_i\bigl((pn_i)!_p\bigr)^c},
\]
because the exponent of $p$ is $\sum_\nu m_\nu|\nb|-c\sum_in_i=0$. For every $k\in\N$, \eqref{eq:gp-values} says that $\gu(k)=\log w_k$ with $w_k=(pk)!_p/((p-1)!)^k\in1+p\Zp$, so $\exp(\gu(k))=w_k$ by Lemma~\ref{lem:padic}(b), that is, $(pk)!_p=((p-1)!)^k\exp(\gu(k))$. Substituting this for $k=m_\nu|\nb|$ in the numerator and for $k=n_i$ in the denominator, the powers of $(p-1)!$ have total exponent $\sum_\nu m_\nu|\nb|-c\sum_in_i=0$, and the exponential is multiplicative on $p\Zp$ (Lemma~\ref{lem:padic}(b)), so
\[
 \frac{A(p\nb)}{A(\nb)}=\exp\Bigl(\sum_\nu\gu(m_\nu|\nb|)-c\sum_i\gu(n_i)\Bigr)=\exp\bigl(\gbal(\nb)\bigr)=U_p(\nb),
\]
where the last two equalities are Lemma~\ref{lem:norms}(e) and Lemma~\ref{lem:balanced-unit}.

\emph{Step 2: $A(p\nb+\ab)=A(p\nb)\,\Pi_{\ab}(p\nb)$.} Since $|p\nb+\ab|=p|\nb|+|\ab|$,
\[
 \frac{A(p\nb+\ab)}{A(p\nb)}=\prod_\nu\frac{\bigl(pm_\nu|\nb|+m_\nu|\ab|\bigr)!}{\bigl(pm_\nu|\nb|\bigr)!}\cdot\prod_i\Bigl(\frac{(pn_i)!}{(pn_i+a_i)!}\Bigr)^c
 =\frac{\prod_\nu\prod_{j=1}^{m_\nu|\ab|}\bigl(pm_\nu|\nb|+j\bigr)}{\prod_i\prod_{j=1}^{a_i}(pn_i+j)^c},
\]
which is $\Pi_{\ab}(p\nb)$ by Lemma~\ref{lem:digit-analytic}(c). Steps~1 and~2 give~\eqref{eq:exact-scalar}, since evaluation is multiplicative. Note that $\Ac_{\ab}(\nb)=A(p\nb+\ab)/A(\nb)$ is a nonzero rational number.

\emph{Step 3: the derivative of the unit factor.} By~\eqref{eq:balanced-derivative} evaluated at $\nb$, by~\eqref{eq:gp-derivative}, and by $\sum_\nu m_\nu=c$,
\begin{equation}\label{eq:unit-logder}
 \partial_{X_i}\gbal(\nb)=\Bigl(\sum_\nu m_\nu-c\Bigr)\gu'(0)+p\Bigl(\sum_\nu m_\nu H^{(p)}_{pm_\nu|\nb|}-c\,H^{(p)}_{pn_i}\Bigr)
 =p\Bigl(\sum_\nu m_\nu H^{(p)}_{pm_\nu|\nb|}-c\,H^{(p)}_{pn_i}\Bigr).
\end{equation}

\emph{Step 4: the logarithmic derivative of $\Ac_{\ab}$ at $\nb$.} The product rule in $\Zp\langle\Xb\rangle$ and Lemma~\ref{lem:balanced-unit} give $\partial_{X_i}\Ac_{\ab}=U_p\,\partial_{X_i}\gbal\cdot\Pi_{\ab}(p\Xb)+U_p\cdot\partial_{X_i}[\Pi_{\ab}(p\Xb)]$. Evaluating at $\nb$ and using~\eqref{eq:digit-logder} and~\eqref{eq:unit-logder},
\[
 \frac{(\partial_{X_i}\Ac_{\ab})(\nb)}{\Ac_{\ab}(\nb)}
 =p\sum_\nu m_\nu\Bigl(H^{(p)}_{pm_\nu|\nb|}+\sum_{j=1}^{m_\nu|\ab|}\frac1{pm_\nu|\nb|+j}\Bigr)-pc\Bigl(H^{(p)}_{pn_i}+\sum_{j=1}^{a_i}\frac1{pn_i+j}\Bigr).
\]
For integers $k,l\ge0$ one has $H_{pk}=\sum_{i=1}^{k}\frac1{pi}+H^{(p)}_{pk}=p^{-1}H_k+H^{(p)}_{pk}$, by separating the multiples $pi$ of $p$ in $[1,pk]$, and $\sum_{j=1}^{l}(pk+j)^{-1}=H_{pk+l}-H_{pk}$; the latter holds for every $l\ge0$, including $l\ge p$. Hence
\[
 p\Bigl(H^{(p)}_{pk}+\sum_{j=1}^{l}\frac1{pk+j}\Bigr)=p\bigl(H_{pk}-p^{-1}H_k\bigr)+p\bigl(H_{pk+l}-H_{pk}\bigr)=p\,H_{pk+l}-H_k .
\]
Applying this with $(k,l)=(m_\nu|\nb|,m_\nu|\ab|)$, for which $pk+l=m_\nu(p|\nb|+|\ab|)=m_\nu|p\nb+\ab|$, and with $(k,l)=(n_i,a_i)$, for which $pk+l=pn_i+a_i$,
\begin{align*}
 \frac{(\partial_{X_i}\Ac_{\ab})(\nb)}{\Ac_{\ab}(\nb)}
 &=\sum_\nu m_\nu\bigl(p\,H_{m_\nu(p|\nb|+|\ab|)}-H_{m_\nu|\nb|}\bigr)-c\,\bigl(p\,H_{pn_i+a_i}-H_{n_i}\bigr)\\
 &=p\,\frac{B_i(p\nb+\ab)}{A(p\nb+\ab)}-\frac{B_i(\nb)}{A(\nb)},
\end{align*}
by the definition~\eqref{eq:B} at the indices $p\nb+\ab$ and $\nb$. The numbers divided in this step are nonzero rational numbers; they are not assumed to be $p$-adic units. Multiplying by $A(\nb)\Ac_{\ab}(\nb)$ and using $A(\nb)\Ac_{\ab}(\nb)=A(p\nb+\ab)$ from~\eqref{eq:exact-scalar},
\[
 A(\nb)\,(\partial_{X_i}\Ac_{\ab})(\nb)=A(p\nb+\ab)\cdot p\,\frac{B_i(p\nb+\ab)}{A(p\nb+\ab)}-\Ac_{\ab}(\nb)\,B_i(\nb)=p\,B_i(p\nb+\ab)-B_i(\nb)\,\Ac_{\ab}(\nb),
\]
which is~\eqref{eq:exact-jet}.
\end{proof}

\begin{remark}[Dwork's formal congruences and binomial congruences]\label{rem:jets-history}
For $\kb=p\nb+\ab$ with $\ab\in\Dig$, the componentwise quotient $\lfloor\kb/p\rfloor$ is $\nb$, and~\eqref{eq:exact-scalar} says that $A(\kb)/A(\lfloor\kb/p\rfloor)=\Ac_{\ab}(\nb)$. Dwork's formal congruences theorem~\cite[Theorem~1.1]{DworkIV}, in the one-variable formulation of~\cite[Section~4, Proposition~1]{KRDuke}, deduces truncation congruences modulo $p^{s+1}$ for the Frobenius lift $z\mapsto z^p$ from congruences between such quotients at indices $\lfloor\kb/p\rfloor$ that agree modulo $p^s$; a multivariable version is~\cite[Theorem~1]{KR}, and a broad generalization is~\cite{DRR}. In Proposition~\ref{prop:jets} each digit vector carries one restricted series. This implies the Lipschitz congruence below; it does not by itself verify all the hypotheses on normalized quotients in Dwork's formal congruences theorem. For instance, $\Ac_{\ab}-\Ac_{\ab}(0)$ has all its coefficients in $p\Zp$ by~\eqref{eq:digit-affine}, and $(\nb+p^s\boldsymbol l)^\alpha-\nb^\alpha\in p^s\Z$ for $\boldsymbol l\in\N^d$ and every exponent $\alpha\ne0$; hence
\[
 \Ac_{\ab}(\nb+p^s\boldsymbol l)\equiv\Ac_{\ab}(\nb)\pmod{p^{s+1}}\qquad(\nb,\boldsymbol l\in\N^d,\ s\ge0).
\]
Proposition~\ref{prop:jets} replaces such congruences by exact identities and adds the derivative identity~\eqref{eq:exact-jet}, which is what the canonical lift requires.

Step~1 of the proof gives $A(p\nb)=A(\nb)\,U_p(\nb)$, and Lemma~\ref{lem:balanced-unit} gives $U_p(\nb)\in1+p^3\Zp$ for $p\ge5$ and $U_3(\nb)\in1+9\,\Z_3$. Since $A(\nb)\in\Z$, this yields $A(p\nb)\equiv A(\nb)\pmod{p^3}$ for $p\ge5$ and $A(3\nb)\equiv A(\nb)\pmod9$. For $d=1$, $r=1$ and $m_1=2$ the first congruence is $\binom{2pk}{pk}\equiv\binom{2k}{k}\pmod{p^3}$, a case of the congruence $\binom{pa}{pb}\equiv\binom ab\pmod{p^3}$, $p\ge5$, of Ljunggren, refined by Jacobsthal; see~\cite{Granville}. For $k=1$ it reads $\binom{2p}{p}\equiv2\pmod{p^3}$, that is, $\binom{2p-1}{p-1}\equiv1\pmod{p^3}$, which is Wolstenholme's theorem~\cite{Wolstenholme}.
\end{remark}

Proposition~\ref{prop:jets} provides a single multiplier for each digit vector, valid at every precision, whose partial derivatives interpolate the prescribed harmonic columns exactly. The unrestricted harmonic increment $m_\nu|\ab|$ in Step~4 is what makes the computation valid for digit vectors with $|\ab|\ge p$; this case occurs as soon as $d\ge2$ and is the origin of the boundary terms of Section~\ref{sec:overflow}.

\section{The canonical Hessian}\label{sec:hessian}

After division by $\Fc$ and passage to the canonical variables $\xt=\Qb(\xb)$, the period and its first logarithmic columns become $1,\log\tilde x_1,\dots,\log\tilde x_d$. These functions are annihilated by every second Euler derivative in the variables $\xt$, and the substitution $\xt\mapsto\xt^p=(\tilde x_1^p,\dots,\tilde x_d^p)$ multiplies each such derivative by $p^2$. The second Euler derivatives are now transported to the variables $\xb$; the resulting operators are shown to have integral coefficients, and their annihilation and covariance properties are recorded.

\subsection{Logarithmic columns and the logarithmic Jacobian}\label{subsec:log-module}
The logarithms of the variables are treated as formal symbols. Let $\theta_i=x_i\,\partial/\partial x_i$, acting on $\Qp[[\xb]]$, and let
\[
 \Mlog=\Qp[[\xb]]\ \oplus\ \bigoplus_{k=1}^{d}\Qp[[\xb]]\cdot\log x_k
\]
be the free $\Qp[[\xb]]$-module on the symbols $1,\log x_1,\dots,\log x_d$. The derivations $\theta_i$ extend to $\Mlog$ by
\[
 \theta_i(h\log x_k)=(\theta_ih)\log x_k+\delta_{ik}\,h\qquad(h\in\Qp[[\xb]]),
\]
where $\delta_{ik}$ is the Kronecker symbol, equal to one for $i=k$ and zero otherwise. They satisfy the Leibniz rule $\theta_i(hY)=(\theta_ih)Y+h\,\theta_iY$ for $h\in\Qp[[\xb]]$ and $Y\in\Mlog$, and they commute: for $h\in\Qp[[\xb]]$,
\[
 \theta_i\theta_j(h\log x_k)=\theta_i\bigl((\theta_jh)\log x_k+\delta_{jk}h\bigr)=(\theta_i\theta_jh)\log x_k+\delta_{ik}\,\theta_jh+\delta_{jk}\,\theta_ih ,
\]
which is symmetric in $i$ and $j$ because $\theta_i\theta_j=\theta_j\theta_i$ on $\Qp[[\xb]]$. No norm is put on $\Mlog$: by Example~\ref{ex:unbounded} its relevant elements have unbounded coefficients. A sequence in $\Mlog$ is said to converge \emph{coefficientwise} if, for each of the $d+1$ basis symbols and each monomial $\xb^{\kb}$, the corresponding coefficients converge in $\Qp$. Put
\begin{equation}\label{eq:log-columns}
 \log Q_k=\log x_k+\frac{\Bc_k}{\Fc}\in\Mlog,\qquad \Yc_k=\Fc\log Q_k=\Fc\log x_k+\Bc_k\qquad(1\le k\le d).
\end{equation}
The $\Yc_k$ are the full logarithmic columns. Substitution by the lift on this module means
\[
 \Bigl(h_0+\sum_{k=1}^{d}h_k\log x_k\Bigr)(\Sb)
 =h_0(\Sb)+\sum_{k=1}^{d}h_k(\Sb)\bigl(p\log x_k+W_k\bigr),
 \qquad h_0,\dots,h_d\in\Qp[[\xb]],
\]
where $W_k=\log(\Sigma_k/x_k^p)$ is the series of Lemma~\ref{lem:lift}(c). Each composition is defined formally because the components of $\Sb$ have zero constant term. This extension is semilinear for substitution on $\Qp[[\xb]]$: $(hY)(\Sb)=h(\Sb)Y(\Sb)$. By~\eqref{eq:W-identity} it satisfies
\[
 (\log Q_k)(\Sb)=p\log x_k+W_k+(\Bc_k/\Fc)(\Sb)=p\log Q_k.
\]
Define the \emph{logarithmic Jacobian} and the logarithmic derivatives of the period by
\begin{equation}\label{eq:log-jacobian}
 \Jm_{ij}=\theta_i(\log Q_j)=\delta_{ij}+\theta_i\Bigl(\frac{\Bc_j}{\Fc}\Bigr),\qquad \omega_i=\frac{\theta_i\Fc}{\Fc}\qquad(1\le i,j\le d).
\end{equation}

\begin{lemma}[Integrality of the logarithmic Jacobian]\label{lem:jacobian}
With $E_j=Q_j/x_j$ as in Proposition~\ref{prop:integrality}, one has $\Jm_{ij}-\delta_{ij}=\theta_iE_j/E_j\in\ideal$. The matrix $\Jm=(\Jm_{ij})$ is invertible in the ring of $d\times d$ matrices over $R$, and its inverse is congruent to the identity modulo $\ideal$. Moreover $\omega_i\in\ideal$.
\end{lemma}
\begin{proof}
Since $E_j=\exp(\Bc_j/\Fc)$ is a formal exponential, termwise differentiation gives $\theta_iE_j=E_j\,\theta_i(\Bc_j/\Fc)$. By Proposition~\ref{prop:integrality}, $E_j\in1+\ideal$ is a unit of $R$ and $\theta_iE_j\in\ideal$, so $\theta_i(\Bc_j/\Fc)=\theta_iE_j/E_j\in\ideal$. This proves integrality of $\Jm$ without any integrality of $\Bc_j/\Fc$ itself. Write $\Jm=I+\mathsf N$, where $I$ is the identity matrix and $\mathsf N$ has entries in $\ideal$. Expanding $\det(I+\mathsf N)$ as a sum over permutations, the identity permutation contributes $\prod_i(1+\mathsf N_{ii})\in1+\ideal$ and every other permutation contributes a product containing an off-diagonal entry of $\mathsf N$, hence an element of $\ideal$; so $\det\Jm\in1+\ideal$ is a unit of $R$. The adjugate formula $\Jm^{-1}=(\det\Jm)^{-1}\operatorname{adj}(\Jm)$ gives $\Jm^{-1}$ with entries in $R$; reducing $\Jm\,\Jm^{-1}=I$ modulo $\ideal$, where $\Jm\equiv I$, gives $\Jm^{-1}\equiv I$. Finally $\Fc\in1+\ideal$ is a unit of $R$ and $\theta_i\Fc\in\ideal$.
\end{proof}

\subsection{Canonical derivations and conjugated operators}\label{subsec:canonical-derivations}
The transported Euler derivations and their conjugates by the period are defined next. For $1\le i\le d$ put
\begin{equation}\label{eq:canonical-derivations}
 \dq_i=\sum_{j=1}^{d}(\Jm^{-1})_{ij}\,\theta_j,\qquad \nabla_i(Y)=\Fc\cdot\dq_i\bigl(Y/\Fc\bigr),
\end{equation}
acting on $\Qp[[\xb]]$ and on $\Mlog$. Each $\dq_i$ is a derivation, and $\nabla_i$ is a first-order operator; the two must be distinguished. Let $\tilde\theta_i=\tilde x_i\,\partial/\partial\tilde x_i$ on $\Qp[[\xt]]$.

\begin{lemma}[Transport]\label{lem:transport}
The following statements hold.
\begin{enumerate}
\item[(a)] $\dq_i(\log Q_k)=\delta_{ik}$ for all $i,k$.
\item[(b)] For every $\widetilde h\in\Qp[[\xt]]$, $\dq_i\bigl(\widetilde h(\Qb)\bigr)=(\tilde\theta_i\widetilde h)(\Qb)$.
\item[(c)] The derivations $\dq_i$ commute on $\Mlog$. The operators $\nabla_i$ commute on $\Mlog$ and satisfy
\begin{equation}\label{eq:nabla-rule}
 \nabla_iY=\dq_iY-\frac{\dq_i\Fc}{\Fc}\,Y,\qquad \nabla_i(hY)=(\dq_ih)\,Y+h\,\nabla_iY\qquad(h\in\Qp[[\xb]],\ Y\in\Mlog).
\end{equation}
\item[(d)] The operators $\dq_i$ and $\nabla_i$ map $R$ to $R$ with norm at most one.
\item[(e)] On $\Mlog$,
\begin{equation}\label{eq:change-derivations}
 \theta_i=\omega_i+\sum_{j=1}^{d}\Jm_{ij}\,\nabla_j\qquad(1\le i\le d).
\end{equation}
Here $\omega_i$ denotes multiplication by that series; each $\Jm_{ij}$ multiplies after $\nabla_j$ has acted.
\end{enumerate}
\end{lemma}
\begin{proof}
(a) By~\eqref{eq:log-jacobian}, $\dq_i(\log Q_k)=\sum_j(\Jm^{-1})_{ij}\,\theta_j(\log Q_k)=\sum_j(\Jm^{-1})_{ij}\Jm_{jk}=\delta_{ik}$.

(b) For a monomial, $\theta_j(\Qb^{\nb})=\Qb^{\nb}\sum_kn_k\,\theta_jQ_k/Q_k$, and $\theta_jQ_k/Q_k=\theta_j(x_kE_k)/(x_kE_k)=\delta_{jk}+\theta_jE_k/E_k=\Jm_{jk}$ by Lemma~\ref{lem:jacobian}. Hence $\theta_j(\Qb^{\nb})=\sum_k\Jm_{jk}\,(\tilde\theta_k\xt^{\nb})(\Qb)$, because $\tilde\theta_k\xt^{\nb}=n_k\xt^{\nb}$. Now let $\widetilde h=\sum_{\nb}\tilde h_{\nb}\xt^{\nb}\in\Qp[[\xt]]$. Each $Q_k$ lies in $\ideal$, so $\Qb^{\nb}\in\ideal^{|\nb|}$, and the coefficient of $\xb^{\kb}$ in $\widetilde h(\Qb)=\sum_{\nb}\tilde h_{\nb}\Qb^{\nb}$ involves only the finitely many $\nb$ with $|\nb|\le|\kb|$. The operator $\theta_j$ multiplies the coefficient of $\xb^{\kb}$ by $k_j$, so it can be applied term by term: $\theta_j(\widetilde h(\Qb))=\sum_{\nb}\tilde h_{\nb}\theta_j(\Qb^{\nb})$. Likewise $(\tilde\theta_k\widetilde h)(\Qb)=\sum_{\nb}\tilde h_{\nb}n_k\Qb^{\nb}$, and multiplication by $\Jm_{jk}\in R$ commutes with these formally convergent sums. Multiplying the monomial identity by $\tilde h_{\nb}$ and summing over $\nb$ gives $\theta_j(\widetilde h(\Qb))=\sum_k\Jm_{jk}\,(\tilde\theta_k\widetilde h)(\Qb)$ for all $\widetilde h$. Multiplying by $\Jm^{-1}$ gives~(b).

(c) Every $h\in\Qp[[\xb]]$ is of the form $\widetilde h(\Qb)$ with $\widetilde h=h(\Qb^{-1}(\xt))$, so by~(b) $\dq_i\dq_jh=(\tilde\theta_i\tilde\theta_j\widetilde h)(\Qb)$, which is symmetric in $i,j$. Thus the commutator $[\dq_i,\dq_j]=\dq_i\dq_j-\dq_j\dq_i$ vanishes on $\Qp[[\xb]]$. Each $\dq_i$ satisfies the Leibniz rule $\dq_i(hY)=(\dq_ih)Y+h\,\dq_iY$ on $\Mlog$, because the $\theta_j$ do and the coefficients $(\Jm^{-1})_{ij}$ do not depend on $Y$. Applying it twice,
\[
 \dq_i\dq_j(hY)=(\dq_i\dq_jh)Y+(\dq_jh)\,\dq_iY+(\dq_ih)\,\dq_jY+h\,\dq_i\dq_jY ,
\]
and the two middle terms are symmetric in $i,j$; hence $[\dq_i,\dq_j](hY)=([\dq_i,\dq_j]h)Y+h[\dq_i,\dq_j]Y=h[\dq_i,\dq_j]Y$. As $\Mlog$ is generated over $\Qp[[\xb]]$ by $1$ and the $\log x_k$, and $[\dq_i,\dq_j](1)=0$, it is enough to show that the commutator vanishes on $\log x_k=\log Q_k-\Bc_k/\Fc$. It vanishes on $\Bc_k/\Fc\in\Qp[[\xb]]$, and on $\log Q_k$ because $\dq_j(\log Q_k)=\delta_{jk}$ is a constant by~(a). Next, $\nabla_i\nabla_jY=\Fc\,\dq_i\dq_j(Y/\Fc)$ is symmetric in $i,j$. The first formula in~\eqref{eq:nabla-rule} is the Leibniz rule applied to $\Fc\cdot\dq_i(\Fc^{-1}Y)$, with $\Fc\,\dq_i(\Fc^{-1})=-\dq_i\Fc/\Fc$; the second follows from the first.

(d) The entries of $\Jm^{-1}$ lie in $R$ and each $\theta_j$ has norm at most one on $R$ (Lemma~\ref{lem:norms}(a)), so $\dq_i$ maps $R$ to $R$ with norm at most one. Since $\Fc$ is a unit of $R$, $\dq_i\Fc/\Fc\in R$, and~\eqref{eq:nabla-rule} gives the claim for $\nabla_i$.

(e) By definition $\sum_j\Jm_{ij}\dq_j=\theta_i$. Hence, by~\eqref{eq:nabla-rule}, $\sum_j\Jm_{ij}\nabla_jY=\theta_iY-(\theta_i\Fc/\Fc)Y=\theta_iY-\omega_iY$.
\end{proof}

By part~(b), $\dq_i$ is the transport of $\tilde\theta_i$ under $\xt=\Qb(\xb)$.

\subsection{The Hessian: annihilation and covariance}\label{subsec:hessian}
The Hessian is the family of second-order operators obtained from the $\nabla_i$. Let $\Id=\{(i,j):1\le i\le j\le d\}$, and put
\begin{equation}\label{eq:hessian}
 \LL_{ij}=\nabla_i\nabla_j\quad((i,j)\in\Id),\qquad \LL h=(\LL_{ij}h)_{(i,j)\in\Id}\in R^{\Id}\quad(h\in R).
\end{equation}
The module $R^{\Id}$ carries the maximum of the Gauss norms of the components. By Lemma~\ref{lem:transport}(d), $\LL$ maps $R$ to $R^{\Id}$ with norm at most one.

\begin{lemma}[Annihilation and covariance]\label{lem:hessian-covariance}
The following statements hold.
\begin{enumerate}
\item[(a)] In $\Mlog$, for $1\le i,k\le d$, with the last two identities indexed by $(i,j)\in\Id$,
\begin{equation}\label{eq:hessian-annihilation}
 \nabla_i\Fc=0,\qquad \nabla_i\Yc_k=\delta_{ik}\,\Fc,\qquad \LL_{ij}\Fc=0,\qquad \LL_{ij}\Yc_k=0 .
\end{equation}
\item[(b)] For every $h\in R$ and every $(i,j)\in\Id$,
\begin{equation}\label{eq:hessian-covariance}
 \LL_{ij}\bigl(\lambda\,h(\Sb)\bigr)=p^2\,\lambda\cdot(\LL_{ij}h)(\Sb).
\end{equation}
\end{enumerate}
\end{lemma}
\begin{proof}
(a) By definition and Lemma~\ref{lem:transport}(a), $\nabla_i\Fc=\Fc\,\dq_i(1)=0$ and $\nabla_i\Yc_k=\Fc\,\dq_i(\log Q_k)=\delta_{ik}\Fc$. Hence $\LL_{ij}\Fc=\nabla_i(\nabla_j\Fc)=0$ and $\LL_{ij}\Yc_k=\nabla_i(\delta_{jk}\Fc)=\delta_{jk}\nabla_i\Fc=0$.

(b) Since $\Fc$ is a unit of $R$ and $\Qb^{-1}$ has coefficients in $\Zp$, the series $\widetilde h=(h/\Fc)(\Qb^{-1}(\xt))$ lies in $\Zp[[\xt]]$ and $h=\Fc\cdot\widetilde h(\Qb)$. By Lemma~\ref{lem:transport}(b),
\begin{equation}\label{eq:hessian-transport}
 \nabla_ih=\Fc\cdot(\tilde\theta_i\widetilde h)(\Qb),\qquad \LL_{ij}h=\Fc\cdot(\tilde\theta_i\tilde\theta_j\widetilde h)(\Qb).
\end{equation}
By Lemma~\ref{lem:lift}(a), $\Qb(\Sb)=\Qb^p:=(Q_1^p,\dots,Q_d^p)$, so $h(\Sb)=\Fc(\Sb)\,\widetilde h(\Qb^p)$ and, by the definition~\eqref{eq:Sigma} of $\lambda$,
\[
 \lambda\,h(\Sb)=\Fc\cdot\widetilde h(\Qb^p)=\Fc\cdot\widehat h(\Qb),\qquad \widehat h(\xt):=\widetilde h(\xt^p).
\]
On monomials, $\tilde\theta_i(\xt^{p\nb})=pn_i\,\xt^{p\nb}$, so $\tilde\theta_i\tilde\theta_j\widehat h=p^2\,(\tilde\theta_i\tilde\theta_j\widetilde h)(\xt^p)$, with two factors of $p$ also when $i=j$. Applying~\eqref{eq:hessian-transport} to $\lambda\,h(\Sb)$ and then to $h$,
\[
 \LL_{ij}\bigl(\lambda\,h(\Sb)\bigr)=p^2\,\Fc\cdot(\tilde\theta_i\tilde\theta_j\widetilde h)(\Qb^p)
 =p^2\,\lambda\cdot\Fc(\Sb)\,(\tilde\theta_i\tilde\theta_j\widetilde h)\bigl(\Qb(\Sb)\bigr)=p^2\,\lambda\cdot(\LL_{ij}h)(\Sb).\qedhere
\]
\end{proof}

The annihilations~\eqref{eq:hessian-annihilation} are consequences of the construction, and the covariance~\eqref{eq:hessian-covariance} carries no unspecified scalar: the use of the canonical coordinates fixes the normalization. The substantive statement is the factorization of the digit error through $\LL$ with bounded quotient, proved in Section~\ref{sec:error}.

\begin{example}[One variable]\label{ex:one-variable-hessian}
For $d=1$ write $\theta=\theta_1$, $\Jm=\Jm_{11}=\theta\log Q_1$ and $\omega=\omega_1$. Then $\dq=\Jm^{-1}\theta$ and, by~\eqref{eq:nabla-rule}, $\nabla Y=\Jm^{-1}\theta Y-\Jm^{-1}\omega Y=\Jm^{-1}(\theta-\omega)Y$. For $Y,Z\in\Mlog$ and $a\in R$, the Leibniz rule gives $(\theta-\omega)(aZ)=(\theta a)Z+a(\theta-\omega)Z$, and $\theta(\Jm^{-1})=-\Jm^{-2}\theta\Jm$. Hence
\[
 \nabla^2Y=\Jm^{-1}(\theta-\omega)\bigl(\Jm^{-1}(\theta-\omega)Y\bigr)
 =\Jm^{-1}\Bigl(\theta(\Jm^{-1})\,(\theta-\omega)Y+\Jm^{-1}(\theta-\omega)^2Y\Bigr),
\]
that is,
\[
 \LL_{11}=\nabla^2=\Jm^{-2}\Bigl((\theta-\omega)^2-\frac{\theta\Jm}{\Jm}\,(\theta-\omega)\Bigr),
\]
an explicit operator of order two with coefficients in $R$.
\end{example}

\section{Factorization of the digit error}\label{sec:error}

The digit multipliers of Section~\ref{sec:digit-multipliers} define an operator on power series that fixes the period and multiplies each logarithmic column by $p$. The lift $\Sb$ defines a second operator with the same two properties. Their difference is shown to be $p^2$ times a bounded operator composed with the Hessian. The argument has three parts: a calculus of operators attached to restricted symbols, the identification of the two operators on the period and its logarithmic columns, and an integral division of differential operators by the Hessian.

\subsection{Operators attached to restricted symbols}\label{subsec:symbols}
A restricted series in the auxiliary variables $\Xb$ is turned into an operator by applying Euler derivatives to the input series, substituting $\xb^p$ in the result, and then multiplying by the coefficient functions of the symbol. These coefficient functions are output coefficients: they are neither differentiated nor subjected to that substitution. For $h=\sum_{\nb}h_{\nb}\xb^{\nb}\in\Qp[[\xb]]$ and $\alpha\in\N^d$ write
\[
 \theta^\alpha h=\theta_1^{\alpha_1}\cdots\theta_d^{\alpha_d}h=\sum_{\nb}\nb^\alpha h_{\nb}\xb^{\nb},\qquad h^{[p]}(\xb)=h(\xb^p)=\sum_{\nb}h_{\nb}\xb^{p\nb},
\]
with $\nb^\alpha=\prod_in_i^{\alpha_i}$ and $0^0=1$. On the module $\Mlog$ of Section~\ref{subsec:log-module}, the Leibniz rule gives
\begin{equation}\label{eq:theta-log}
 \theta^\alpha(h\log x_k)=(\theta^\alpha h)\log x_k+\alpha_k\,\theta^{\alpha-\eb_k}h,
\end{equation}
where the last term is absent when $\alpha_k=0$, and the substitution is extended by $\log(x_k^p)=p\log x_k$:
\[
 \Bigl(h_0+\sum_kh_k\log x_k\Bigr)^{[p]}=h_0^{[p]}+p\sum_kh_k^{[p]}\log x_k .
\]
Then $(hY)^{[p]}=h^{[p]}Y^{[p]}$ for $h\in\Qp[[\xb]]$ and $Y\in\Mlog$.

\begin{definition}[Operator of a symbol]\label{def:Op}
Let $\Theta=\sum_\alpha\tau_\alpha\Xb^\alpha\in R\langle\Xb\rangle$, and write $\Theta(\xb,\nb)\in R$ for its value at $\Xb=\nb\in\N^d$ (Lemma~\ref{lem:norms}(d)).
\begin{enumerate}
\item[(i)] For $h=\sum_{\nb}h_{\nb}\xb^{\nb}\in\Qp[[\xb]]$ put
\[
 \Op_\Theta(h)=\sum_{\nb\in\N^d}h_{\nb}\,\Theta(\xb,\nb)\,\xb^{p\nb}\in\Qp[[\xb]].
\]
\item[(ii)] For $Y=h_0+\sum_kh_k\log x_k\in\Mlog$ put
\[
 \Op_\Theta(Y)=\Op_\Theta(h_0)+\sum_{k=1}^{d}\Bigl(p\,\Op_\Theta(h_k)\log x_k+\Op_{\partial_{X_k}\Theta}(h_k)\Bigr)\in\Mlog .
\]
\end{enumerate}
\end{definition}

The sum in~(i) is formally convergent: the term of index $\nb$ is a multiple of $\xb^{p\nb}$, so the coefficient of a given monomial $\xb^{\kb}$ involves only the finitely many $\nb$ with $pn_i\le k_i$ for all $i$. No bound on the coefficients of $h$ is needed. For example, when $\Theta(\xb,\Xb)=x_iX_i$ and $h=x_i$, the definition gives
\[
 \Op_{x_iX_i}(x_i)=x_i\cdot1\cdot x_i^p=x_i^{p+1}.
\]
The output factor $x_i$ remains outside the differentiation and the substitution.

\begin{lemma}[Properties of $\Op_\Theta$]\label{lem:Op}
Let $\Theta=\sum_\alpha\tau_\alpha\Xb^\alpha\in R\langle\Xb\rangle$.
\begin{enumerate}
\item[(a)] $\Op_\Theta$ is $\Qp$-linear on $\Qp[[\xb]]$ and on $\Mlog$, and $\Op_{\Theta+\Theta'}=\Op_\Theta+\Op_{\Theta'}$. For $a\in R$, one also has $\Op_{a\Theta}(Y)=a\,\Op_\Theta(Y)$ for every $Y\in\Mlog$.
\item[(b)] For $h\in R[1/p]$, $\norm{\Op_\Theta(h)}\le\norm\Theta\,\norm h$. In particular $\Op_\Theta$ maps $R$ to $R$ with norm at most $\norm\Theta$.
\item[(c)] For $h\in R[1/p]$, $\Op_\Theta(h)=\sum_\alpha\tau_\alpha\cdot(\theta^\alpha h)^{[p]}$, the series converging in the Gauss norm.
\item[(d)] For $Y\in\Mlog$, $\Op_\Theta(Y)=\sum_\alpha\tau_\alpha\cdot(\theta^\alpha Y)^{[p]}$, the series converging coefficientwise.
\end{enumerate}
\end{lemma}
\begin{proof}
(a) Linearity follows term by term from Definition~\ref{def:Op}, since evaluation and $\partial_{X_k}$ are additive in $\Theta$. For $a\in R$, one has $(a\Theta)(\xb,\nb)=a(\xb)\Theta(\xb,\nb)$ and $\partial_{X_k}(a\Theta)=a\,\partial_{X_k}\Theta$, because $a$ is independent of $\Xb$. Substituting these identities in both parts of the definition proves the last assertion.

(b) A coefficient of $\Op_\Theta(h)$ is a finite sum of products of some $h_{\nb}$ with a coefficient of $\Theta(\xb,\nb)$, and $\norm{\Theta(\xb,\nb)}\le\norm\Theta$ by Lemma~\ref{lem:norms}(d). Each such product has absolute value at most $\norm h\,\norm\Theta$, so by the ultrametric inequality the coefficient has absolute value at most $\norm h\,\norm\Theta$.

(c) The term of index $\alpha$ has norm at most $\norm{\tau_\alpha}\norm h$, which tends to zero, so the series converges in norm. The coefficient of $\xb^{\kb}$ in the partial sum over $|\alpha|\le K$ is
\[
 \sum_{\nb:\,p\nb\le\kb}h_{\nb}\sum_{|\alpha|\le K}\nb^\alpha\,[\xb^{\kb-p\nb}]\tau_\alpha ,
\]
where $[\xb^{\boldsymbol j}]\,y$ denotes the coefficient of $\xb^{\boldsymbol j}$ in a series $y$, and $p\nb\le\kb$ is meant componentwise. The outer sum is finite. For fixed $\nb$, the series $\Theta(\xb,\nb)=\sum_\alpha\tau_\alpha\nb^\alpha$ converges in $R$ by Lemma~\ref{lem:norms}(d), and the coefficient of a fixed monomial is a linear map $R\to\Zp$ with $|[\xb^{\boldsymbol j}]\,y|_p\le\norm y$, hence continuous; so as $K\to\infty$ the inner sum tends to $[\xb^{\kb-p\nb}]\Theta(\xb,\nb)$. By Definition~\ref{def:Op}(i), the limit $\sum_{p\nb\le\kb}h_{\nb}[\xb^{\kb-p\nb}]\Theta(\xb,\nb)$ is the coefficient of $\xb^{\kb}$ in $\Op_\Theta(h)$.

(d) First let $Y=h\in\Qp[[\xb]]$, with no boundedness assumption. For a fixed output multiindex $\kb$, put
\[
 \bar h_{\kb}=\max_{p\nb\le\kb}|h_{\nb}|_p<\infty.
\]
There are finitely many indices in this maximum. The coefficient calculation in~(c) remains valid, and each term of its sum over $\alpha$ satisfies
\[
 \left|[\xb^{\kb}]\bigl(\tau_\alpha(\theta^\alpha h)^{[p]}\bigr)\right|_p
 \le \norm{\tau_\alpha}\,\bar h_{\kb}\longrightarrow0.
\]
The finite sum over $\nb$ can therefore be interchanged with the convergent sum over $\alpha$. As in~(c), the resulting coefficient is that of $\Op_\Theta(h)$. This treats the scalar component of an arbitrary element of $\Mlog$.

It remains to treat $Y=h\log x_k$. By~\eqref{eq:theta-log},
\[
 \tau_\alpha\cdot(\theta^\alpha Y)^{[p]}=p\,\tau_\alpha\,(\theta^\alpha h)^{[p]}\log x_k+\alpha_k\,\tau_\alpha\,(\theta^{\alpha-\eb_k}h)^{[p]},
\]
where the second term is omitted when $\alpha_k=0$. The scalar case just proved identifies the sum of the first terms as $p\,\Op_\Theta(h)\log x_k$. For the second terms, $\alpha_k\nb^{\alpha-\eb_k}$ is an integer whenever $\alpha_k\ge1$, so their coefficients have the same bound $\norm{\tau_\alpha}\bar h_{\kb}$. The coefficient of $\xb^{\kb}$ in their partial sum is
\[
 \sum_{p\nb\le\kb}h_{\nb}
 \sum_{\substack{|\alpha|\le K\\ \alpha_k\ge1}}
 \alpha_k\nb^{\alpha-\eb_k}[\xb^{\kb-p\nb}]\tau_\alpha .
\]
By Lemma~\ref{lem:norms}(c),(d),
\[
 \sum_{\alpha:\,\alpha_k\ge1}\alpha_k\tau_\alpha\nb^{\alpha-\eb_k}
 =(\partial_{X_k}\Theta)(\xb,\nb).
\]
Thus the second sum converges coefficientwise to $\Op_{\partial_{X_k}\Theta}(h)$. Definition~\ref{def:Op}(ii) and linearity now prove~(d) for every element of $\Mlog$.
\end{proof}

\subsection{The digit symbol and the lift symbol}\label{subsec:two-symbols}
Two symbols are now compared. The first encodes the subdivision of an index into its digits; the second encodes substitution by the canonical lift. With $\Ac_{\ab}$ as in~\eqref{eq:Ra}, $\lambda$ as in~\eqref{eq:Sigma} and $W_i$ as in Lemma~\ref{lem:lift}, define
\begin{equation}\label{eq:symbols}
\begin{gathered}
 \Phi(\xb,\Xb)=\sum_{\ab\in\Dig}\xb^{\ab}\Ac_{\ab}(\Xb),\qquad
 \Lambda(\xb,\Xb)=\lambda(\xb)\exp\Bigl(\sum_{i=1}^{d}W_i(\xb)X_i\Bigr),\\
 \Psi=\Phi-\Lambda=\sum_{\alpha\in\N^d}\psi_\alpha(\xb)\Xb^\alpha,
\end{gathered}
\end{equation}
and the \emph{digit operator} and the \emph{error operator}
\begin{equation}\label{eq:operators}
 \PP_p=\Op_\Phi,\qquad \EE_p=\Op_\Psi .
\end{equation}

\begin{lemma}[The symbols]\label{lem:E-bound}
The series $\Phi$, $\Lambda$ and $\Psi$ belong to $R\langle\Xb\rangle$ and have norm at most one. Moreover:
\begin{enumerate}
\item[(a)] $\psi_\alpha\in p^2R$ for every $\alpha$ with $|\alpha|\ge2$, and $\norm{\psi_\alpha}\to0$ as $|\alpha|\to\infty$.
\item[(b)] $\Lambda(\xb,\nb)=\lambda\prod_iV_i^{n_i}$ for $\nb\in\N^d$, and $\partial_{X_i}\Lambda=W_i\,\Lambda$.
\item[(c)] $\PP_p$ and $\EE_p$ are $\Zp$-linear maps $R\to R$ of norm at most one.
\end{enumerate}
\end{lemma}
\begin{proof}
By Lemma~\ref{lem:digit-analytic}(b), each $\Ac_{\ab}$ lies in $\Zp\langle\Xb\rangle\subseteq R\langle\Xb\rangle$ and its coefficients of degree at least two lie in $p^2\Zp$; $\Phi$ is a finite sum of such series multiplied by monomials $\xb^{\ab}$. Hence $\Phi\in R\langle\Xb\rangle$, $\norm\Phi\le1$, and the coefficient of $\Xb^\alpha$ in $\Phi$ lies in $p^2R$ when $|\alpha|\ge2$.

Since $W_i\in pR$, Lemma~\ref{lem:padic}(b) applies to $C=R\langle\Xb\rangle$ (Lemma~\ref{lem:norms}(b)) and $y=\sum_iW_iX_i\in pC$, so the exponential converges in $R\langle\Xb\rangle$. By the multinomial theorem,
\[
 \frac1{k!}\Bigl(\sum_{i=1}^dW_iX_i\Bigr)^k=\frac1{k!}\sum_{|\alpha|=k}\frac{k!}{\alpha!}\,W^\alpha\Xb^\alpha=\sum_{|\alpha|=k}\frac{W^\alpha}{\alpha!}\,\Xb^\alpha ,
\]
with $W^\alpha=\prod_iW_i^{\alpha_i}\in p^{|\alpha|}R$ and $\alpha!=\prod_i\alpha_i!$. Extraction of the coefficient of $\Xb^\alpha$ is continuous on $R\langle\Xb\rangle$, and only the term $k=|\alpha|$ of the exponential series contains $\Xb^\alpha$; so the coefficient of $\Xb^\alpha$ in $\exp(\sum_iW_iX_i)$ is $W^\alpha/\alpha!$. By Lemma~\ref{lem:padic}(a) and $p\ge3$,
\[
 |\alpha|-\vp(\alpha!)\ \ge\ |\alpha|-\sum_{i:\,\alpha_i\ge1}\frac{\alpha_i-1}{2}=\frac{|\alpha|+\#\{i:\alpha_i\ge1\}}{2}.
\]
Here the inequality uses $\vp(\alpha_i!)\le(\alpha_i-1)/2$ for $\alpha_i\ge1$ (Lemma~\ref{lem:padic}(a) with $p\ge3$) and $\vp(0!)=0$. The left side is an integer; for $|\alpha|\ge2$ the right side is at least $(2+1)/2=\frac32$, since some $\alpha_i\ge1$, so the left side is at least $2$; and the right side is at least $|\alpha|/2$, so it tends to infinity with $|\alpha|$. Hence the coefficient $W^\alpha/\alpha!$ has valuation at least $|\alpha|-\vp(\alpha!)$, which is at least $2$ for $|\alpha|\ge2$ and tends to infinity. Since $\lambda\in R$, this gives $\Lambda\in R\langle\Xb\rangle$, $\norm\Lambda\le1$, and its coefficients of degree at least two lie in $p^2R$. The coefficient $\psi_\alpha$ of $\Xb^\alpha$ in $\Psi=\Phi-\Lambda$ is the difference of the coefficients of $\Xb^\alpha$ in $\Phi$ and in $\Lambda$. Both lie in $R$ and tend to zero as $|\alpha|\to\infty$, and both lie in $p^2R$ when $|\alpha|\ge2$. Hence $\Psi\in R\langle\Xb\rangle$, $\norm\Psi\le1$ by the ultrametric inequality, and~(a) holds.

(b) Evaluation at $\nb$ is a continuous ring homomorphism, so it commutes with the exponential series: the value of $\exp(\sum_iW_iX_i)$ at $\nb$ is $\exp(\sum_in_iW_i)=\prod_i\exp(W_i)^{n_i}=\prod_iV_i^{n_i}$ by Lemma~\ref{lem:padic}(b) and Lemma~\ref{lem:lift}(c). Termwise differentiation of the exponential series gives $\partial_{X_i}\Lambda=W_i\Lambda$.

(c) follows from Lemma~\ref{lem:Op}(a),(b).
\end{proof}

\begin{lemma}[The two operators on the period and its logarithmic columns]\label{lem:exact-annihilation}
The following statements hold.
\begin{enumerate}
\item[(a)] $\Op_\Lambda(h)=\lambda\cdot h(\Sb)$ for every $h\in\Qp[[\xb]]$. Consequently
\begin{equation}\label{eq:E-definition}
 \EE_p(h)=\PP_p(h)-\lambda\,h(\Sb)\qquad(h\in R).
\end{equation}
\item[(b)] $\PP_p(\Fc)=\Fc$ and $\PP_p(\Yc_i)=p\,\Yc_i$ for $1\le i\le d$.
\item[(c)] $\Op_\Lambda(\Fc)=\Fc$ and $\Op_\Lambda(\Yc_i)=p\,\Yc_i$ for $1\le i\le d$.
\item[(d)] $\EE_p(\Fc)=0$ and $\EE_p(\Yc_i)=0$ in $\Mlog$ for $1\le i\le d$.
\end{enumerate}
\end{lemma}
\begin{proof}
(a) By Lemma~\ref{lem:E-bound}(b) and~\eqref{eq:Sigma-monomial}, $\Lambda(\xb,\nb)\,\xb^{p\nb}=\lambda\prod_i(x_i^pV_i)^{n_i}=\lambda\,\Sb^{\nb}$. Hence $\Op_\Lambda(h)=\lambda\sum_{\nb}h_{\nb}\Sb^{\nb}=\lambda\,h(\Sb)$, both sums being formally convergent. Formula~\eqref{eq:E-definition} follows from $\Psi=\Phi-\Lambda$ and Lemma~\ref{lem:Op}(a).

(b) By definition, $\Phi(\xb,\nb)\,\xb^{p\nb}=\sum_{\ab\in\Dig}\Ac_{\ab}(\nb)\,\xb^{p\nb+\ab}$. Every $\kb\in\N^d$ is $p\nb+\ab$ for exactly one pair $(\nb,\ab)\in\N^d\times\Dig$, so by~\eqref{eq:exact-scalar}
\[
 \PP_p(\Fc)=\sum_{\nb}\sum_{\ab}A(\nb)\Ac_{\ab}(\nb)\,\xb^{p\nb+\ab}=\sum_{\nb}\sum_{\ab}A(p\nb+\ab)\,\xb^{p\nb+\ab}=\Fc .
\]
For the logarithmic column $\Yc_i=\Bc_i+\Fc\log x_i$, Definition~\ref{def:Op}(ii) gives
\[
 \PP_p(\Yc_i)=\Op_\Phi(\Bc_i)+\Op_{\partial_{X_i}\Phi}(\Fc)+p\,\Op_\Phi(\Fc)\log x_i .
\]
The last term is $p\,\Fc\log x_i$. Since $\partial_{X_i}\Phi=\sum_{\ab}\xb^{\ab}\partial_{X_i}\Ac_{\ab}$, the first two terms add up to
\[
 \sum_{\nb}\sum_{\ab}\Bigl(B_i(\nb)\Ac_{\ab}(\nb)+A(\nb)(\partial_{X_i}\Ac_{\ab})(\nb)\Bigr)\xb^{p\nb+\ab}=\sum_{\nb}\sum_{\ab}p\,B_i(p\nb+\ab)\,\xb^{p\nb+\ab}=p\,\Bc_i
\]
by~\eqref{eq:exact-jet}. Hence $\PP_p(\Yc_i)=p\,\Yc_i$.

(c) By~(a), $\Op_\Lambda(\Fc)=\lambda\,\Fc(\Sb)=\Fc$. By Definition~\ref{def:Op}(ii), part~(a) and Lemma~\ref{lem:E-bound}(b),
\[
 \Op_\Lambda(\Yc_i)=\lambda\,\Bc_i(\Sb)+W_i\,\lambda\,\Fc(\Sb)+p\,\lambda\,\Fc(\Sb)\log x_i
 =\Fc\cdot\Bigl(\frac{\Bc_i}{\Fc}(\Sb)+W_i+p\log x_i\Bigr),
\]
where $\Op_{\partial_{X_i}\Lambda}=\Op_{W_i\Lambda}=W_i\Op_\Lambda$ was used. By~\eqref{eq:W-identity} the parenthesis equals $p\,\Bc_i/\Fc+p\log x_i$, so $\Op_\Lambda(\Yc_i)=p\,\Bc_i+p\,\Fc\log x_i=p\,\Yc_i$.

(d) follows from~(b), (c) and the additivity $\EE_p=\Op_\Phi-\Op_\Lambda$ on $\Mlog$.
\end{proof}

\subsection{Integral normal ordering}\label{subsec:normal-order}
The aim is to remove the terms of order zero and one from the error operator. Each monomial $\theta^\alpha$ is expanded in the commuting operators $\nabla_i$ of Section~\ref{sec:hessian}; the terms of order at least two can be divided on the right by some $\LL_{ij}$, and only an affine remainder is left. No denominators are introduced.

\begin{lemma}[Bounded division by the Hessian]\label{lem:normal-order}
For $\beta\in\N^d$ put $\nabla^\beta=\nabla_1^{\beta_1}\cdots\nabla_d^{\beta_d}$, with $\nabla^0$ the identity. Since the $\nabla_k$ commute on $\Mlog$ (Lemma~\ref{lem:transport}(c)), the order of the factors is irrelevant and $\nabla^\beta\nabla^{\beta'}=\nabla^{\beta+\beta'}$ for $\beta,\beta'\in\N^d$. There are series $\kappa_{\alpha,\beta}\in R$ for $\alpha,\beta\in\N^d$ with $|\beta|\le|\alpha|$; for $\beta\in\Z^d$ outside this range, that is, with a negative component or with $|\beta|>|\alpha|$, put $\kappa_{\alpha,\beta}=0$. For each $\alpha\in\N^d$ and $(i,j)\in\Id$ there is an operator $\TT_{\alpha,ij}$ of the form $Y\mapsto\sum_l y_l\cdot\nabla^{\beta^{(l)}}Y$, a finite sum with $y_l\in R$ and $\beta^{(l)}\in\N^d$, such that on $\Mlog$, and in particular on $R$,
\begin{align}
 \theta^\alpha&=\sum_{|\beta|\le|\alpha|}\kappa_{\alpha,\beta}\,\nabla^\beta,\label{eq:normal-order}\\
 \theta^\alpha&=\sum_{(i,j)\in\Id}\TT_{\alpha,ij}\,\LL_{ij}+\kappa_{\alpha,0}+\sum_{i=1}^{d}\kappa_{\alpha,\eb_i}\,\nabla_i .\label{eq:Hessian-division}
\end{align}
Here a series in front of an operator acts by multiplication after the operator. Each $\TT_{\alpha,ij}$ maps $R$ to $R$ with norm at most one, and $\TT_{\alpha,ij}=0$ when $|\alpha|\le1$.
\end{lemma}
\begin{proof}
The proof has six steps: the coefficients are defined by a recursion (Step~1), shown to be integral (Step~2) and shown to give~\eqref{eq:normal-order} (Step~3); then the terms of order at least two are grouped according to a Hessian factor (Steps~4 and~5), and the quotients are bounded (Step~6).

\emph{Step 1: the recursion.} Put $\kappa_{0,0}=1$. For $\alpha\ne0$ let $i=i_\alpha$ be the smallest index with $\alpha_i\ge1$, and define, for $|\beta|\le|\alpha|$,
\begin{equation}\label{eq:normal-recursion}
 \kappa_{\alpha,\beta}=\theta_i\kappa_{\alpha-\eb_i,\beta}+\omega_i\,\kappa_{\alpha-\eb_i,\beta}+\sum_{j=1}^{d}\Jm_{ij}\,\kappa_{\alpha-\eb_i,\beta-\eb_j},
\end{equation}
where $\kappa_{\alpha',\beta'}=0$ for $\beta'$ outside the range, by the convention of the statement. The right side involves only coefficients of index $\alpha-\eb_i$, and $|\alpha-\eb_i|=|\alpha|-1$; so~\eqref{eq:normal-recursion} defines the $\kappa_{\alpha,\beta}$ by induction on $|\alpha|$. Under the convention, the first two terms vanish when $|\beta|=|\alpha|$, and the term of index $j$ in the sum vanishes when $\beta_j=0$. For example, for $d=1$, writing $\theta=\theta_1$, $\omega=\omega_1$ and $\Jm=\Jm_{11}$, one finds $\kappa_{1,0}=\omega$, $\kappa_{1,1}=\Jm$, and
\[
 \kappa_{2,0}=\theta\omega+\omega^2,\qquad \kappa_{2,1}=\theta\Jm+2\omega\Jm,\qquad \kappa_{2,2}=\Jm^2 .
\]

\emph{Step 2: integrality.} The operator $\theta_i$ maps $R$ into $R$ (Lemma~\ref{lem:norms}(a)), $\omega_i\in\ideal\subseteq R$ and $\Jm_{ij}\in R$ (Lemma~\ref{lem:jacobian}), and $R$ is a ring. Hence, if all $\kappa_{\alpha-\eb_i,\beta'}$ lie in $R$, so do all $\kappa_{\alpha,\beta}$ given by~\eqref{eq:normal-recursion}. Induction on $|\alpha|$, starting from $\kappa_{0,0}=1$, gives $\kappa_{\alpha,\beta}\in R$ for all $\alpha,\beta$. The recursion uses only addition, multiplication in $R$ and the Euler derivations; there is no division by an integer.

\emph{Step 3: proof of~\eqref{eq:normal-order}.} The proof is by induction on $|\alpha|$. For $\alpha=0$ both sides are the identity, because $\kappa_{0,0}=1$ and $\nabla^0$ is the identity. Let $\alpha\ne0$, let $i=i_\alpha$, and assume~\eqref{eq:normal-order} for $\alpha-\eb_i$. The $\theta_k$ commute, so $\theta^\alpha=\theta_i\,\theta^{\alpha-\eb_i}$. Let $Y\in\Mlog$ and put $Z_\beta=\nabla^\beta Y\in\Mlog$. The derivation $\theta_i$ is additive on $\Mlog$ and satisfies $\theta_i(\kappa Z)=(\theta_i\kappa)Z+\kappa\,\theta_iZ$ for $\kappa\in\Qp[[\xb]]$ and $Z\in\Mlog$ (Section~\ref{subsec:log-module}). By the induction hypothesis,
\[
 \theta^\alpha Y=\theta_i\Bigl(\sum_{|\beta|\le|\alpha|-1}\kappa_{\alpha-\eb_i,\beta}Z_\beta\Bigr)
 =\sum_{|\beta|\le|\alpha|-1}\Bigl((\theta_i\kappa_{\alpha-\eb_i,\beta})Z_\beta+\kappa_{\alpha-\eb_i,\beta}\,\theta_iZ_\beta\Bigr).
\]
By~\eqref{eq:change-derivations} and $\nabla_j\nabla^\beta=\nabla^{\beta+\eb_j}$, one has $\theta_iZ_\beta=\omega_iZ_\beta+\sum_j\Jm_{ij}\nabla_jZ_\beta=\omega_iZ_\beta+\sum_j\Jm_{ij}Z_{\beta+\eb_j}$. Substituting,
\[
 \theta^\alpha Y=\sum_{|\beta|\le|\alpha|-1}\bigl(\theta_i\kappa_{\alpha-\eb_i,\beta}+\omega_i\kappa_{\alpha-\eb_i,\beta}\bigr)Z_\beta+\sum_{j=1}^{d}\ \sum_{|\beta|\le|\alpha|-1}\Jm_{ij}\,\kappa_{\alpha-\eb_i,\beta}\,Z_{\beta+\eb_j}.
\]
For fixed $j$, the map $\beta\mapsto\beta'=\beta+\eb_j$ is a bijection from $\{\beta\in\N^d:|\beta|\le|\alpha|-1\}$ onto $\{\beta'\in\N^d:\beta'_j\ge1,\ |\beta'|\le|\alpha|\}$, with inverse $\beta'\mapsto\beta'-\eb_j$. So the double sum equals $\sum_{|\beta'|\le|\alpha|}\bigl(\sum_j\Jm_{ij}\kappa_{\alpha-\eb_i,\beta'-\eb_j}\bigr)Z_{\beta'}$, where, by the convention of Step~1, the terms with $\beta'_j=0$ are zero. All sums are finite. Hence $\theta^\alpha Y=\sum_{|\beta|\le|\alpha|}\kappa_{\alpha,\beta}Z_\beta$ with $\kappa_{\alpha,\beta}$ given by~\eqref{eq:normal-recursion}. The coefficients do not depend on $Y$, so this is~\eqref{eq:normal-order} for $\alpha$. For $d=1$ and $\alpha=2$ this reads $\theta^2=(\theta\omega+\omega^2)+(\theta\Jm+2\omega\Jm)\nabla+\Jm^2\nabla^2$, which agrees with Example~\ref{ex:one-variable-hessian}, since $\nabla=\Jm^{-1}(\theta-\omega)$ there.

\emph{Step 4: a Hessian factor for each $\beta$ with $|\beta|\ge2$.} For such $\beta$ let $i(\beta)$ be the smallest index $k$ with $\beta_k\ge1$. If $\beta_{i(\beta)}\ge2$ put $j(\beta)=i(\beta)$; otherwise $\beta_{i(\beta)}=1$, and since $|\beta|\ge2$ there is a smallest index $k>i(\beta)$ with $\beta_k\ge1$, and $j(\beta)$ is this index. In both cases $i(\beta)\le j(\beta)$, so $(i(\beta),j(\beta))\in\Id$, and
\[
 \hat\beta=\beta-\eb_{i(\beta)}-\eb_{j(\beta)}\in\N^d,\qquad |\hat\beta|=|\beta|-2 :
\]
if $i(\beta)=j(\beta)$, the component of index $i(\beta)$ is $\beta_{i(\beta)}-2\ge0$; otherwise the components of indices $i(\beta)$ and $j(\beta)$ are $\beta_{i(\beta)}-1=0$ and $\beta_{j(\beta)}-1\ge0$; the other components are those of $\beta$. Since $\LL_{ij}=\nabla_i\nabla_j$ by~\eqref{eq:hessian} and the $\nabla_k$ commute,
\begin{equation}\label{eq:Hessian-factor}
 \nabla^\beta=\nabla^{\hat\beta}\,\nabla_{i(\beta)}\nabla_{j(\beta)}=\nabla^{\hat\beta}\,\LL_{i(\beta)j(\beta)} .
\end{equation}
For instance, for $d=2$: $\beta=(1,1)$ gives $(i,j)=(1,2)$, $\hat\beta=0$ and $\nabla^\beta=\LL_{12}$; $\beta=(0,3)$ gives $(i,j)=(2,2)$, $\hat\beta=(0,1)$ and $\nabla^\beta=\nabla_2\LL_{22}$. For $(i,j)\in\Id$ let
\[
 \mathcal S_{ij}(\alpha)=\{\beta\in\N^d:\ 2\le|\beta|\le|\alpha|,\ (i(\beta),j(\beta))=(i,j)\}.
\]
These sets are finite, and since each $\beta$ with $|\beta|\ge2$ determines exactly one pair $(i(\beta),j(\beta))$, they are pairwise disjoint with union $\{\beta:2\le|\beta|\le|\alpha|\}$.

\emph{Step 5: the division identity.} Define
\[
 \TT_{\alpha,ij}Y=\sum_{\beta\in\mathcal S_{ij}(\alpha)}\kappa_{\alpha,\beta}\,\nabla^{\hat\beta}Y\qquad(Y\in\Mlog),
\]
which has the form stated in the lemma. By~\eqref{eq:Hessian-factor}, $\TT_{\alpha,ij}\LL_{ij}Y=\sum_{\beta\in\mathcal S_{ij}(\alpha)}\kappa_{\alpha,\beta}\nabla^{\hat\beta}\LL_{ij}Y=\sum_{\beta\in\mathcal S_{ij}(\alpha)}\kappa_{\alpha,\beta}\nabla^\beta Y$. Summing over $(i,j)\in\Id$ and using the partition of Step~4,
\[
 \sum_{(i,j)\in\Id}\TT_{\alpha,ij}\LL_{ij}Y=\sum_{2\le|\beta|\le|\alpha|}\kappa_{\alpha,\beta}\nabla^\beta Y .
\]
The terms of~\eqref{eq:normal-order} with $|\beta|=0$ and $|\beta|=1$ are $\kappa_{\alpha,0}Y$ and $\sum_i\kappa_{\alpha,\eb_i}\nabla_iY$. Adding the three groups gives~\eqref{eq:Hessian-division}. If $|\alpha|\le1$, no $\beta$ satisfies $2\le|\beta|\le|\alpha|$, so every $\mathcal S_{ij}(\alpha)$ is empty and $\TT_{\alpha,ij}=0$. In the example of Step~1, $\TT_{2,11}=\Jm^2$ and $\theta^2=\Jm^2\LL_{11}+(\theta\omega+\omega^2)+(\theta\Jm+2\omega\Jm)\nabla$.

\emph{Step 6: the norm bound.} Let $w\in R$. By Lemma~\ref{lem:transport}(d), $\nabla_kw\in R$ and $\norm{\nabla_kw}\le\norm w$ for each $k$; by induction on $|\beta'|$, $\norm{\nabla^{\beta'}w}\le\norm w$ for every $\beta'\in\N^d$. Since $\kappa_{\alpha,\beta}\in R$ has norm at most one, submultiplicativity (Lemma~\ref{lem:norms}(a)) gives $\norm{\kappa_{\alpha,\beta}\nabla^{\hat\beta}w}\le\norm w$. The Gauss norm satisfies the ultrametric inequality $\norm{\sum_lh_l}\le\max_l\norm{h_l}$ for every finite family $(h_l)$ in $R$, because $|\cdot|_p$ does coefficientwise. Hence $\norm{\TT_{\alpha,ij}w}\le\norm w$. This bound does not depend on the number of terms of $\TT_{\alpha,ij}$ or on its order, which is at most $|\alpha|-2$; both grow with $|\alpha|$, and the uniformity in $\alpha$ is what allows the summation over $\alpha$ in Proposition~\ref{prop:factorization}.
\end{proof}

\subsection{The factorization}\label{subsec:factorization}
The division of Lemma~\ref{lem:normal-order} is now summed against the coefficients of the error symbol. The terms of differential order at least two have coefficients divisible by $p^2$. After this factor is removed, the quotient operators still converge because the divided coefficients tend to zero. The affine remainder vanishes because the error operator annihilates the period and its logarithmic columns.

\begin{proposition}[Integral factorization of the digit error]\label{prop:factorization}
There are $\Zp$-linear maps $\KK_{ij}\colon R\to R$, $(i,j)\in\Id$, of norm at most one, such that
\begin{equation}\label{eq:factorization}
 \EE_p(h)=p^2\sum_{(i,j)\in\Id}\KK_{ij}\bigl(\LL_{ij}h\bigr)\qquad(h\in R).
\end{equation}
\end{proposition}
\begin{proof}
For $w\in R$ define
\begin{equation}\label{eq:K-construction}
\begin{gathered}
 \KK_{ij}(w)=\sum_{|\alpha|\ge2}\frac{\psi_\alpha}{p^2}\cdot\bigl(\TT_{\alpha,ij}w\bigr)^{[p]},\\
 \rho_0=\sum_{\alpha}\psi_\alpha\,\kappa_{\alpha,0}^{[p]},\qquad
 \rho_k=\sum_{\alpha}\psi_\alpha\,\kappa_{\alpha,\eb_k}^{[p]}\quad(1\le k\le d).
\end{gathered}
\end{equation}
By Lemma~\ref{lem:E-bound}(a), $\psi_\alpha/p^2\in R$ for $|\alpha|\ge2$ and $\norm{\psi_\alpha}\to0$; by Lemma~\ref{lem:normal-order}, $\norm{\TT_{\alpha,ij}w}\le\norm w$ and $\kappa_{\alpha,\beta}\in R$; and the substitution $w\mapsto w^{[p]}$ has norm at most one. Since only finitely many $\alpha$ have a given degree, the three series converge in the Gauss norm, $\rho_0,\rho_k\in R$, and $\KK_{ij}$ is a $\Zp$-linear map $R\to R$ of norm at most one.
More explicitly, for an integer $\ell\ge2$ and $w\in R$,
\[
 \left\|\KK_{ij}(w)-
 \sum_{2\le|\alpha|\le\ell}\frac{\psi_\alpha}{p^2}
       \bigl(\TT_{\alpha,ij}w\bigr)^{[p]}\right\|
 \le \norm w\sup_{|\alpha|>\ell}\norm{\psi_\alpha/p^2}.
\]
The supremum tends to zero as $\ell\to\infty$, independently of $w$ in the unit ball. Thus the partial sums converge in operator norm; neither their bound nor their definition involves a truncation level. The coefficients $\psi_\alpha/p^2$ are output coefficients and remain outside the substitution $[p]$.

\emph{Step 1: an identity with affine remainder.} Let $h\in R$. By Lemma~\ref{lem:Op}(c) and~\eqref{eq:Hessian-division},
\[
 \EE_p(h)=\sum_\alpha\psi_\alpha\cdot(\theta^\alpha h)^{[p]}
 =\sum_\alpha\psi_\alpha\Bigl(\sum_{(i,j)\in\Id}\bigl(\TT_{\alpha,ij}\LL_{ij}h\bigr)^{[p]}+\kappa_{\alpha,0}^{[p]}\,h^{[p]}+\sum_{k}\kappa_{\alpha,\eb_k}^{[p]}\,(\nabla_kh)^{[p]}\Bigr).
\]
Here the substitution $w\mapsto w^{[p]}$ was applied to~\eqref{eq:Hessian-division} evaluated at $h$; it is additive and multiplicative, so $(\kappa_{\alpha,0}h)^{[p]}=\kappa_{\alpha,0}^{[p]}h^{[p]}$ and $(\kappa_{\alpha,\eb_k}\nabla_kh)^{[p]}=\kappa_{\alpha,\eb_k}^{[p]}(\nabla_kh)^{[p]}$. Each of the three parts is a series whose term of index $\alpha$ has norm at most $\norm{\psi_\alpha}\norm h$, by Lemma~\ref{lem:normal-order}, $\kappa_{\alpha,\beta}\in R$ and Lemma~\ref{lem:transport}(d); since $\norm{\psi_\alpha}\to0$, each part converges and the sum may be split. In the first part only $|\alpha|\ge2$ contributes, because $\TT_{\alpha,ij}=0$ for $|\alpha|\le1$, and there $\psi_\alpha=p^2\cdot(\psi_\alpha/p^2)$ with $\psi_\alpha/p^2\in R$. Exchanging the finite sum over $(i,j)\in\Id$ with the convergent sum over $\alpha$,
\[
 \sum_{\alpha}\psi_\alpha\sum_{(i,j)\in\Id}\bigl(\TT_{\alpha,ij}\LL_{ij}h\bigr)^{[p]}=p^2\sum_{(i,j)\in\Id}\ \sum_{|\alpha|\ge2}\frac{\psi_\alpha}{p^2}\bigl(\TT_{\alpha,ij}(\LL_{ij}h)\bigr)^{[p]}=p^2\sum_{(i,j)\in\Id}\KK_{ij}(\LL_{ij}h),
\]
by~\eqref{eq:K-construction} with $w=\LL_{ij}h\in R$. The other two parts are $\rho_0\cdot h^{[p]}$ and $\sum_k\rho_k\cdot(\nabla_kh)^{[p]}$ by~\eqref{eq:K-construction}. Therefore
\begin{equation}\label{eq:affine-remainder}
 \EE_p(h)=p^2\sum_{(i,j)\in\Id}\KK_{ij}\bigl(\LL_{ij}h\bigr)+\rho_0\cdot h^{[p]}+\sum_{k=1}^{d}\rho_k\cdot(\nabla_kh)^{[p]}\qquad(h\in R).
\end{equation}

\emph{Step 2: $\rho_0=0$.} Apply~\eqref{eq:affine-remainder} to $h=\Fc$. By Lemma~\ref{lem:exact-annihilation}(d) the left side is zero, and by~\eqref{eq:hessian-annihilation} $\LL_{ij}\Fc=0$ and $\nabla_k\Fc=0$. Hence $\rho_0\cdot\Fc^{[p]}=0$. Since $\Fc^{[p]}=\Fc(\xb^p)$ has constant term one, it is a unit of $R$, and $\rho_0=0$.

\emph{Step 3: $\rho_k=0$.} Fix $k$. By~\eqref{eq:normal-order} in $\Mlog$ and~\eqref{eq:hessian-annihilation}, for every $\alpha$
\[
 \theta^\alpha\Yc_k=\kappa_{\alpha,0}\,\Yc_k+\kappa_{\alpha,\eb_k}\,\Fc ,
\]
because $\nabla_l\Yc_k=\delta_{lk}\Fc$ and $\nabla^\beta\Yc_k=0$ for $|\beta|\ge2$. Applying the substitution and Lemma~\ref{lem:Op}(d),
\[
 \EE_p(\Yc_k)=\sum_\alpha\psi_\alpha\cdot(\theta^\alpha\Yc_k)^{[p]}=\sum_\alpha\Bigl(\psi_\alpha\kappa_{\alpha,0}^{[p]}\cdot\Yc_k^{[p]}+\psi_\alpha\kappa_{\alpha,\eb_k}^{[p]}\cdot\Fc^{[p]}\Bigr),
\]
with coefficientwise convergence. Multiplication of a norm-convergent series in $R$ by a fixed element of $\Mlog$ is coefficientwise convergent, because each coefficient of a product is a finite sum of products of coefficients. Therefore the right side equals $\rho_0\cdot\Yc_k^{[p]}+\rho_k\cdot\Fc^{[p]}=\rho_k\cdot\Fc^{[p]}$ by Step~2. The left side is zero by Lemma~\ref{lem:exact-annihilation}(d), and $\Fc^{[p]}$ is a unit, so $\rho_k=0$.

With $\rho_0=\rho_1=\dots=\rho_d=0$, identity~\eqref{eq:affine-remainder} is~\eqref{eq:factorization}.
\end{proof}

The factor $p^2$ in~\eqref{eq:factorization} comes from the coefficients of the error symbol in degrees at least two, and the exact annihilation of $\Fc,\Yc_1,\dots,\Yc_d$ removes the terms of lower order. The operators $\KK_{ij}$ are never applied to a logarithmic column: in Step~3 the Hessian of $\Yc_k$ vanishes in each finite identity before any summation. The maps $\KK_{ij}$ depend on the factorial data and on $p$, and on nothing else; in particular they do not depend on a truncation level.

\section{Total-degree truncations and the carry estimate}\label{sec:overflow}

Proposition~\ref{prop:factorization} concerns the digit operator on all of $R$. On a total-degree truncation it produces an additional boundary term: a digit subdivision sends $\nb$ to $\kb=p\nb+\ab$ with $0\le a_i<p$, so the condition $|\nb|<M$ becomes $\sum_i\lfloor k_i/p\rfloor<M$, which is weaker than $|\kb|<pM$ as soon as $|\ab|\ge p$ is possible. The boundary term is determined exactly, and its valuation is bounded.

\subsection{The boundary term}\label{subsec:overflow-identity}
The image of a truncation under the digit operator is computed first. For an integer $M\ge1$ define the \emph{boundary term}
\begin{equation}\label{eq:overflow-polynomial}
 O_M(\xb)=\sum_{\substack{\kb\in\N^d:\ \sum_i\lfloor k_i/p\rfloor<M\\ |\kb|\ge pM}}A(\kb)\,\xb^{\kb}.
\end{equation}

\begin{lemma}[Exact truncation identity]\label{lem:overflow-identity}
For every $M\ge1$,
\begin{equation}\label{eq:overflow-identity}
 \PP_p(\Fc_M)=\Fc_{pM}+O_M .
\end{equation}
The sum~\eqref{eq:overflow-polynomial} is finite: its indices satisfy $pM\le|\kb|\le p(M-1)+d(p-1)$. In particular $O_M=0$ when $d=1$.
\end{lemma}
\begin{proof}
By the definition of $\PP_p=\Op_\Phi$ and by~\eqref{eq:exact-scalar},
\[
 \PP_p(\Fc_M)=\sum_{|\nb|<M}A(\nb)\sum_{\ab\in\Dig}\Ac_{\ab}(\nb)\,\xb^{p\nb+\ab}=\sum_{|\nb|<M}\sum_{\ab\in\Dig}A(p\nb+\ab)\,\xb^{p\nb+\ab}.
\]
The map $(\nb,\ab)\mapsto\kb=p\nb+\ab$ is a bijection $\N^d\times\Dig\to\N^d$ with $n_i=\lfloor k_i/p\rfloor$, so the right side is the sum of $A(\kb)\xb^{\kb}$ over all $\kb$ with $\sum_i\lfloor k_i/p\rfloor<M$. Every $\kb$ with $|\kb|<pM$ satisfies this condition, since $\sum_i\lfloor k_i/p\rfloor\le\lfloor|\kb|/p\rfloor<M$; these indices give $\Fc_{pM}$. The remaining ones are those of~\eqref{eq:overflow-polynomial}. For them $|\kb|=p|\nb|+|\ab|\le p(M-1)+d(p-1)$. If $d=1$, the conditions $\lfloor k/p\rfloor<M$ and $k\ge pM$ are incompatible.
\end{proof}

\subsection{Carry divisibility}\label{subsec:overflow-valuation}
The boundary term does not vanish for $d\ge2$. What enters the induction is its divisibility, which comes from the carries produced when the components of a boundary index are added in base $p$.

\begin{lemma}[Carry divisibility of the boundary term]\label{lem:overflow-valuation}
Let $M\ge1$. Every coefficient $A(\kb)$ occurring in~\eqref{eq:overflow-polynomial} satisfies $\vp(A(\kb))\ge c\,(\vp(M)+1)$. Consequently
\begin{equation}\label{eq:overflow-valuation}
 O_M\in p^{c(\vp(M)+1)}\Zp[\xb]\subseteq p^{2\vp(M)+2}\Zp[\xb].
\end{equation}
\end{lemma}
\begin{proof}
Fix an index $\kb$ of~\eqref{eq:overflow-polynomial} and an integer $j$ with $1\le j\le\vp(M)+1$. Since $\lfloor k_i/p^j\rfloor=\bigl\lfloor\lfloor k_i/p\rfloor/p^{j-1}\bigr\rfloor$ and a sum of floors is at most the floor of the sum,
\begin{equation}\label{eq:lower-floor}
 \sum_{i=1}^{d}\Bigl\lfloor\frac{k_i}{p^j}\Bigr\rfloor\le\Bigl\lfloor\frac{\sum_i\lfloor k_i/p\rfloor}{p^{j-1}}\Bigr\rfloor\le\Bigl\lfloor\frac{M-1}{p^{j-1}}\Bigr\rfloor=\frac{M}{p^{j-1}}-1,
\end{equation}
where the last equality holds because $p^{j-1}$ divides $M$. On the other hand $|\kb|\ge pM$ and $p^j$ divides $pM$, so
\begin{equation}\label{eq:upper-floor}
 \Bigl\lfloor\frac{|\kb|}{p^j}\Bigr\rfloor\ge\frac{pM}{p^j}=\frac{M}{p^{j-1}}.
\end{equation}
By Legendre's formula~\cite{Legendre},
\[
 \vp\binom{|\kb|}{k_1,\ldots,k_d}=\sum_{j\ge1}\Bigl(\Bigl\lfloor\frac{|\kb|}{p^j}\Bigr\rfloor-\sum_{i=1}^{d}\Bigl\lfloor\frac{k_i}{p^j}\Bigr\rfloor\Bigr).
\]
Every summand is nonnegative, because $\sum_i\lfloor k_i/p^j\rfloor\le\lfloor\sum_ik_i/p^j\rfloor$: the left side is an integer not exceeding $|\kb|/p^j$. Writing $k_i=p^j\lfloor k_i/p^j\rfloor+k_i^{(j)}$ with $0\le k_i^{(j)}<p^j$, the summand of index $j$ equals $\lfloor(k_1^{(j)}+\dots+k_d^{(j)})/p^j\rfloor$, the carry out of the $j$ lowest digits in the base-$p$ addition of $k_1,\dots,k_d$; for $d=2$ this is Kummer's theorem that the valuation of a binomial coefficient counts carries~\cite{Kummer}. By~\eqref{eq:lower-floor} and~\eqref{eq:upper-floor}, for $1\le j\le\vp(M)+1$ the summand is at least $\frac{M}{p^{j-1}}-\bigl(\frac{M}{p^{j-1}}-1\bigr)=1$. Hence the multinomial coefficient has valuation at least $\vp(M)+1$. By~\eqref{eq:integer-factorization}, $A(\kb)$ is the product of an integer and the $c$-th power of this multinomial coefficient, so $\vp(A(\kb))\ge c(\vp(M)+1)$. Finally $c=\sum_\nu m_\nu\ge2$, because $r\ge1$ and $m_\nu\ge2$, so $c(\vp(M)+1)\ge2\vp(M)+2$; this gives the second inclusion in~\eqref{eq:overflow-valuation}.
\end{proof}

\begin{example}[The boundary term is not zero, and the bound is attained]\label{ex:overflow-sharp}
Let $r=1$, $m_1=2$, so $c=2$, let $d\ge2$, and let $M=p^{j}$ with $j\ge0$. Consider the index $\kb=(pM-1,1,0,\ldots,0)$. Since $\lfloor(pM-1)/p\rfloor=M-1$ and $\lfloor1/p\rfloor=0$, one has $\sum_i\lfloor k_i/p\rfloor=M-1<M$, and $|\kb|=pM$; so $\kb$ occurs in~\eqref{eq:overflow-polynomial}. Its coefficient is
\[
 A(\kb)=\frac{(2pM)!}{((pM-1)!)^2\,(1!)^2}=\frac{(2pM)!}{((pM)!)^2}\cdot\Bigl(\frac{(pM)!}{(pM-1)!}\Bigr)^2=\binom{2pM}{pM}\,(pM)^2 .
\]
With $pM=p^{j+1}$, Example~\ref{ex:unbounded} (with $s=j+1$) shows that $\binom{2p^{j+1}}{p^{j+1}}$ is a $p$-adic unit. Hence $\vp(A(\kb))=\vp\bigl((p^{j+1})^2\bigr)=2j+2=c\,(\vp(M)+1)$, and the bound of Lemma~\ref{lem:overflow-valuation} is attained at every depth. For instance, for $p=5$, $M=5$ and $d=3$,
\[
 A(24,1,0)=\frac{50!}{(24!)^2}=79006629023595000\equiv1250\pmod{3125},
\]
and $1250=2\cdot5^4$. This shows that~\eqref{eq:overflow-identity} cannot be replaced by an identity without $O_M$, and it proves part~\textup{(iii)} of Proposition~\ref{thm:sharp}, since $O_{p^j}$ there is the polynomial~\eqref{eq:overflow-polynomial} with $M=p^j$. It does not by itself show that the exponent in Theorem~\ref{thm:main} is optimal: in the proof of that theorem the boundary term is combined with other terms, which could cancel it to higher order. Optimality is proved in Section~\ref{subsec:sharp} by a direct computation.
\end{example}

\section{A recurrence for the Hessians of truncations}\label{sec:induction}

The factorization of the digit error, the covariance of the Hessian, and the carry estimate are now combined. The induction variable is not the truncation defect itself but the Hessian of a truncation: applying $\LL$ to the propagation identity closes the recurrence through the covariance~\eqref{eq:hessian-covariance}.

\subsection{Propagation identities}\label{subsec:propagation}
The operators of Proposition~\ref{prop:factorization} are first assembled into a single one. Define
\[
 \KK\colon R^{\Id}\longrightarrow R,\qquad \KK\bigl((w_{ij})_{(i,j)\in\Id}\bigr)=\sum_{(i,j)\in\Id}\KK_{ij}(w_{ij}),
\]
which has norm at most one by the ultrametric inequality, and a $\Zp$-linear endomorphism $\MM$ of $R^{\Id}$ by
\begin{equation}\label{eq:M-operator}
 \MM(w)=\lambda\cdot w(\Sb)+\LL\bigl(\KK(w)\bigr),
\end{equation}
where $w(\Sb)$ is the componentwise substitution. Multiplication by $\lambda\in R$, substitution of $\Sb$, $\KK$ and $\LL$ all have norm at most one (Lemma~\ref{lem:norms}(a), Section~\ref{subsec:hessian}), so $\MM$ maps $R^{\Id}$ to itself with norm at most one. It depends on the factorial data and on $p$, not on a truncation level. For $M\ge1$ put
\[
 \Xi_M=\LL\,\Fc_M\in R^{\Id}.
\]

\begin{proposition}[Exact propagation identities]\label{prop:propagation}
For every integer $M\ge1$,
\begin{align}
 \Fc_{pM}-\lambda\cdot\Fc_M(\Sb)&=p^2\,\KK(\Xi_M)-O_M,\label{eq:propagation-cut}\\
 \Xi_{pM}&=p^2\,\MM(\Xi_M)-\LL\,O_M.\label{eq:propagation-Hessian}
\end{align}
\end{proposition}
\begin{proof}
The truncation $\Fc_M$ is a polynomial with coefficients in $\Z$, so it lies in $R$. By~\eqref{eq:E-definition} with $h=\Fc_M$ and by~\eqref{eq:overflow-identity},
\[
 \EE_p(\Fc_M)=\PP_p(\Fc_M)-\lambda\,\Fc_M(\Sb)=\Fc_{pM}+O_M-\lambda\,\Fc_M(\Sb).
\]
By~\eqref{eq:factorization} with $h=\Fc_M$ and the definition of $\KK$,
\[
 \EE_p(\Fc_M)=p^2\sum_{(i,j)\in\Id}\KK_{ij}(\LL_{ij}\Fc_M)=p^2\,\KK(\LL\Fc_M)=p^2\,\KK(\Xi_M).
\]
Equating the two expressions for $\EE_p(\Fc_M)$ and solving for $\Fc_{pM}-\lambda\,\Fc_M(\Sb)$ gives~\eqref{eq:propagation-cut}. Rewrite it as $\Fc_{pM}=\lambda\,\Fc_M(\Sb)+p^2\KK(\Xi_M)-O_M$, an identity between elements of $R$, and apply the linear map $\LL\colon R\to R^{\Id}$. The left side becomes $\LL\Fc_{pM}=\Xi_{pM}$. For the first term on the right, the covariance~\eqref{eq:hessian-covariance} with $h=\Fc_M$ gives, componentwise,
\[
 \LL\bigl(\lambda\,\Fc_M(\Sb)\bigr)=p^2\lambda\cdot(\LL\Fc_M)(\Sb)=p^2\lambda\cdot\Xi_M(\Sb).
\]
The second term gives $p^2\LL(\KK(\Xi_M))$, because $\KK(\Xi_M)\in R$ and $\LL$ is linear, and the third gives $-\LL\,O_M$. Hence, by the definition~\eqref{eq:M-operator} of $\MM$,
\begin{align*}
 \Xi_{pM}&=p^2\lambda\cdot\Xi_M(\Sb)+p^2\,\LL\bigl(\KK(\Xi_M)\bigr)-\LL\,O_M\\
 &=p^2\bigl(\lambda\cdot\Xi_M(\Sb)+\LL(\KK(\Xi_M))\bigr)-\LL\,O_M=p^2\,\MM(\Xi_M)-\LL\,O_M .\qedhere
\end{align*}
\end{proof}

\subsection{Induction on the depth}\label{subsec:proof-main}
The two propagation identities give Theorem~\ref{thm:main} by induction on the depth $\vp(N)$: the identity for the Hessians is iterated first, and the identity for the truncations is applied once at the end.

\begin{proof}[Proof of Theorem~\ref{thm:main}]
Write $N=N_0p^s$ with $p\nmid N_0$ and $s\ge1$. The first claim is
\begin{equation}\label{eq:Hessian-tower}
 \Xi_{N_0p^j}\in p^{2j}R^{\Id}\qquad(j\ge0).
\end{equation}
For $j=0$ this holds because $\Fc_{N_0}\in R$ and $\LL$ maps $R$ to $R^{\Id}$. Suppose~\eqref{eq:Hessian-tower} holds for some $j\ge0$, and apply~\eqref{eq:propagation-Hessian} with $M=N_0p^j$. Since $\MM$ has norm at most one, $p^2\,\MM(\Xi_{N_0p^j})\in p^{2j+2}R^{\Id}$. Since $\vp(N_0p^j)=j$, Lemma~\ref{lem:overflow-valuation} gives $O_{N_0p^j}\in p^{c(j+1)}R\subseteq p^{2j+2}R$, and $\LL$ has norm at most one, so $\LL\,O_{N_0p^j}\in p^{2j+2}R^{\Id}$. Hence $\Xi_{N_0p^{j+1}}\in p^{2(j+1)}R^{\Id}$, which completes the induction.

Now apply~\eqref{eq:propagation-cut} with $M=N_0p^{s-1}=N/p$. By~\eqref{eq:Hessian-tower} with $j=s-1$ and $\norm{\KK}\le1$, the term $p^2\,\KK(\Xi_M)$ lies in $p^{2+2(s-1)}R=p^{2s}R$. By Lemma~\ref{lem:overflow-valuation} with $\vp(M)=s-1$, $O_M\in p^{cs}R\subseteq p^{2s}R$. Therefore
\[
 \Fc_N-\lambda\cdot\Fc_{N/p}(\Sb)\in p^{2s}R .
\]
The components of $\Sb$ lie in $\ideal$, so $\Fc_{N/p}(\Sb)$ and $\Fc(\Sb)$ have constant term $A(0)=1$; they lie in $1+\ideal$ and are units of $R$. Multiplying the last relation by $\Fc_{N/p}(\Sb)^{-1}\in R$, which preserves $p^{2s}R$, and recalling $\lambda=\Fc/\Fc(\Sb)$,
\[
 \frac{\Fc_N}{\Fc_{N/p}(\Sb)}-\frac{\Fc}{\Fc(\Sb)}=\frac{\Fc_N-\lambda\cdot\Fc_{N/p}(\Sb)}{\Fc_{N/p}(\Sb)}\in p^{2s}R .
\]
Since $R=\Zp[[\xb]]$ and $2s=2\vp(N)$, this is~\eqref{eq:main}.
\end{proof}

\subsection{The unrolled recurrence}\label{subsec:unrolled}
For reference, iterating~\eqref{eq:propagation-Hessian} from $M=N_0$ gives, by induction on $s\ge0$, the closed formula
\begin{equation}\label{eq:unrolled}
 \Xi_{N_0p^s}=p^{2s}\,\MM^s(\Xi_{N_0})-\sum_{j=0}^{s-1}p^{2(s-1-j)}\,\MM^{s-1-j}\bigl(\LL\,O_{N_0p^j}\bigr),
\end{equation}
in which the summand of index $j$ lies in $p^{2(s-1-j)+c(j+1)}R^{\Id}\subseteq p^{2s}R^{\Id}$, by Lemma~\ref{lem:overflow-valuation}, $\norm{\LL}\le1$, $\norm{\MM}\le1$ and $2(s-1-j)+c(j+1)\ge2(s-1-j)+2(j+1)=2s$. Indeed, for $s=0$ the sum is empty; and if the formula holds for $s$, applying~\eqref{eq:propagation-Hessian} with $M=N_0p^s$ gives $\Xi_{N_0p^{s+1}}=p^2\MM(\Xi_{N_0p^s})-\LL O_{N_0p^s}$, which is the formula for $s+1$ after the linear map $p^2\MM$ is distributed over the sum and the term $\LL O_{N_0p^s}$ is taken as the summand $j=s$. This displays why the boundary terms do not accumulate a loss of precision: at each step the boundary term is at least as divisible as the contracted error. For $d=1$ the boundary terms vanish and~\eqref{eq:unrolled} reduces to $\Xi_{N_0p^s}=p^{2s}\MM^s(\Xi_{N_0})$.

\begin{remark}[Exactness is what permits iteration]\label{rem:exactness}
An interpolation known only modulo a fixed power $p^e$ could not be iterated to produce a modulus growing with the depth. The interpolation identities~\eqref{eq:exact-scalar}--\eqref{eq:exact-jet} and the propagation identities~\eqref{eq:propagation-cut}--\eqref{eq:propagation-Hessian} are exact, and the norm bounds on $\KK$, $\LL$ and $\MM$ are independent of the depth. These two facts, together with the carry estimate, justify arbitrarily many iterations.
\end{remark}

\section{The three symmetric families}\label{sec:applications}

Corollary~\ref{thm:BV} is deduced from Theorem~\ref{thm:main} in four steps: specialization of all variables to one, identification of the periods and logarithmic columns of the three families with specialized factorial data, identification of the lift, and passage from formal power series to the completed ordinary ring. Throughout, $n\ge1$ is the number of Laurent variables and $p$ is an odd prime.

\subsection{Equal-variable specialization}\label{subsec:specialization}
The first step is purely formal and applies to arbitrary factorial data~\eqref{eq:A}. The map
\[
 \spz\colon\Qp[[x_1,\ldots,x_d]]\longrightarrow\Qp[[z]],\qquad h\longmapsto h(z,\ldots,z),
\]
is well defined because finitely many monomials have a given total degree. It is a ring homomorphism, it maps $R$ to $\Zp[[z]]$ and $p^eR$ to $p^e\Zp[[z]]$, and it commutes with substitution: $\spz\bigl(h(y_1,\dots,y_d)\bigr)=h(\spz y_1,\dots,\spz y_d)$ for series $y_i\in\Qp[[\xb]]$ without constant term. For $d=1$ it is the identity.

The factorial data are symmetric: for a permutation $\varpi$ of $\{1,\dots,d\}$ and $\kb^\varpi=(k_{\varpi(1)},\dots,k_{\varpi(d)})$ one has $|\kb^\varpi|=|\kb|$ and $\prod_i(k_{\varpi(i)}!)^c=\prod_i(k_i!)^c$, so $A(\kb^\varpi)=A(\kb)$ by~\eqref{eq:A}; and the $i$-th component of $\kb^\varpi$ is $k_{\varpi(i)}$, so $B_i(\kb^\varpi)=B_{\varpi(i)}(\kb)$ by~\eqref{eq:B}. For $1\le i\le d$ choose $\varpi$ with $\varpi(i)=1$. Since $\kb\mapsto\kb^\varpi$ is a bijection of $\{\kb\in\N^d:|\kb|=k\}$, one gets $\sum_{|\kb|=k}B_i(\kb)=\sum_{|\kb|=k}B_i(\kb^\varpi)=\sum_{|\kb|=k}B_1(\kb)$; this sum does not depend on $i$. Put
\begin{equation}\label{eq:scalar-specialization}
 \mathfrak a_k=\sum_{|\kb|=k}A(\kb),\qquad \mathfrak b_k=\sum_{|\kb|=k}B_1(\kb),\qquad f(z)=\sum_{k\ge0}\mathfrak a_kz^k,\qquad b(z)=\sum_{k\ge0}\mathfrak b_kz^k,
\end{equation}
so that $f=\spz(\Fc)$ and $b=\spz(\Bc_i)$ for every $i$, and
\begin{equation}\label{eq:scalar-lift}
 Q(z)=z\exp\bigl(b(z)/f(z)\bigr),\qquad S(z)=Q^{-1}\bigl(Q(z)^p\bigr),\qquad f_N(z)=\sum_{0\le k<N}\mathfrak a_kz^k .
\end{equation}
Since $\spz$ commutes with the formal exponential, $Q=\spz(Q_i)$ for every $i$, and $Q(z)/z=\spz(E_i)\in1+z\Z[[z]]$ by Proposition~\ref{prop:integrality}; thus $Q^{-1}$ and $S$ are defined by Lemmas~\ref{lem:inversion} and~\ref{lem:lift} with $d=1$.

\begin{lemma}[Compatibility of the lift and the truncation]\label{lem:specialization}
For every $i$ and every $N\ge1$,
\begin{equation}\label{eq:diagonal-lift}
 \spz(\Sigma_i)=S,\qquad \spz(\Fc_N)=f_N,\qquad \spz(\lambda)=\frac{f}{f(S)} .
\end{equation}
\end{lemma}
\begin{proof}
Let $\boldsymbol y=(S,\dots,S)$ and $\boldsymbol y'=(\spz\Sigma_1,\dots,\spz\Sigma_d)$, two $d$-tuples of elements of $z\Zp[[z]]$. For every $i$, substituting $x_1=\dots=x_d=z$ and then $z=S$ in $Q_i$ is the substitution $x_1=\dots=x_d=S$, so $Q_i(\boldsymbol y)=(\spz Q_i)(S)=Q(S)$, and $Q(S)=Q^p$ by the definition~\eqref{eq:scalar-lift} of $S$ and Lemma~\ref{lem:lift}(a) with $d=1$. Since $\spz$ commutes with substitution and is a ring homomorphism, $Q_i(\boldsymbol y')=\spz\bigl(Q_i(\Sb)\bigr)=\spz(Q_i^p)=(\spz Q_i)^p=Q^p$, where $Q_i(\Sb)=Q_i^p$ is Lemma~\ref{lem:lift}(a). Thus $\Qb(\boldsymbol y)=\Qb(\boldsymbol y')=(Q^p,\dots,Q^p)$. Substituting $\xb=\boldsymbol y$ and $\xb=\boldsymbol y'$ in the identity $\Qb^{-1}(\Qb(\xb))=\xb$ of Lemma~\ref{lem:inversion} gives $\boldsymbol y=\Qb^{-1}(Q^p,\dots,Q^p)=\boldsymbol y'$. The second equality in~\eqref{eq:diagonal-lift} holds because $\spz(\xb^{\nb})=z^{|\nb|}$, so that the terms of $\Fc_N$ are exactly those specializing to degree less than $N$. The third follows from the first and $\spz(\Fc(\Sb))=f(S)$.
\end{proof}

\begin{corollary}[Specialized truncation supercongruence]\label{cor:specialized}
For any factorial data~\eqref{eq:A}, every odd prime $p$ and every positive integer $N$ divisible by $p$,
\begin{equation}\label{eq:scalar-tower}
 \frac{f(z)}{f(S(z))}\equiv\frac{f_N(z)}{f_{N/p}(S(z))}\pmod{p^{2\vp(N)}\,\Zp[[z]]}.
\end{equation}
\end{corollary}
\begin{proof}
By Theorem~\ref{thm:main}, $\Fc/\Fc(\Sb)-\Fc_N/\Fc_{N/p}(\Sb)\in p^{2\vp(N)}R$. The map $\spz$ is a ring homomorphism $R\to\Zp[[z]]$ that maps $p^eR$ into $p^e\Zp[[z]]$ and units to units, and it commutes with substitution. By Lemma~\ref{lem:specialization}, $\spz(\Fc)=f$, $\spz(\Fc_N)=f_N$, and
\[
 \spz\bigl(\Fc(\Sb)\bigr)=\Fc(\spz\Sigma_1,\dots,\spz\Sigma_d)=\Fc(S,\dots,S)=f(S),\qquad \spz\bigl(\Fc_{N/p}(\Sb)\bigr)=f_{N/p}(S),
\]
where $\Fc(S,\dots,S)=(\spz\Fc)(S)$ because substituting $z=S$ after $x_1=\dots=x_d=z$ is the substitution $x_i=S$. Applying $\spz$ to the difference above gives $f/f(S)-f_N/f_{N/p}(S)\in p^{2\vp(N)}\Zp[[z]]$, which is~\eqref{eq:scalar-tower}.
\end{proof}

The specialization sums all monomials of each total degree. It is not the extraction of diagonal coefficients, and it is compatible with total-degree truncations but not with box truncations.

\subsection{The three families as specialized factorial data}\label{subsec:families}
The second step identifies the series $F$ and $G$ of the three families~\eqref{eq:Laurent-families} with specializations. The factorial data are chosen as follows.
\begin{center}
\small
\begin{tabular}{@{}lllll@{}}
\toprule
Family in $n$ Laurent variables & $d$ & Weights & $c$ & $\mu$\\
\midrule
Hypercubic, $g_{\mathrm c}$ & $1$ & $(2,\ldots,2)$, of length $r=n$ & $2n$ & $2$\\
Simplicial, $g_{\mathrm s}$ & $1$ & $(n+1)$ & $n+1$ & $n+1$\\
Hyperoctahedral, $g_{\mathrm o}$ & $n$ & $(2)$ & $2$ & $2$\\
\bottomrule
\end{tabular}
\end{center}
With these choices, \eqref{eq:A}, \eqref{eq:B} and~\eqref{eq:scalar-specialization} give
\begin{equation}\label{eq:family-coefficients}
\begin{aligned}
 &\text{hypercubic:} & \mathfrak a_k&=\binom{2k}{k}^{n}, & \mathfrak b_k&=2n\binom{2k}{k}^{n}\bigl(H_{2k}-H_k\bigr),\\
 &\text{simplicial:} & \mathfrak a_k&=\frac{((n+1)k)!}{(k!)^{n+1}}, & \mathfrak b_k&=(n+1)\,\frac{((n+1)k)!}{(k!)^{n+1}}\bigl(H_{(n+1)k}-H_k\bigr),\\
 &\text{hyperoctahedral:} & \mathfrak a_k&=\sum_{k_1+\dots+k_n=k}\frac{(2k)!}{\prod_i(k_i!)^2}, & \mathfrak b_k&=2\sum_{k_1+\dots+k_n=k}\frac{(2k)!}{\prod_i(k_i!)^2}\bigl(H_{2k}-H_{k_1}\bigr).
\end{aligned}
\end{equation}
The series $G$ of the three families are those of~\eqref{eq:G-families}; under the geometric hypotheses of Corollary~\ref{thm:BV}(ii) they are the analytic parts of the normalized logarithmic solutions $F\log t+G$ given after~\cite[Proposition~7.6]{BV}. For the integrality of $q$ at every prime, the following part of Delaygue's work is used. For the disjoint lists $\boldsymbol\xi,\boldsymbol\zeta$ of nonzero vectors of Section~\ref{subsec:integrality} and a vector $\boldsymbol\varepsilon\in\N^d\setminus\{0\}$, put
\begin{equation}\label{eq:harmonic-series}
 \mathcal H_{\boldsymbol\varepsilon}(\xb)=\sum_{\nb\in\N^d}A_{\boldsymbol\xi,\boldsymbol\zeta}(\nb)\,H_{\boldsymbol\varepsilon\cdot\nb}\,\xb^{\nb},\qquad
 \mathcal V_{\boldsymbol\varepsilon}(\xb)=\exp\Bigl(\frac{\mathcal H_{\boldsymbol\varepsilon}(\xb)}{\sum_{\nb}A_{\boldsymbol\xi,\boldsymbol\zeta}(\nb)\xb^{\nb}}\Bigr).
\end{equation}
The argument of the exponential is a series in $\Q[[\xb]]$ without constant term, because $H_{\boldsymbol\varepsilon\cdot\boldsymbol0}=H_0=0$ and the denominator has constant term $A_{\boldsymbol\xi,\boldsymbol\zeta}(\boldsymbol0)=1$; so $\mathcal V_{\boldsymbol\varepsilon}$ is a formal exponential with constant term one. Theorem~2(i) of~\cite{Delaygue} states: \emph{under the hypotheses of the criterion recalled in Section~\ref{subsec:integrality}, $\mathcal V_{\boldsymbol\varepsilon}\in\Z[[\xb]]$ for every $\boldsymbol\varepsilon\in\N^d\setminus\{0\}$ that is dominated coordinatewise by a vector of $\boldsymbol\xi$ or of $\boldsymbol\zeta$.}

\begin{proposition}[Periods, logarithmic columns and coordinates]\label{prop:families}
Let $g$ be one of the three Laurent polynomials~\eqref{eq:Laurent-families}, with the factorial data of the table above, and let $F$, $G$, $q$ be as in~\eqref{eq:period-and-cuts}, \eqref{eq:G-families} and~\eqref{eq:q-coordinate}.
\begin{enumerate}
\item[(a)] $\CT(g^{j})=\mathfrak a_k$ if $j=\mu k$, and $\CT(g^{j})=0$ if $\mu\nmid j$. Hence $F(t)=f(t^\mu)$ and $F_{\mu N}(t)=f_N(t^\mu)$ for every $N\ge1$.
\item[(b)] $\mu\,G(t)=b(t^\mu)$.
\item[(c)] $q(t)^\mu=Q(t^\mu)$ and $q(t)\in t+t^2\Z[[t]]$. In particular, $q$ is $p$-integral for every prime $p$, also when $p\mid\mu$.
\end{enumerate}
\end{proposition}
\begin{proof}
(a) \emph{Hypercubic.} The variables $u_1,\dots,u_n$ occur in separate factors of $g_{\mathrm c}^j=\prod_i(u_i+u_i^{-1})^j$, so the constant term is the product of the constant terms of the factors, that is, the $n$-th power of the constant term of $(u+u^{-1})^j=\sum_{a=0}^{j}\binom ja u^{2a-j}$. The exponent $2a-j$ vanishes only if $j=2a$; so the constant term is $\binom{2k}{k}$ if $j=2k$ and $0$ if $j$ is odd, and $\CT(g_{\mathrm c}^{2k})=\binom{2k}{k}^n=\mathfrak a_k$. \emph{Simplicial.} Put $u_0=(u_1\cdots u_n)^{-1}$, so that $g_{\mathrm s}=u_0+u_1+\dots+u_n$. By the multinomial theorem, $g_{\mathrm s}^j$ is the sum over $j_0+\dots+j_n=j$ of $\frac{j!}{j_0!j_1!\cdots j_n!}u_0^{j_0}u_1^{j_1}\cdots u_n^{j_n}$, and the exponent of $u_i$ in this monomial is $j_i-j_0$ for $1\le i\le n$. The constant term requires $j_0=j_1=\dots=j_n=:k$, hence $j=(n+1)k$, and equals $((n+1)k)!/(k!)^{n+1}=\mathfrak a_k$. \emph{Hyperoctahedral.} By the multinomial theorem, $g_{\mathrm o}^j$ is the sum, over choices of $\alpha_i$ factors $u_i$ and $\beta_i$ factors $u_i^{-1}$ ($1\le i\le n$) with $\sum_i(\alpha_i+\beta_i)=j$, of $\frac{j!}{\prod_i\alpha_i!\beta_i!}\prod_iu_i^{\alpha_i-\beta_i}$. The exponents vanish if and only if $\alpha_i=\beta_i=:k_i$ for all $i$; then $j=2k$ with $k=k_1+\dots+k_n$, and the constant term is $\sum_{k_1+\dots+k_n=k}(2k)!/\prod_i(k_i!)^2$, which is $\mathfrak a_k=\sum_{|\kb|=k}A(\kb)$ for $d=n$ and the weight list $(2)$. In all three cases $\CT(g^j)=0$ when $\mu\nmid j$, so
\begin{align*}
 F(t)&=\sum_{k\ge0}\CT(g^{\mu k})\,t^{\mu k}=\sum_{k\ge0}\mathfrak a_k\,(t^\mu)^k=f(t^\mu),\\
 F_{\mu N}(t)&=\sum_{\mu k<\mu N}\mathfrak a_k\,t^{\mu k}=\sum_{k<N}\mathfrak a_k\,(t^\mu)^k=f_N(t^\mu).
\end{align*}

(b) Since $\sum_{j=k+1}^{\mu k}j^{-1}=H_{\mu k}-H_k$ and $\sum_{j=k_1+1}^{2k}j^{-1}=H_{2k}-H_{k_1}$, comparison of~\eqref{eq:G-families} with~\eqref{eq:family-coefficients} gives, coefficient by coefficient,
\[
 2G_{\mathrm c}(t)=\sum_k2n\binom{2k}{k}^n(H_{2k}-H_k)\,t^{2k}=b(t^2),\qquad (n+1)G_{\mathrm s}(t)=b(t^{n+1}),\qquad 2G_{\mathrm o}(t)=b(t^2).
\]

(c) By~(a) and~(b), and since substitution $z=t^\mu$ commutes with the formal exponential,
\[
 q(t)^\mu=t^\mu\exp\Bigl(\frac{\mu G(t)}{F(t)}\Bigr)
 =t^\mu\exp\Bigl(\frac{b(t^\mu)}{f(t^\mu)}\Bigr)=Q(t^\mu).
\]
Integrality of $q$ is proved without taking a $\mu$-th root. The lists of Proposition~\ref{prop:integrality} satisfy the hypotheses of the criterion, as verified there, and $A_{\boldsymbol\xi,\boldsymbol\zeta}=A$, so $\mathcal V_{\boldsymbol\varepsilon}=\exp(\mathcal H_{\boldsymbol\varepsilon}/\Fc)$ with $\mathcal H_{\boldsymbol\varepsilon}=\sum_{\nb}A(\nb)H_{\boldsymbol\varepsilon\cdot\nb}\xb^{\nb}$. In the hypercubic and simplicial cases $d=1$, the numerator list consists of the integers $2$ (repeated $n$ times), respectively of the integer $m=n+1$, and the admissible values used are $\varepsilon\in\{2,1\}$, respectively $\varepsilon\in\{m,1\}$, each at most a numerator entry. In the hyperoctahedral case the numerator list is $(2\cdot\boldsymbol1)$, with $\boldsymbol1=(1,\dots,1)\in\N^n$, and both $\boldsymbol\varepsilon=2\cdot\boldsymbol1$ and $\boldsymbol\varepsilon=\eb_1$ are dominated by it. By~\cite[Theorem~2(i)]{Delaygue}, all these $\mathcal V_{\boldsymbol\varepsilon}$ lie in $1+(\xb)\Z[[\xb]]$.

Now compare with $G/F$. In the hypercubic case, \eqref{eq:G-families} gives $G_{\mathrm c}(t)=n\sum_k\mathfrak a_k(H_{2k}-H_k)t^{2k}=n\,(\mathcal H_2-\mathcal H_1)(t^2)$; in the simplicial case $G_{\mathrm s}(t)=(\mathcal H_m-\mathcal H_1)(t^m)$; in the hyperoctahedral case $G_{\mathrm o}(t)=\sum_kt^{2k}\sum_{|\kb|=k}A(\kb)(H_{2|\kb|}-H_{k_1})=\spz(\mathcal H_{2\cdot\boldsymbol1}-\mathcal H_{\eb_1})(t^2)$, because $(2\cdot\boldsymbol1)\cdot\kb=2|\kb|$ and $\eb_1\cdot\kb=k_1$. Dividing by $F(t)=f(t^\mu)=\spz(\Fc)(t^\mu)$ and exponentiating, and using that $\exp$ turns differences into quotients and multiples into powers, one obtains the exact identities
\[
 \frac{q(t)}t=\exp\Bigl(\frac{G(t)}{F(t)}\Bigr)=
 \begin{cases}
  \bigl(\mathcal V_{2}/\mathcal V_{1}\bigr)^n(t^2),
       &\text{hypercubic},\\[3pt]
  \bigl(\mathcal V_{m}/\mathcal V_{1}\bigr)(t^m),\quad m=n+1,
       &\text{simplicial},\\[3pt]
  \spz\bigl(\mathcal V_{2\cdot\boldsymbol1}/\mathcal V_{\eb_1}\bigr)(t^2),
       &\text{hyperoctahedral}.
 \end{cases}
\]
All the $\mathcal V_{\boldsymbol\varepsilon}$ lie in $1+(\xb)\Z[[\xb]]$, so their inverses $\sum_{j\ge0}(1-\mathcal V_{\boldsymbol\varepsilon})^j$ also have integer coefficients. Equal-variable specialization and the substitutions $z=t^\mu$ preserve integral coefficients. Thus $q(t)/t\in1+t\Z[[t]]$, that is, $q(t)\in t+t^2\Z[[t]]$. All products, exponentials and substitutions here are formal; each output coefficient involves finitely many input coefficients, and no division by $\mu$ occurs.
\end{proof}

\begin{remark}[Earlier integrality results for $q$]\label{rem:q-priority}
For the hypercubic and simplicial families $d=1$, and the series $\mathcal V_2,\mathcal V_1$, respectively $\mathcal V_m,\mathcal V_1$, used above are the series $\mathcal W_L$ of Remark~\ref{rem:integrality-priority}; their integrality is therefore contained in~\cite[Theorem~1]{KRDuke}. In the simplicial case, $q(t)/t=(\mathcal V_m/\mathcal V_1)(t^m)$ is a series in $z=t^m$ whose $m$-th power is $Q(z)/z$, by part~(c); so $q(t)/t$ is the $m$-th root $(Q(z)/z)^{1/m}$, and for $m=n+1$ prime its integrality was proved by Lian and Yau~\cite{LianYauRoot}, as recorded explicitly in~\cite[Section~1.3, equation~(1.9)]{KRDuke}. The hyperoctahedral family needs the multivariable statement~\cite[Theorem~2(i)]{Delaygue}. Under the hypotheses of Corollary~\ref{thm:BV}\textup{(ii)}, the $p$-integrality of $q$ is also~\cite[Corollary~7.11]{BV}, which Beukers and Vlasenko deduce from their Cartier formula and the Dieudonn\'e--Dwork lemma; part~(c) covers every prime, including the primes dividing $\mu$.
\end{remark}

\begin{remark}[Coincidences in low dimension]\label{rem:low-dimension}
For $n=1$ the three Laurent polynomials equal $u+u^{-1}$, the three weight lists reduce to $(2)$, and the three statements coincide. For $n=2$, the monomial substitution $u'_1\mapsto u_1u_2$, $u'_2\mapsto u_1/u_2$ transforms
\[
 g_{\mathrm o}(u'_1,u'_2)=u'_1+\frac1{u'_1}+u'_2+\frac1{u'_2}\ \longmapsto\ u_1u_2+\frac1{u_1u_2}+\frac{u_1}{u_2}+\frac{u_2}{u_1}=g_{\mathrm c}(u_1,u_2),
\]
the last equality being the expansion of $(u_1+u_1^{-1})(u_2+u_2^{-1})$.
On exponents it acts by $(a,b)\mapsto(a+b,a-b)$, which is injective; so the coefficient of $u_1'^{\,a}u_2'^{\,b}$ in $g_{\mathrm o}^j$ equals the coefficient of $u_1^{a+b}u_2^{a-b}$ in $g_{\mathrm c}^j$. Taking $(a,b)=(0,0)$ shows that the constant terms of powers, hence the two periods, coincide; in terms of~\eqref{eq:family-coefficients}, this is $\sum_{k_1+k_2=k}\frac{(2k)!}{(k_1!k_2!)^2}=\binom{2k}{k}\sum_{j=0}^k\binom kj^2=\binom{2k}{k}^2$, the Vandermonde identity.

The logarithmic columns also coincide. Taking $(a,b)=(h,0)$ with an integer $h\ge0$ identifies the coefficient of $u_1'^{\,h}$ in $g_{\mathrm o}^{2k+h}$ with that of $u_1^hu_2^h$ in $g_{\mathrm c}^{2k+h}$. The first is obtained, as in the proof of Proposition~\ref{prop:families}(a), by choosing $h+j$ factors $u'_1$, $j$ factors $u_1'^{-1}$, and $k-j$ factors of each of $u'_2$ and $u_2'^{-1}$, for $0\le j\le k$; the second is the square of the coefficient of $u^h$ in $(u+u^{-1})^{2k+h}$, obtained with $k+h$ factors $u$ and $k$ factors $u^{-1}$. These coefficients are therefore
\[
 \sum_{j=0}^k\frac{(2k+h)!}{(h+j)!\,j!\,(k-j)!^2}\qquad\text{and}\qquad\binom{2k+h}{k}^2,
\]
the values at $X=h$ of the polynomials
\[
 \mathfrak c_k^{\mathrm o}(X)=\sum_{j=0}^k
   \frac{\prod_{l=j+1}^{2k}(X+l)}{j!\,(k-j)!^2},
 \qquad
 \mathfrak c_k^{\mathrm c}(X)=
   \Bigl(\frac{\prod_{l=k+1}^{2k}(X+l)}{k!}\Bigr)^2 .
\]
They agree at every integer $h\ge0$, hence identically as polynomials over $\Q$, and so do their derivatives. The logarithmic derivative of $\prod_{l=j+1}^{2k}(X+l)$ at $X=0$ is $\sum_{l=j+1}^{2k}l^{-1}=H_{2k}-H_j$. Write $\mathfrak b_k^{\mathrm o}$ and $\mathfrak b_k^{\mathrm c}$ for the coefficients in the hyperoctahedral and hypercubic rows of~\eqref{eq:family-coefficients}, respectively, with $n=2$. Differentiation at zero gives
\[
\begin{aligned}
 (\mathfrak c_k^{\mathrm o})'(0)
 &=\sum_{j=0}^k\frac{(2k)!}{j!\,j!\,(k-j)!^2}(H_{2k}-H_j)
 =\frac{\mathfrak b_k^{\mathrm o}}2,\\
 (\mathfrak c_k^{\mathrm c})'(0)
 &=2\,\frac{(2k)!}{k!\,k!}\cdot\frac{(2k)!}{k!\,k!}(H_{2k}-H_k)=2\binom{2k}{k}^2(H_{2k}-H_k)
 =\frac{\mathfrak b_k^{\mathrm c}}2,
\end{aligned}
\]
where the first line uses $\prod_{l=j+1}^{2k}l=(2k)!/j!$, writes $(k_1,k_2)=(j,k-j)$ in~\eqref{eq:family-coefficients}, and the second line uses the product rule for the square. Thus $\mathfrak b_k^{\mathrm o}=\mathfrak b_k^{\mathrm c}$ for all $k$, and the two series $b$ agree. Proposition~\ref{prop:families} then identifies $G$, $q$ and the lifts, as well as the periods, in these two cases.
\end{remark}

\subsection{The lift in the parameter \texorpdfstring{$t$}{t}}\label{subsec:proof-BV-formal}
The third step transports the scalar lift $S$ from the parameter $z=t^\mu$ to the parameter $t$. This part of the argument uses nothing from~\cite{BV} beyond the definitions of $G$ and $q$.

\begin{proof}[Proof of Corollary~\ref{thm:BV}\textup{(i)}]
By Proposition~\ref{prop:families}(c), $q(t)/t\in1+t\Z[[t]]\subseteq1+t\Zp[[t]]$ for every prime $p$, including primes dividing $\mu$. Lemma~\ref{lem:inversion} with $d=1$ and $\mathbb A=\Zp$ gives the inverse series $q^{-1}$, and Lemma~\ref{lem:lift}(a),(b), applied in one variable $t$ to the coordinate $q$, shows that $t^\sigma:=q^{-1}(q(t)^p)$ is the unique element of $t\Zp[[t]]$ with $q(t^\sigma)=q(t)^p$, and that $t^\sigma\equiv t^p\pmod p$.

Next, by Proposition~\ref{prop:families}(c),
\[
 Q\bigl((t^\sigma)^\mu\bigr)=q(t^\sigma)^\mu=q(t)^{p\mu}=Q(t^\mu)^p .
\]
Substituting $z=t^\mu$ in $Q(S(z))=Q(z)^p$ gives $Q(S(t^\mu))=Q(t^\mu)^p$ as well. Applying $Q^{-1}$ to both,
\begin{equation}\label{eq:original-lift}
 S(t^\mu)=(t^\sigma)^\mu .
\end{equation}
Let $L=\mu L'$ and $s\ge1$, and put $N=L'p^s$, so that $p\mid N$ and $\vp(N)\ge s$. Substituting $z=t^\mu$ in~\eqref{eq:scalar-tower}, which maps $p^e\Zp[[z]]$ into $p^e\Zp[[t]]$, and using Proposition~\ref{prop:families}(a) and~\eqref{eq:original-lift},
\[
 f(t^\mu)=F(t),\quad f(S(t^\mu))=F(t^\sigma),\quad f_N(t^\mu)=F_{Lp^s}(t),\quad f_{N/p}(S(t^\mu))=F_{Lp^{s-1}}(t^\sigma),
\]
one obtains~\eqref{eq:BV-intro} modulo $p^{2\vp(N)}\Zp[[t]]\subseteq p^{2s}\Zp[[t]]$.
\end{proof}

\subsection{The hypotheses of Beukers and Vlasenko}\label{subsec:geometry}
The fourth step uses a result of~\cite{BV}, and its hypotheses are verified first. In this geometric discussion, $\eb_1,\dots,\eb_n$ denote the standard basis of $\Z^n$. Let $g\in\Z[u_1^{\pm1},\dots,u_n^{\pm1}]$, with $\ub^w=\prod_iu_i^{w_i}$ for $w\in\Z^n$, let $\Delta\subset\mathbb R^n$ be its Newton polytope, the convex hull of its exponent vectors with nonzero coefficients, and let $\Gamma\subseteq\Z^n$ be the lattice generated by the exponents of $g$; all exponents of all powers of $g$ lie in $\Gamma$. A \emph{monomial substitution} is an automorphism of the Laurent polynomial ring that sends each $u_i$ to a monomial; it is given by a matrix in $\mathrm{GL}_n(\Z)$ acting on exponents. The \emph{Cartier operator} acts on Laurent polynomials in $\ub$, with coefficients $y_w$ in any ring, by
\begin{equation}\label{eq:Cartier}
 \Car\Bigl(\sum_wy_w\ub^w\Bigr)=\sum_wy_{pw}\ub^w .
\end{equation}
It extends coefficientwise in $t$ to $\Zp[\ub^{\pm1}][[t]]$ by
\[
 \Car\Bigl(\sum_{j\ge0}t^jh_j(\ub)\Bigr)
   =\sum_{j\ge0}t^j\Car(h_j(\ub)),
 \qquad h_j\in\Zp[\ub^{\pm1}].
\]
Each coefficient is a Laurent polynomial with finite support, so the extension is well defined and $t$-adically continuous. In particular, $1/(1-tg)=\sum_{j\ge0}t^jg^j$ lies in this domain.
A full-dimensional lattice polytope containing the origin in its interior is called \emph{reflexive} if every facet has a supporting equation $\ell=1$ with $\ell$ integral on the ambient lattice. In~\cite[Section~7]{BV}, $\Delta$ is assumed reflexive, and $g$ is called \emph{completely symmetric} if the only nonzero lattice points of $\Delta$ are its vertices and a finite group $\Sy$ of monomial substitutions fixing $g$, of order prime to $p$, acts transitively on the vertices; all vertices then carry the same coefficient $\gamma$, assumed to be a $p$-adic unit. The standing condition on the prime in~\cite[Theorem~7.3]{BV} is
\begin{equation}\label{eq:prime-condition}
 p\ \text{odd},\qquad p\nmid\gamma\cdot\#\Sy\cdot[\Z^n:\Gamma].
\end{equation}
The group $\Sy$, which is denoted $\mathcal G$ in~\cite{BV}, is not required to be the full group of symmetries of $g$. The lattice-point condition will be verified using $\Gamma$ as the ambient lattice. For the simplicial and hyperoctahedral families $\Gamma=\Z^n$, so this is the condition of~\cite[Section~7]{BV} as stated there. For the hypercubic family, whose support lattice has index $2^{n-1}$ in $\Z^n$, Remark~\ref{rem:lattice-change} below gives the coordinate change to an integral basis of $\Gamma$; it makes this an application of the published hypotheses and preserves Cartier at every odd prime.

\begin{proposition}[Verification of the hypotheses]\label{prop:geometry}
Let $n\ge1$ and let $g$ be one of~\eqref{eq:Laurent-families}.
\begin{enumerate}
\item[(a)] For $g_{\mathrm c}$, $\Gamma=\Gamma_{\mathrm c}:=\{w\in\Z^n:w_i\equiv w_j\pmod2\text{ for all }i,j\}$ and $[\Z^n:\Gamma_{\mathrm c}]=2^{n-1}$. For $g_{\mathrm s}$ and $g_{\mathrm o}$, $\Gamma=\Z^n$.
\item[(b)] $\Delta\cap\Gamma$ consists of $0$ and the vertices of $\Delta$; the origin is the unique point of $\Gamma$ in the interior of $\Delta$; every facet of $\Delta$ is of the form $\{\ell=1\}\cap\Delta$ for a linear form $\ell$ that takes integer values on $\Gamma$; and every vertex has coefficient $\gamma=1$ in $g$, while the constant term of $g$ is zero.
\item[(c)] Let $\Sy$ be the group of monomial substitutions generated by: the inversions $u_i\mapsto u_i^{-1}$, $1\le i\le n$, in the hypercubic case; the cyclic shift $u_i\mapsto u_{i+1}$ (indices modulo $n$) and the simultaneous inversion $\ub\mapsto\ub^{-1}$ in the hyperoctahedral case; the substitution $\varrho\colon u_i\mapsto u_{i+1}$ $(1\le i<n)$, $u_n\mapsto(u_1\cdots u_n)^{-1}$ in the simplicial case. Then $\Sy$ fixes $g$ and acts transitively on the vertices of $\Delta$, and:
\begin{center}
\small
\begin{tabular}{@{}llll@{}}
\toprule
Family & Group $\Sy$ & Order of $\Sy$ & Number of vertices\\
\midrule
Hypercubic & $(\Z/2\Z)^n$ & $2^n$ & $2^n$\\
Hyperoctahedral & $\Z/n\Z\times\Z/2\Z$ & $2n$ & $2n$\\
Simplicial & $\Z/(n+1)\Z$ & $n+1$ & $n+1$\\
\bottomrule
\end{tabular}
\end{center}
\item[(d)] Consequently, with $\Gamma$ as the ambient lattice, $g$ is completely symmetric and~\eqref{eq:prime-condition} holds with the group of~\textup{(c)} for: every odd $p$ in the hypercubic case; every odd $p\nmid n$ in the hyperoctahedral case; every odd $p\nmid n+1$ in the simplicial case. Conversely, if $p\mid n$ in the hyperoctahedral case or $p\mid n+1$ in the simplicial case, no group acting transitively on the vertices has order prime to $p$.
\end{enumerate}
\end{proposition}
\begin{proof}
(a) The exponents of $g_{\mathrm c}$ are the sign vectors $\{\pm1\}^n$. Two sign vectors that differ only in the $i$-th coordinate have difference $\pm2\eb_i$, so $2\Z^n\subseteq\Gamma$, and every sign vector is congruent to $(1,\dots,1)$ modulo $2\Z^n$; hence $\Gamma=2\Z^n+\Z(1,\dots,1)=\Gamma_{\mathrm c}$. The quotient $\Gamma_{\mathrm c}/2\Z^n$ has order $2$ and $\Z^n/2\Z^n$ has order $2^n$, which gives the index. The exponents of $g_{\mathrm s}$ and $g_{\mathrm o}$ include $\eb_1,\dots,\eb_n$.

(b) Points of $\mathbb R^n$ are written $w=(w_1,\dots,w_n)$. \emph{Hypercubic.} $\Delta=[-1,1]^n$, with facets $\pm w_i=1$. A point of $\Gamma_{\mathrm c}\cap\Delta$ has all coordinates in $\{-1,0,1\}$ and of the same parity, so it is $0$ or a sign vector. \emph{Hyperoctahedral.} $\Delta=\{w:\sum_i|w_i|\le1\}$, with the $2^n$ facets $\pm w_1\pm\dots\pm w_n=1$, one for each choice of signs, and its integer points are $0$ and $\pm\eb_i$: an integer point $w$ with $\sum_i|w_i|\le1$ has at most one nonzero coordinate, equal to $\pm1$. \emph{Simplicial.} The vertices are $\eb_1,\dots,\eb_n$ and $\eb_0:=-(1,\dots,1)$, and the facets are
\[
 \ell_0(w)=\sum_iw_i=1,\qquad \ell_j(w)=\sum_iw_i-(n+1)w_j=1\quad(1\le j\le n);
\]
indeed $\ell_0$ equals $1$ on $\eb_1,\dots,\eb_n$ and $-n$ on $\eb_0$, while $\ell_j$ equals $1$ on all vertices except $\eb_j$, where it is $-n$. A point of $\Delta$ is $w=\sum_{i=0}^{n}\chi_i\eb_i$ with $\chi_i\ge0$ and $\sum_i\chi_i=1$, so $w_i=\chi_i-\chi_0$ for $1\le i\le n$. Let $w\in\Z^n$. If some $w_i\le-1$, then $\chi_0\ge1+\chi_i\ge1$, hence $\chi_0=1$ and $w=\eb_0$. Otherwise all $w_i\ge0$ and $\sum_{i\ge1}w_i=1-(n+1)\chi_0\le1$, so $w=0$ or $w=\eb_i$ for some $i\ge1$. In all three cases the listed linear forms have integer coefficients, the vertices are not interior, and $0$ is interior. The coefficients of $g$ are read off from~\eqref{eq:Laurent-families}.

(c) \emph{Hypercubic.} The inversions $u_i\mapsto u_i^{-1}$ fix each factor $u_i+u_i^{-1}$; they commute, act on exponents by sign changes, and generate a group of order $2^n$ that is simply transitive on $\{\pm1\}^n$. \emph{Hyperoctahedral.} The cyclic shift and the simultaneous inversion permute the monomials $u_i^{\pm1}$ of $g_{\mathrm o}$ and commute. On exponents they act by a permutation matrix $\mathsf C$ of order $n$ and by $-I$. Every power of $\mathsf C$ is a permutation matrix and $-I$ is not, so $\langle\mathsf C\rangle\cap\langle-I\rangle=\{I\}$; as the two generators commute, they generate the direct product $\langle\mathsf C\rangle\times\langle-I\rangle$, of order $2n$. It is transitive on $\{\pm\eb_i\}$, since $\mathsf C^{k}\eb_1=\eb_{1+k}$ (indices modulo $n$) and $-I$ exchanges $\eb_i$ and $-\eb_i$. \emph{Simplicial.} Put $u_0=(u_1\cdots u_n)^{-1}$. The substitution $\varrho$ sends $u_i$ to $u_{i+1}$ for $1\le i<n$, $u_n$ to $u_0$, and $u_0$ to $(u_2\cdots u_n\,u_0)^{-1}=u_1$. Thus it permutes cyclically the $n+1$ monomials of $g_{\mathrm s}$, fixes $g_{\mathrm s}$, and $\varrho^{n+1}$ is the identity, so $\varrho$ is invertible of order $n+1$.

(d) Parts (a)--(c) verify the lattice-point and transitivity conditions in the ambient lattice $\Gamma$, and part~(b) gives $\gamma=1$. With $\gamma=1$, the product in~\eqref{eq:prime-condition} is $2^n\cdot2^{n-1}$, $2n$ and $n+1$ respectively. For the converse, the number of vertices divides the order of any group acting transitively on them.
\end{proof}

The larger groups of signed permutations, and of all permutations of the $n+1$ monomials of $g_{\mathrm s}$, also act transitively, but their orders would impose the stronger conditions $p>n$ and $p>n+1$. The objects $F$, $G$, $q$ and the Hasse--Witt polynomials below depend on $g$ and not on the choice of $\Sy$; for the latter this is the content of the next remark.

\begin{remark}[Excluded primes]\label{rem:excluded-primes}
Part~(i) of Corollary~\ref{thm:BV} holds for every odd prime in all three families. This includes $p\mid n$ for the hyperoctahedral family and $p\mid n+1$ for the simplicial family. Proposition~\ref{prop:families}(c) supplies an integral coordinate and hence an integral formal lift also at those primes. However, the transitive-group hypothesis of~\cite[Section~7]{BV} fails there by Proposition~\ref{prop:geometry}(d): the number of vertices, $2n$ or $n+1$, is divisible by $p$ and divides the order of every group acting transitively on them. The identification with that geometric framework and the assertion in its completed ordinary ring are therefore confined to part~(ii) of Corollary~\ref{thm:BV}. No truncation supercongruence at $p=2$ is asserted.
\end{remark}

\begin{remark}[Independence of the group]\label{rem:invariants}
For $w\in\Gamma$ let $\deg_\Delta(w)=\max(0,\max_j\ell_j(w))$, where $\ell_j=1$ are the facets; it is a nonnegative integer by Proposition~\ref{prop:geometry}(b). A Laurent polynomial $\sum_wy_w(t)\ub^w$ with coefficients in a ring $\mathcal R\subseteq\Zp[[t]]$ is \emph{admissible} if $y_w\in t^{\deg_\Delta(w)}\mathcal R$~\cite[Lemma~2.4 and Definition~2.5]{BV}. Let $\Sy$ be any group acting transitively on the vertices. An admissible $\Sy$-invariant Laurent polynomial supported in the interior of $2\Delta$ has the form $y_0(t)+t\,y_1(t)\,g$ with $y_0,y_1\in\mathcal R$. Indeed, its exponents $w\in\Gamma$ satisfy $\ell_j(w)<2$, hence $\ell_j(w)\le1$ for all $j$, so they lie in $\Delta\cap\Gamma$ and are $0$ or vertices; by transitivity the coefficients at the vertices coincide; a vertex has degree one, so this common coefficient lies in $t\,\mathcal R$; and $g$ is the sum of the monomials at the vertices.

Put $\varphi=1-tg$. For an integer $k\ge1$, the invariant module of level $k$ consists of the expressions $(k-1)!h/\varphi^k$ with $h$ admissible, $\Sy$-invariant and supported in the interior of $k\Delta$~\cite[Definitions~2.6 and~2.8]{BV}. For $k=2$, the preceding calculation gives the basis $1/\varphi^2$, $tg/\varphi^2$ used in~\cite[Section~7]{BV}, whichever transitive group is chosen. For $k=1$ the only exponent is zero, giving the basis $1/\varphi$.

Each $s\in\Sy$ acts on exponents by a matrix $\mathsf M_s\in\mathrm{GL}_n(\Z)$ that fixes $g$, hence $\Delta$; so $\mathsf M_s$ permutes the facets of $\Delta$, $\deg_\Delta(\mathsf M_sw)=\deg_\Delta(w)$, and $s$ maps admissible Laurent polynomials to admissible ones. Since $\mathsf M_s$ is invertible over $\Z$, $\mathsf M_sw\in p\Z^n$ if and only if $w\in p\Z^n$, and $\mathsf M_s^{-1}(pw)=p\,\mathsf M_s^{-1}w$; so, for a Laurent polynomial $h$ with coefficients in $\Zp[[t]]$, the coefficient of $\ub^w$ in $\Car(s\,h)$ is the coefficient of $\ub^{pw}$ in $s\,h$, that is, of $\ub^{p\mathsf M_s^{-1}w}$ in $h$, which is the coefficient of $\ub^{\mathsf M_s^{-1}w}$ in $\Car(h)$, that is, of $\ub^w$ in $s\,\Car(h)$. Thus $s$ commutes with $\Car$, and also with $t\,d/dt$, which does not involve $\ub$. Under~\eqref{eq:prime-condition}, $\#\Sy$ is a $p$-adic unit, so the averaging operator $h\mapsto(\#\Sy)^{-1}\sum_{s\in\Sy}s\,h$ has coefficients in $\Zp$; it is idempotent, has the $\Sy$-invariant elements as image, commutes with $\Car$ and $t\,d/dt$, and preserves admissibility.

For compatibility, take $\mathcal R=\Zp[[t]]$, or the $p$-adic completion of $\Zp[t,\Omega^{-1}]$ with $\Omega\in\Zp[t]$ and $\Omega(0)\in\Zp^\times$, as in~\cite[Example~2.3]{BV}. Let $\sigma'$ be a Frobenius lift on $\mathcal R$, acting on the coefficients, with $t^{\sigma'}/t^p\in1+p\mathcal R$. In particular, $\mathcal R=\Zp[[t]]$ with $t^{\sigma'}=t^p$ satisfies these conditions. The support-lattice index is prime to $p$ by~\eqref{eq:prime-condition}, with the hypercubic change of lattice detailed in the next remark. Thus~\cite[Definition~2.1 and Lemma~2.4]{BV} applies. Let $\mathfrak N$ be its admissible module and, for $a\ge0$, let $\mathfrak N^{(a)}$ be the $\mathcal R$-module generated by the images of the elements of $\mathfrak N$ under the $a$-fold iterate of $\sigma'$ acting on coefficients, so that $\mathfrak N^{(0)}=\mathfrak N$. The lemma supplies three properties: $\mathfrak N^{(a)}$ is $p$-saturated for every $a$, multiplication by $\varphi$ preserves $\mathfrak N$, and $\Car(\mathfrak N)\subseteq\mathfrak N^{(1)}$. Here $p$-saturated means that a Laurent polynomial in the module whose coefficients are all divisible by $p$ remains in the module after division by $p$.

Denote the averaging operator by $\pi_\Sy$ and put $\mathfrak N_\Sy=\pi_\Sy\mathfrak N$, with $\mathfrak N_\Sy^{(a)}$ defined from it as above. Since $\sigma'$ acts on coefficients and $\Sy$ on exponents, they commute; and each $s\in\Sy$ maps $\mathfrak N^{(a)}$ into itself, because $s$ preserves admissibility. Since $\pi_\Sy$ fixes the invariant elements and maps the $\Sy$-stable module $\mathfrak N^{(a)}$ into its invariant part,
\[
 \mathfrak N_\Sy^{(a)}=\pi_\Sy\mathfrak N^{(a)}
                  =\bigl(\mathfrak N^{(a)}\bigr)^\Sy .
\]
If $h\in\mathfrak N_\Sy^{(a)}$ has coefficients divisible by $p$, the saturation of $\mathfrak N^{(a)}$ gives $h/p\in\mathfrak N^{(a)}$; it is still invariant, since $s(h/p)=s(h)/p=h/p$. Thus $\mathfrak N_\Sy^{(a)}$ is $p$-saturated. Also $\varphi h$ is invariant whenever $h$ is, since every $s\in\Sy$ fixes $\varphi$. Finally, for $h\in\mathfrak N_\Sy$,
\[
 \Car(h)\in\mathfrak N^{(1)},
 \qquad
 \pi_\Sy\Car(h)=\Car(\pi_\Sy h)=\Car(h),
\]
so $\Car(h)\in\mathfrak N_\Sy^{(1)}$. These are precisely the three compatibility conditions. Hence the smaller transitive groups satisfy the module hypotheses used in~\cite[the paragraph preceding Definition~7.1]{BV}, as well as the lattice and orbit conditions.
\end{remark}

\begin{remark}[The support lattice of the hypercubic family]\label{rem:lattice-change}
The vectors $2\eb_1,\dots,2\eb_{n-1}$ and $(1,\dots,1)$ form a basis of $\Gamma_{\mathrm c}$, and the matrix $\mathsf B$ with these columns has determinant $2^{n-1}$. Let $\ub'=(u'_1,\dots,u'_n)$ be new Laurent variables and define the injective map $\iota_{\mathsf B}$ by $\iota_{\mathsf B}(\ub'^{\,w})=\ub^{\mathsf Bw}$ for $w\in\Z^n$. Its image is the Laurent subring with exponents in $\Gamma_{\mathrm c}$. Thus there is a unique Laurent polynomial $g'_{\mathrm c}$ with $\iota_{\mathsf B}(g'_{\mathrm c})=g_{\mathrm c}$. Its exponents generate $\Z^n$ and its Newton polytope is $\mathsf B^{-1}\Delta$. By Proposition~\ref{prop:geometry}(b), its lattice points are just the origin and its vertices; the facet forms become $w\mapsto\ell(\mathsf Bw)$ and are integral on $\Z^n$.

For a symmetry $s$ of matrix $\mathsf M_s$, one has $\mathsf M_s\Gamma_{\mathrm c}=\Gamma_{\mathrm c}$ because it permutes the support. Therefore both $\mathsf B^{-1}\mathsf M_s\mathsf B$ and its inverse carry $\Z^n$ to $\Z^n$, so
\[
 \mathsf M'_s:=\mathsf B^{-1}\mathsf M_s\mathsf B\in\mathrm{GL}_n(\Z).
\]
These matrices give monomial substitutions fixing $g'_{\mathrm c}$. Conjugation preserves the order of the group and its transitivity on the vertices. Thus $g'_{\mathrm c}$ is completely symmetric in the literal ambient-lattice sense of~\cite[Section~7]{BV}. Its support lattice is $\Z^n$, its vertex coefficient is $\gamma=1$, and its group has order $2^n$ by Proposition~\ref{prop:geometry}(c); so~\eqref{eq:prime-condition} holds for $g'_{\mathrm c}$ at every odd prime.

For odd $p$, the matrix $\mathsf B$ is invertible modulo $p$, whence $\mathsf Bw\in p\Z^n$ if and only if $w\in p\Z^n$. Applying Cartier to each monomial gives
\[
 \Car\circ\iota_{\mathsf B}=\iota_{\mathsf B}\circ\Car.
\]
In addition, for every Laurent polynomial $h$ in $\ub'$ and every $w\in\Z^n$,
\[
 [\ub^{\mathsf Bw}]\,\iota_{\mathsf B}(h)=[\ub'^{\,w}]h,
\]
where the brackets mean coefficient extraction. This follows from the injectivity of $w\mapsto\mathsf Bw$ and holds coefficientwise for a formal series in $t$. It preserves constant terms of powers, giving the same $F$, and coefficients at multiples of a vertex, giving the same normalized $G$ by the formulas following~\cite[Proposition~7.6]{BV}. The Hasse--Witt polynomials of the introduction are built from constant terms and from coefficients at the points $pv$, $v$ a vertex, of polynomials in $tg$ and $t^pg(\ub^p)$; their entries are written out in Section~\ref{subsec:HW}. Since $\iota_{\mathsf B}$ is a ring homomorphism with $\iota_{\mathsf B}(g'_{\mathrm c}(\ub'^{\,p}))=g_{\mathrm c}(\ub^p)$, the same coefficient identity preserves all these entries. Hence $F$, $G$, $q$, the lift defined by $q(t^\sigma)=q(t)^p$, and the two Hasse--Witt polynomials agree in both descriptions.
\end{remark}

\subsection{The ordinary factors}\label{subsec:HW}
The completed ordinary ring is defined by the two Hasse--Witt polynomials of the introduction, which are now written out. Let $\varphi(\ub,t)=1-t\,g(\ub)$, let $v$ be a vertex of $\Delta$, let $[\ub^w]$ denote the coefficient of $\ub^w$, and let $\CT_{\ub}=[\ub^0]$ be the constant term in $\ub$. Then $\hw^{(1)}$, $\Upsilon_p$, $\HW_2$ and $\hw^{(2)}$ are
\begin{align}
 \hw^{(1)}(t)&=\CT_{\ub}\bigl(\varphi(\ub,t)^{p-1}\bigr),\label{eq:HW-one}\\
 \Upsilon_p(\ub,t)&=2\,\varphi(\ub,t)^{p-2}\,\varphi(\ub^p,t^p)-\varphi(\ub,t)^{2p-2},\label{eq:HW-polynomial}\\
 \HW_2(t)&=\begin{pmatrix}\CT_{\ub}\Upsilon_p & t^{-p}[\ub^{pv}]\Upsilon_p\\[2pt] \CT_{\ub}(tg\Upsilon_p) & t^{-p}[\ub^{pv}](tg\Upsilon_p)\end{pmatrix},\qquad \hw^{(2)}(t)=\frac{\det\HW_2(t)}{p}.\label{eq:HW-two}
\end{align}
The polynomial $\Upsilon_p$ is the level-two polynomial of~\cite[equation~(10)]{BV} for the Laurent polynomial $\varphi$ and the auxiliary lift $t\mapsto t^p$. In~\cite[Definition~5.1]{BV} the rows of the Hasse--Witt matrix of level two correspond to the numerators $1$ and $tg$, its columns to the basis $1,\,t^pg$, and an entry is the coefficient of the column basis element in the image under the Cartier operator~\eqref{eq:Cartier} of the row numerator times $\Upsilon_p$. The Cartier operator~\eqref{eq:Cartier} sends $\ub^{pv}$ to $\ub^{v}$, and $g$ contains $\ub^v$ with the vertex coefficient one; so, in the image, the coefficient of $t^pg$ is $t^{-p}$ times the coefficient of $\ub^{pv}$ before the Cartier operator is applied. This is the convention of~\eqref{eq:HW-two}.

\begin{lemma}[Hasse--Witt polynomials]\label{lem:HW}
Let $g$ be one of~\eqref{eq:Laurent-families} and $p$ an odd prime.
\begin{enumerate}
\item[(a)] $\hw^{(1)}\in\Z[t]$, $\hw^{(1)}(0)=1$, and $\hw^{(1)}(t)\equiv F_p(t)\pmod{p\,\Z[t]}$.
\item[(b)] The entries of $\HW_2$ are polynomials in $\Z[t]$ that do not depend on the vertex $v$, and
\begin{equation}\label{eq:HW-zero}
 \HW_2(0)=\begin{pmatrix}1&\binom{2p-2}{p}-2\\[2pt]0&-\binom{2p-2}{p-1}\end{pmatrix},\qquad \vp\bigl(\det\HW_2(0)\bigr)=1 .
\end{equation}
\item[(c)] Under the hypotheses of~\cite[Section~7]{BV}, $p$ divides $\det\HW_2(t)$ in $\Zp[t]$ by~\cite[Proposition~5.7 and Lemma~7.2]{BV}. Hence $\hw^{(2)}\in\Zp[t]$ and $\hw^{(2)}(0)=-p^{-1}\binom{2p-2}{p-1}\in\Zp^\times$.
\end{enumerate}
\end{lemma}
\begin{proof}
(a) By the binomial theorem, $\hw^{(1)}(t)=\sum_{k=0}^{p-1}(-1)^k\binom{p-1}{k}\CT(g^k)\,t^k$, and $(-1)^k\binom{p-1}{k}=\prod_{i=1}^{k}\frac{i-p}{i}\equiv1\pmod p$. This congruence is also recorded at the beginning of~\cite[Section~7]{BV}.

(b) Let $\ell$ be the linear form of a facet containing $v$, so that $\ell(v)=1$ and $\ell\le1$ on $\Delta$. Every monomial $t^k\ub^w$ of $\varphi(\ub,t)$, of $\varphi(\ub^p,t^p)$ or of $tg$ satisfies $\ell(w)\le k$, and this property is preserved by products. Hence a monomial $t^k\ub^{pv}$ of $\Upsilon_p$ or of $tg\Upsilon_p$ has $k\ge\ell(pv)=p$, and the divisions by $t^p$ leave polynomials. Each element of $\Sy$ fixes $g(\ub)$ and $g(\ub^p)$, hence $\Upsilon_p$ and $tg\Upsilon_p$, which are polynomials in $t$, $g(\ub)$ and $g(\ub^p)$. It maps the vertex $v$ to a vertex $v'$, and the coefficients of $\Upsilon_p$ and of $tg\Upsilon_p$ at $\ub^{pv}$ and $\ub^{pv'}$ agree; since $\Sy$ is transitive on the vertices, the entries do not depend on $v$.

For the values at $t=0$, write $\Upsilon_p=2(1-tg)^{p-2}\bigl(1-t^pg(\ub^p)\bigr)-(1-tg)^{2p-2}$. Its value at $t=0$ is $2-1=1$. Since $(1-tg)^{p-2}$ has degree $p-2$ in $t$, the coefficients of $t^{p-1}$ and $t^p$ in $\Upsilon_p$ are, $p$ being odd,
\[
 [t^{p-1}]\Upsilon_p=-\binom{2p-2}{p-1}g^{p-1},\qquad [t^p]\Upsilon_p=-2\,g(\ub^p)+\binom{2p-2}{p}g^p .
\]
The coefficient of $\ub^{pv}$ is $1$ in $g(\ub^p)$, and it is $1$ in $g^p$ because the vertex $pv$ of $p\Delta$ is a sum of $p$ exponents of $g$ only as $v+\dots+v$. This gives the entry $\binom{2p-2}{p}-2$. The lower left entry vanishes at $t=0$ because of the factor $t$. The lower right entry at $t=0$ is the coefficient of $t^{p-1}\ub^{pv}$ in $g\Upsilon_p$, which is $-\binom{2p-2}{p-1}[\ub^{pv}]g^p=-\binom{2p-2}{p-1}$. Finally $\binom{2p-2}{p-1}=(2p-2)!/((p-1)!)^2$ has valuation $1$, because $p\le2p-2<2p$.

(c) Proposition~5.7 of~\cite{BV} states the following: if $p>j$ and the part of level $j$ of a Dwork crystal has an extended basis, then the determinant of its Hasse--Witt matrix of level $j$ is divisible by $p^{e_j}$, where $e_j=\sum_{\ell=1}^{j-1}(\mathrm{rk}_j-\mathrm{rk}_\ell)$ and $\mathrm{rk}_\ell$ is the rank of the part of level $\ell$. For level two, an \emph{extended basis} means a basis whose first vector is a basis of level one~\cite[Definition~5.4]{BV}. The levels here are those defined in Remark~\ref{rem:invariants}. Their ranks are $\mathrm{rk}_1=1$ and $\mathrm{rk}_2=2$, and the required extension is explicit:
\[
 \begin{pmatrix}1/\varphi\\ tg/\varphi^2\end{pmatrix}
 =\mathsf U\begin{pmatrix}1/\varphi^2\\ tg/\varphi^2\end{pmatrix},
 \qquad
 \mathsf U=\begin{pmatrix}1&-1\\0&1\end{pmatrix},
 \qquad
 \mathsf U^{-1}=\begin{pmatrix}1&1\\0&1\end{pmatrix}.
\]
The first identity is $1/\varphi=(1-tg)/\varphi^2$, and $\det\mathsf U=1$. Thus $(1/\varphi,tg/\varphi^2)$ is a basis of level two extending the displayed basis of level one. For the auxiliary lift $t\mapsto t^p$ used in~\eqref{eq:HW-polynomial}, the entries of $\mathsf U$ are fixed. The determinant therefore agrees with that computed in the original basis: the basis-change factor described after~\cite[Definition~5.8]{BV} is the determinant of the change divided by its Frobenius image, here $1/1=1$.

Apply~\cite[Proposition~5.7]{BV} with $j=2<p$. The exponent is $e_2=\mathrm{rk}_2-\mathrm{rk}_1=1$, so $\det\HW_2\in p\Zp[[t]]$. Since part~(b) gives $\det\HW_2\in\Z[t]$, coefficientwise divisibility gives
\[
 \det\HW_2\in p\Zp[[t]]\cap\Zp[t]=p\Zp[t].
\]
This verifies the divisibility used in~\cite[Lemma~7.2]{BV} and proves $\hw^{(2)}=p^{-1}\det\HW_2\in\Zp[t]$. By~\eqref{eq:HW-zero}, $\det\HW_2(0)=1\cdot\bigl(-\binom{2p-2}{p-1}\bigr)-\bigl(\binom{2p-2}{p}-2\bigr)\cdot0=-\binom{2p-2}{p-1}$, which has valuation exactly one by~(b); so $\hw^{(2)}(0)=-p^{-1}\binom{2p-2}{p-1}$ is a unit of $\Zp$.
\end{proof}

\subsection{The completed ordinary ring inside \texorpdfstring{$\Zp[[t]]$}{Zp[[t]]}}\label{subsec:ordinary}
The ring $\Rord$ of~\eqref{eq:Rord-intro} is now realized as a closed subring of $\Zp[[t]]$, so that congruences between formal series can be transferred to it. The $p$-adic topology on $\Zp[[t]]$ is the topology of the Gauss norm $\norm{\sum_ky_kt^k}=\sup_k|y_k|_p$.

\begin{lemma}[Saturation]\label{lem:saturation}
Let $\Omega\in\Zp[t]$ with $\Omega(0)\in\Zp^\times$, let $\mathfrak A_\Omega=\Zp[t,\Omega^{-1}]\subseteq\Zp[[t]]$ be the subring generated by $t$ and the inverse series of $\Omega$, and let $\overline{\mathfrak A}_\Omega$ be its closure in $\Zp[[t]]$ for the $p$-adic topology.
\begin{enumerate}
\item[(a)] For every $k\ge0$, $\mathfrak A_\Omega\cap p^k\Zp[[t]]=p^k\mathfrak A_\Omega$ and $\overline{\mathfrak A}_\Omega\cap p^k\Zp[[t]]=p^k\overline{\mathfrak A}_\Omega$.
\item[(b)] $\overline{\mathfrak A}_\Omega$ is a subring of $\Zp[[t]]$, and the natural map $\varprojlim_k\mathfrak A_\Omega/p^k\mathfrak A_\Omega\to\overline{\mathfrak A}_\Omega$ is an isomorphism of rings.
\item[(c)] An element $y\in\overline{\mathfrak A}_\Omega$ is a unit of $\overline{\mathfrak A}_\Omega$ if and only if $yy'\equiv1\pmod{p\,\Zp[[t]]}$ for some $y'\in\overline{\mathfrak A}_\Omega$. In particular, if $\Omega'\in\Zp[t]$ and $\Omega'\equiv \Omega\pmod p$, then $\overline{\mathfrak A}_{\Omega'}=\overline{\mathfrak A}_\Omega$.
\item[(d)] Let $\varsigma\in\overline{\mathfrak A}_\Omega\cap t\,\Zp[[t]]$ with $\varsigma\equiv t^p\pmod{p\,\Zp[[t]]}$. Then the substitution $h(t)\mapsto h(\varsigma)$ maps $\overline{\mathfrak A}_\Omega$ into itself.
\end{enumerate}
\end{lemma}
\begin{proof}
(a) Every element of $\mathfrak A_\Omega$ is of the form $y=h_0/\Omega^j$ with $h_0\in\Zp[t]$ and $j\ge0$. If $y\in p^k\Zp[[t]]$, then $h_0=y\Omega^j\in p^k\Zp[[t]]\cap\Zp[t]=p^k\Zp[t]$, so $y=p^k\cdot(p^{-k}h_0)/\Omega^j\in p^k\mathfrak A_\Omega$. Let now $\bar y\in\overline{\mathfrak A}_\Omega\cap p^k\Zp[[t]]$ and choose $y_l\in \mathfrak A_\Omega$ converging to $\bar y$. For $l$ large, $y_l-\bar y\in p^k\Zp[[t]]$, hence $y_l\in \mathfrak A_\Omega\cap p^k\Zp[[t]]=p^k\mathfrak A_\Omega$; write $y_l=p^ky'_l$ with $y'_l\in \mathfrak A_\Omega$. Then $\norm{y'_l-p^{-k}\bar y}=p^k\norm{y_l-\bar y}\to0$, so $p^{-k}\bar y\in\overline{\mathfrak A}_\Omega$.

(b) The ring operations of $\Zp[[t]]$ are continuous, so the closure of a subring is a subring. By~(a), the topology induced on $\overline{\mathfrak A}_\Omega$ by $\Zp[[t]]$ is its own $p$-adic topology, and $\overline{\mathfrak A}_\Omega$ is complete and separated for it, being closed in $\Zp[[t]]$. The map $\mathfrak A_\Omega/p^k\mathfrak A_\Omega\to\overline{\mathfrak A}_\Omega/p^k\overline{\mathfrak A}_\Omega$ is injective by~(a), since $\mathfrak A_\Omega\cap p^k\overline{\mathfrak A}_\Omega\subseteq \mathfrak A_\Omega\cap p^k\Zp[[t]]=p^k\mathfrak A_\Omega$, and surjective because $\mathfrak A_\Omega$ is dense: every $\bar y\in\overline{\mathfrak A}_\Omega$ differs from some $y\in \mathfrak A_\Omega$ by an element of $p^k\Zp[[t]]\cap\overline{\mathfrak A}_\Omega=p^k\overline{\mathfrak A}_\Omega$. Passing to the limit over $k$ gives the isomorphism.

(c) If $yy'=1-py''$ with $y''\in\Zp[[t]]$, then $py''=1-yy'\in\overline{\mathfrak A}_\Omega\cap p\,\Zp[[t]]=p\,\overline{\mathfrak A}_\Omega$ by~(a), so $y''\in\overline{\mathfrak A}_\Omega$, and $(1-py'')^{-1}=\sum_{l\ge0}p^l(y'')^l$ belongs to the closed subring $\overline{\mathfrak A}_\Omega$; hence $y$ is a unit with inverse $y'(1-py'')^{-1}$. The converse is trivial. If $\Omega'\equiv \Omega\pmod p$, then $\Omega'(0)$ is a unit and $\Omega'\cdot \Omega^{-1}\equiv1\pmod p$, so $\Omega'$ is a unit of $\overline{\mathfrak A}_\Omega$ and $\mathfrak A_{\Omega'}\subseteq\overline{\mathfrak A}_\Omega$; by symmetry the two closures coincide.

(d) Substitution of $\varsigma\in t\Zp[[t]]$ is a ring endomorphism of $\Zp[[t]]$ that maps $p^k\Zp[[t]]$ into itself, hence is continuous. It maps $\Zp[t]$ into $\overline{\mathfrak A}_\Omega$, because $\varsigma\in\overline{\mathfrak A}_\Omega$. By Lemma~\ref{lem:frobenius}, $\Omega(\varsigma)\equiv \Omega(t^p)\equiv \Omega(t)^p\pmod{p\,\Zp[[t]]}$, so $\Omega(\varsigma)\cdot \Omega^{-p}\equiv1\pmod p$, and $\Omega(\varsigma)$ is a unit of $\overline{\mathfrak A}_\Omega$ by~(c). A ring homomorphism sends $\Omega^{-1}$ to $\Omega(\varsigma)^{-1}$, so $\mathfrak A_\Omega$ is mapped into $\overline{\mathfrak A}_\Omega$, and by continuity so is $\overline{\mathfrak A}_\Omega$.
\end{proof}

Under the hypotheses of~\cite[Section~7]{BV}, Lemma~\ref{lem:HW} shows that $\Omega=\hw^{(1)}\hw^{(2)}\in\Zp[t]$ has unit constant term. Since $\Zp[t,\Omega^{-1}]=\Zp[t,(\hw^{(1)})^{-1},(\hw^{(2)})^{-1}]$, Lemma~\ref{lem:saturation}(b) identifies the ring $\Rord$ of~\eqref{eq:Rord-intro} with the closed subring $\overline{\mathfrak A}_\Omega$ of $\Zp[[t]]$. From now on $\Rord$ denotes this subring. By Lemma~\ref{lem:saturation}(a) it is \emph{saturated}:
\begin{equation}\label{eq:saturated}
 \Rord\cap p^k\Zp[[t]]=p^k\Rord\qquad(k\ge0).
\end{equation}
By~\cite[Lemma~7.2]{BV} the reduction of $\hw^{(2)}$ modulo $p$ does not depend on the auxiliary lift $t\mapsto t^p$ used in~\eqref{eq:HW-polynomial}. This is not needed below: by Lemma~\ref{lem:saturation}(c), replacing $\hw^{(2)}$ by a polynomial congruent to it modulo $p$ does not change the ring $\Rord$.

\begin{lemma}[Truncations are units]\label{lem:truncation-units}
Let $g$ be one of~\eqref{eq:Laurent-families}, with $f$ and $f_N$ as in Section~\ref{subsec:families}, and let $p$ be an odd prime. For every $s\ge0$,
\begin{equation}\label{eq:truncated-Lucas}
 f_{p^s}(z)\equiv\prod_{j=0}^{s-1}f_p\bigl(z^{p^j}\bigr)\pmod{p\,\Zp[z]},\qquad
 F_{\mu p^s}(t)\equiv\hw^{(1)}(t)^{(p^s-1)/(p-1)}\pmod{p\,\Zp[t]}.
\end{equation}
Under the hypotheses of~\cite[Section~7]{BV}, $F_{\mu p^s}(t)$ is therefore a unit of $\Rord$.
\end{lemma}
\begin{proof}
For $M\ge1$, Corollary~\ref{cor:specialized} with $N=p$ and with $N=pM$ gives, since $f_1=1$,
\[
 \frac{f}{f(S)}\equiv f_p\pmod{p^2},\qquad \frac{f}{f(S)}\equiv\frac{f_{pM}}{f_M(S)}\pmod{p^2},
\]
Subtracting the two congruences gives $f_{pM}/f_M(S)\equiv f_p\pmod{p^2}$, and multiplying by $f_M(S)\in\Zp[[z]]$ gives $f_{pM}\equiv f_p\cdot f_M(S)\pmod{p^2\Zp[[z]]}$. By Lemmas~\ref{lem:lift}(b) and~\ref{lem:specialization}, $S(z)\equiv z^p\pmod p$, and since $f_M$ is a polynomial with coefficients in $\Zp$, $f_M(S)\equiv f_M(z^p)\pmod{p\,\Zp[[z]]}$. Hence $f_{pM}(z)-f_p(z)\,f_M(z^p)\in p\,\Zp[[z]]\cap\Zp[z]=p\,\Zp[z]$. Induction on $s$, starting from $f_1=1$, gives the first congruence in~\eqref{eq:truncated-Lucas}.

Next, $f_p(t^\mu)\equiv F_p(t)\pmod p$. Indeed $f_p(t^\mu)-F_p(t)=\sum \mathfrak a_kt^{\mu k}$ over the $k$ with $k<p\le\mu k$, and for such $k$ the coefficient $\mathfrak a_k$ of~\eqref{eq:family-coefficients} is divisible by $p$: in each case the numerator $(\mu k)!$ is divisible by $p$, while the denominator is a product of factorials of integers smaller than $p$; in the hyperoctahedral case this holds for each summand. By Proposition~\ref{prop:families}(a), Lemma~\ref{lem:HW}(a) and Lemma~\ref{lem:frobenius},
\[
 F_{\mu p^s}(t)=f_{p^s}(t^\mu)\equiv\prod_{j=0}^{s-1}f_p\bigl(t^{\mu p^j}\bigr)\equiv\prod_{j=0}^{s-1}F_p\bigl(t^{p^j}\bigr)\equiv\prod_{j=0}^{s-1}\hw^{(1)}\bigl(t^{p^j}\bigr)\equiv\prod_{j=0}^{s-1}\hw^{(1)}(t)^{p^j}\pmod p,
\]
and $\sum_{j<s}p^j=(p^s-1)/(p-1)$. The last assertion follows from Lemma~\ref{lem:saturation}(c), applied to $F_{\mu p^s}(t)$ and $\hw^{(1)}(t)^{-(p^s-1)/(p-1)}\in\Rord$.
\end{proof}

\begin{remark}[Lucas congruences]\label{rem:Lucas}
In the first congruence of~\eqref{eq:truncated-Lucas}, the factor $f_p(z^{p^j})$ contributes only exponents $p^ja_j$ with $0\le a_j<p$, and every $k<p^s$ is uniquely $\sum_{j<s}a_jp^j$ with such digits. Comparing coefficients of $z^k$ therefore shows that the first congruence, for all $s$, is equivalent to the \emph{Lucas property} $\mathfrak a_{a+pk}\equiv\mathfrak a_a\,\mathfrak a_k\pmod p$ for $0\le a<p$ and $k\ge0$, given $\mathfrak a_0=1$. For the central binomial coefficients, and hence for the hypercubic family, this property follows from Lucas's theorem on binomial coefficients modulo $p$~\cite{Lucas}. For the coefficients of $F$, the corresponding property $\CT(g^j)\equiv\prod_i\CT(g^{j_i})\pmod p$, where the $j_i$ are the base-$p$ digits of $j$, is the case $s=0$ of the Dwork congruences proved by Samol and van Straten~\cite{SvS} for Laurent polynomials whose Newton polytope has the origin as its only interior lattice point, and Mellit and Vlasenko note that it is equivalent to the case $s=1$ of their truncation congruence~\cite[Theorem~1]{MV}. The proof above obtains~\eqref{eq:truncated-Lucas} from Corollary~\ref{cor:specialized} instead.
\end{remark}

\subsection{Passage to the completed ordinary ring}\label{subsec:proof-BV-ordinary}
All ingredients are in place. The only result of~\cite{BV} used in this step, besides the divisibility of Lemma~\ref{lem:HW}(c) which enters the definition of $\Rord$, is the membership of the excellent lift in $\Rord$. The precise input from~\cite[Theorem~7.15]{BV} is this: under the geometric hypotheses verified in Section~\ref{subsec:geometry}, the excellent lift defined by $q(t^\sigma)=\gamma^{p-1}q(t)^p$ belongs to the $p$-adic completion of $\Zp[t,\hw^{(1)}(t)^{-1},\hw^{(2)}(t)^{-1}]$. Lemma~\ref{lem:saturation} realizes that completion as $\Rord\subseteq\Zp[[t]]$. For the present families $\gamma=1$.

\begin{proof}[Proof of Corollary~\ref{thm:BV}\textup{(ii)}]
In the hypercubic case apply the geometric results to $g'_{\mathrm c}$ of Remark~\ref{rem:lattice-change}; in the other cases keep $g$ unchanged. By Proposition~\ref{prop:geometry}(d) and that remark, the resulting polynomial is completely symmetric and satisfies~\eqref{eq:prime-condition}, with vertex coefficient $\gamma=1$. Its periods, normalized logarithmic column and Hasse--Witt polynomials are the ones already fixed, so the parameter $t$ and the ring $\Rord$ are unchanged. The excellent Frobenius lift of~\cite[Definition~7.14]{BV} is the lift $\sigma$ of $\Zp[[t]]$ with $q(t^\sigma)=\gamma^{p-1}q(t)^p=q(t)^p$; it is therefore the lift of part~(i). By~\cite[Theorem~7.15]{BV},
\begin{equation}\label{eq:lift-in-Rord}
 t^\sigma\in\Rord .
\end{equation}
By part~(i), $t^\sigma\in t\,\Zp[[t]]$ and $t^\sigma\equiv t^p\pmod p$. Lemma~\ref{lem:saturation}(d) with $\varsigma=t^\sigma$ shows that the substitution $h(t)\mapsto h(t^\sigma)$ is a ring endomorphism of $\Rord$.

Let $s\ge1$. By Lemma~\ref{lem:truncation-units}, $F_{\mu p^{s-1}}(t)$ is a unit of $\Rord$, hence so is its image $F_{\mu p^{s-1}}(t^\sigma)$ under this endomorphism. Thus
\begin{equation}\label{eq:truncated-quotient}
 \frac{F_{\mu p^s}(t)}{F_{\mu p^{s-1}}(t^\sigma)}\in\Rord\qquad(s\ge1),
\end{equation}
and this element of $\Rord\subseteq\Zp[[t]]$ is the quotient of formal series considered in part~(i). By~\eqref{eq:BV-intro} with $L=\mu$,
\begin{equation}\label{eq:Xs-limit}
 \frac{F(t)}{F(t^\sigma)}-\frac{F_{\mu p^s}(t)}{F_{\mu p^{s-1}}(t^\sigma)}\in p^{2s}\Zp[[t]]\qquad(s\ge1).
\end{equation}
Hence the quotients~\eqref{eq:truncated-quotient} converge $p$-adically to $F(t)/F(t^\sigma)$ in $\Zp[[t]]$ as $s\to\infty$. Since $\Rord$ is closed, $F(t)/F(t^\sigma)\in\Rord$. The difference in~\eqref{eq:Xs-limit} then lies in $\Rord\cap p^{2s}\Zp[[t]]$, which is $p^{2s}\Rord$ by~\eqref{eq:saturated}. This is~\eqref{eq:BV-ordinary}, and it is the assertion of~\cite[Conjecture~7.5]{BV}.
\end{proof}

\begin{remark}[Relation with the Cartier characterization]\label{rem:Cartier-characterization}
Under the hypotheses of Corollary~\ref{thm:BV}\textup{(ii)}, the relation with the Cartier characterization follows from a precise coefficient formula of~\cite[Proposition~7.7 and Lemma~7.13]{BV}. The candidate lifts in that formula have the admissible form
\[
 t^{\sigma'}=t^p\,\mathfrak v(t),\qquad \mathfrak v\in1+p\mathcal R,
\]
where $\mathcal R=\Rord\subseteq\Zp[[t]]$. This ring is $p$-adically complete, contains $\Zp[t]$, and has both Hasse--Witt factors invertible (Lemma~\ref{lem:saturation}). Each displayed candidate defines an endomorphism of this ring by Lemma~\ref{lem:saturation}(d). Thus its base ring and its lift satisfy the hypotheses of the cited formula. Put $\theta_t=t\,d/dt$. For such a lift, the coefficient of the first-derivative term in the cited Cartier formula, denoted $\lambda_{1,\sigma'}$ in~\cite{BV} and, to avoid a clash with the period quotient $\lambda$, denoted $\vartheta_{\sigma'}$ in the following, is
\[
 \vartheta_{\sigma'}(t)
 =\frac{F(t)F(t^{\sigma'})}{\Wr(t^{\sigma'})}
   \log\Bigl(\frac{\gamma^{p-1}q(t)^p}{q(t^{\sigma'})}\Bigr),
 \qquad
 \Wr=F^2+F\theta_tG-G\theta_tF.
\]
Here $\Wr\in1+t\Zp[[t]]$ by~\cite[Proposition~7.9]{BV}, so the prefactor is a unit of $\Zp[[t]]$. To check that the logarithm is defined, write $q(t)=t\,\mathfrak q(t)$ with $\mathfrak q(t)=q(t)/t\in1+t\Zp[[t]]$ (Proposition~\ref{prop:families}(c)). Then $q(t^{\sigma'})=t^{\sigma'}\mathfrak q(t^{\sigma'})=t^p\,\mathfrak v(t)\,\mathfrak q(t^{\sigma'})$ and $q(t)^p=t^p\mathfrak q(t)^p$, so
\[
 \frac{\gamma^{p-1}q(t)^p}{q(t^{\sigma'})}
   =\gamma^{p-1}\,\mathfrak v(t)^{-1}\,
      \frac{\mathfrak q(t)^p}{\mathfrak q(t^{\sigma'})}.
\]
Each factor is congruent to one modulo $p$: $\gamma^{p-1}\equiv1$ by Fermat's congruence, since $\gamma$ is a $p$-adic unit; $\mathfrak v\equiv1$ by assumption; and $\mathfrak q(t^{\sigma'})\equiv\mathfrak q(t^p)\equiv\mathfrak q(t)^p\pmod p$, where the first congruence holds because $t^{\sigma'}\equiv t^p\pmod p$ and $\mathfrak q$ has coefficients in $\Zp$, and the second is Lemma~\ref{lem:frobenius}. Hence the quotient lies in $1+p\Zp[[t]]$, where the logarithm is defined and injective by Lemma~\ref{lem:padic}(b). Therefore $\vartheta_{\sigma'}=0$ exactly when $q(t^{\sigma'})=\gamma^{p-1}q(t)^p$, which is Definition~7.14 of~\cite{BV}. For the three families $\gamma=1$, and uniqueness of the inverse of $q$ identifies this lift with the one in part~(i). The proof of~\cite[Theorem~7.15]{BV} constructs $t^\sigma=t^p(1+h)$ with $h\in p\Rord$, so the original excellent lift lies in this admissible class. Theorem~7.3 of that source also gives $F(t)/F(t^\sigma)\in\Rord$; the preceding proof obtains this membership directly from the truncation limit~\eqref{eq:Xs-limit}.

For $n=2$ the curves $1-t\,g_{\mathrm c}=0$ form a family of elliptic curves that is isomorphic over $\Q(i,t)$ to a Legendre family, and in that case Dwork had shown that $(t^\sigma)^2$ lies in the $p$-adic completion of $\Zp[t,\hw^{(1)}(t)^{-1}]$, a statement he called Deligne's theorem~\cite[Section~7]{Dwork}; see~\cite[Section~8]{BV}.
\end{remark}

\begin{remark}[Other base rings]\label{rem:base-rings}
Let $\mathcal R\subseteq\Zp[[t]]$ be a $p$-adically closed subring containing $\Zp[t]$ in which $\hw^{(1)}$ and $\hw^{(2)}$ are invertible, as in~\cite[Theorem~7.3]{BV}. Then $\mathcal R\supseteq\Rord$, and~\eqref{eq:BV-ordinary} holds a fortiori modulo $p^{2s}\mathcal R$.
\end{remark}

\subsection{Evaluation at a parameter}\label{subsec:evaluation}
The statement in $\Rord$ can be evaluated at ordinary parameters. Let $\mathfrak o$ be the ring of integers of a complete valued field extension of $\Qp$, with absolute value $|\cdot|$.

\begin{corollary}[Evaluation]\label{cor:evaluation}
Assume the hypotheses of Corollary~\ref{thm:BV}\textup{(ii)}, and let $t_0\in\mathfrak o$ be such that $\hw^{(1)}(t_0)$ and $\hw^{(2)}(t_0)$ are units of $\mathfrak o$. Evaluation at $t_0$ on $\Zp[t,(\hw^{(1)})^{-1},(\hw^{(2)})^{-1}]$ extends uniquely to a continuous ring homomorphism $\operatorname{ev}_{t_0}\colon\Rord\to\mathfrak o$, and for every $s\ge1$
\[
 \operatorname{ev}_{t_0}\Bigl(\frac{F(t)}{F(t^\sigma)}\Bigr)\equiv\frac{F_{\mu p^s}(t_0)}{F_{\mu p^{s-1}}\bigl(\operatorname{ev}_{t_0}(t^\sigma)\bigr)}\pmod{p^{2s}\mathfrak o},
\]
where the denominator is a unit of $\mathfrak o$. If $|t_0|<1$, then $\operatorname{ev}_{t_0}(h)$ is the value $h(t_0)$ of the convergent series $h$, for every $h\in\Rord$.
\end{corollary}
\begin{proof}
The evaluation homomorphism on the localized polynomial ring maps $p^k$ times that ring into $p^k\mathfrak o$, and $\mathfrak o$ is $p$-adically complete and separated; so it extends uniquely to the completion, which is $\Rord$ by Lemma~\ref{lem:saturation}(b). A ring homomorphism preserves units and maps $p^{2s}\Rord$ into $p^{2s}\mathfrak o$, and it commutes with the substitution of $t^\sigma$ into the polynomial $F_{\mu p^{s-1}}$; applying it to~\eqref{eq:BV-ordinary} gives the congruence. If $|t_0|<1$, every $h\in\Zp[[t]]$ converges at $t_0$, and $h\mapsto h(t_0)$ is a ring homomorphism $\Zp[[t]]\to\mathfrak o$ mapping $p^k\Zp[[t]]$ into $p^k\mathfrak o$; it agrees with evaluation on the localized polynomial ring, hence on its closure.
\end{proof}

If $|t_0|=1$, the notation $\operatorname{ev}_{t_0}(F(t)/F(t^\sigma))$ refers to the evaluated element of $\Rord$; no convergence of the series $F$ at $t_0$ is asserted. Nothing is claimed at a point where one of the Hasse--Witt polynomials is not a unit, nor is it claimed that $t_0$ is fixed by the excellent lift.

\begin{remark}[Other truncation levels]\label{rem:other-levels}
For truncations at $\mu N_0p^s$ with $N_0>1$ prime to $p$, part~(i) of Corollary~\ref{thm:BV} holds formally. In $\Rord$ the denominator need not be a unit. Under the hypotheses of part~(ii), for $s\ge1$,
\begin{equation}\label{eq:other-levels}
 F_{\mu N_0p^{s-1}}(t^\sigma)
 \equiv
 \Bigl(\prod_{j=1}^{s-1}\hw^{(1)}(t)^{p^j}\Bigr)
 f_{N_0}(t^\mu)^{p^s}
 \pmod{p\,\Rord},
\end{equation}
where the product is one when $s=1$. Indeed, the proof of Lemma~\ref{lem:truncation-units} gives $f_{pM}(z)\equiv f_p(z)\,f_M(z^p)\pmod{p\,\Zp[z]}$ for every $M\ge1$; applying it with $M=N_0p^{s-2},N_0p^{s-3},\dots,N_0$ gives
\[
 f_{N_0p^{s-1}}(z)\equiv\Bigl(\prod_{j=0}^{s-2}f_p\bigl(z^{p^j}\bigr)\Bigr)f_{N_0}\bigl(z^{p^{s-1}}\bigr)\pmod{p\,\Zp[z]} .
\]
By Proposition~\ref{prop:families}(a), $F_{\mu N_0p^{s-1}}(t)=f_{N_0p^{s-1}}(t^\mu)$. Substitute $t\mapsto t^\sigma$; since $t^\sigma\equiv t^p\pmod p$ and the polynomials involved have coefficients in $\Zp$, this is congruent modulo $p$ to the substitution $t\mapsto t^p$, and
\[
 F_{\mu N_0p^{s-1}}(t^\sigma)\equiv\Bigl(\prod_{j=0}^{s-2}f_p\bigl(t^{\mu p^{j+1}}\bigr)\Bigr)f_{N_0}\bigl(t^{\mu p^{s}}\bigr)\pmod{p\,\Zp[[t]]}.
\]
As in the proof of Lemma~\ref{lem:truncation-units}, $f_p(t^{\mu p^{j+1}})\equiv F_p(t^{p^{j+1}})\equiv\hw^{(1)}(t^{p^{j+1}})\equiv\hw^{(1)}(t)^{p^{j+1}}\pmod p$, and $f_{N_0}(t^{\mu p^s})\equiv f_{N_0}(t^\mu)^{p^s}$ by Lemma~\ref{lem:frobenius} applied $s$ times. Re-indexing $j+1\mapsto j$ gives~\eqref{eq:other-levels} modulo $p\,\Zp[[t]]$. Both sides lie in $\Rord$, because $t^\sigma\in\Rord$ by~\eqref{eq:lift-in-Rord}; so their difference lies in $\Rord\cap p\,\Zp[[t]]=p\,\Rord$ by~\eqref{eq:saturated}. The factors $\hw^{(1)}(t)^{p^j}$ are units of $\Rord$. By Lemma~\ref{lem:saturation}(c), the denominator $F_{\mu N_0p^{s-1}}(t^\sigma)$ is therefore a unit of $\Rord$ if and only if the image of $f_{N_0}(t^\mu)$ in $\Rord/p\Rord$ is a unit. An ordinary-ring statement for these truncation levels thus needs this additional unit condition, or a further completed localization inverting $f_{N_0}(t^\mu)$.
\end{remark}

\section{Optimality of the exponent and the modular cases}\label{sec:scope}

Two questions about the size of the modulus remain. The first is whether $p^{2\vp(N)}$ can be improved in general; Proposition~\ref{thm:sharp} shows that it cannot. The second is how Corollary~\ref{thm:BV} compares, at the first level, with the congruences obtained from modular parametrizations.

\subsection{Two defects of valuation exactly two}\label{subsec:sharp}
The exponent $2\vp(N)$ is tested on a single coefficient of the defect~\eqref{eq:defect}, computed exactly. In both examples below $d=1$, so $f=\Fc$, $f_N=\Fc_N$ and $S=\Sb$, and $E=Q/z$ is the scalar series of Lemma~\ref{lem:lift} with $d=1$. For series $y,y'\in\Q[[z]]$ and an integer $k\ge0$, write $y\equiv y'\pmod{z^k}$ if $y-y'$ has no monomials of degree less than $k$.

\begin{proof}[Proof of Proposition~\ref{thm:sharp}]
(i) For the single weight $2$, $A(k)=\binom{2k}{k}$, so $f\equiv1+2z+6z^2+20z^3\pmod{z^4}$. By Lemma~\ref{lem:lift}(b), $S=z^3V$ with $V\in1+3z\,\Z_3[[z]]$, so $S\equiv z^3\pmod{z^4}$. Hence $f(S)=1+2S+6S^2+\dots\equiv1+2z^3\pmod{z^4}$, since $S^2$ has order six, and $f(S)^{-1}\equiv1-2z^3\pmod{z^4}$. Therefore
\[
 \frac{f}{f(S)}\equiv(1+2z+6z^2+20z^3)(1-2z^3)\equiv1+2z+6z^2+(20-2)z^3\pmod{z^4}.
\]
Since $f_1=1$, the second term of~\eqref{eq:defect} for $N=3$ is $f_3/f_1(S)=f_3=1+2z+6z^2$, which has no term in $z^3$. Therefore $D_3\equiv18z^3\pmod{z^4}$; in particular the coefficient $[z^3]D_3$ of $z^3$ in $D_3$ is $18=2\cdot3^2$, of $3$-adic valuation exactly two.

(ii) For the weights $(2,2)$, $A(k)=\binom{2k}{k}^2$ and $c=4$, so $A(0)=1$, $A(1)=4$ and, by~\eqref{eq:B}, $B_1(1)=4\,(2H_2+2H_2-4H_1)=4\,(3+3-4)=8$. Thus $b/f\equiv8z\pmod{z^2}$ and $E=\exp(b/f)\equiv1+8z\pmod{z^2}$. By Lemma~\ref{lem:lift}(b), $S=z^5E^5/E(S)$. Here $E^5\equiv1+40z\pmod{z^2}$, and $E(S)\equiv1\pmod{z^5}$ because $S$ has order five. Hence
\[
 S\equiv z^5(1+40z)\equiv z^5+40z^6\pmod{z^7}.
\]
Since $S^2$ has order ten, $f(S)=1+4S+36S^2+\dots\equiv1+4z^5+160z^6\pmod{z^7}$, and therefore $f(S)^{-1}\equiv1-4z^5-160z^6\pmod{z^7}$, the squares of $4z^5+160z^6$ having order ten. Multiplying by $f=\sum_kA(k)z^k$,
\[
 [z^5]\frac{f}{f(S)}=A(5)-4A(0),\qquad [z^6]\frac{f}{f(S)}=A(6)-4A(1)-160A(0).
\]
The second term of~\eqref{eq:defect} for $N=5$ is $f_5/f_1(S)=f_5$, of degree $4$. Hence
\[
 [z^5]D_5=\binom{10}{5}^2-4=63500=5^3\cdot508,\qquad [z^6]D_5=\binom{12}{6}^2-176=853600=5^2\cdot34144,
\]
and $5\nmid34144$. The coefficient of $z^5$ has valuation three and does not detect the failure; the coefficient of $z^6$ has valuation exactly two.

(iii) This is Example~\ref{ex:overflow-sharp}.

In~(i) and~(ii), $N=p$ and $2\vp(N)=2$, while $D_N\notin p^3\Zp[[z]]$. Hence~\eqref{eq:main} fails modulo $p^{2\vp(N)+1}$ for these data, which have $d=1$; the second example has $p=5$.
\end{proof}

\subsection{Overlap with supercongruences from modular forms}\label{subsec:overlaps}
Several low-dimensional specializations admit modular or rational parametrizations, and their first-level congruences appear in~\cite{BeukersModular}. The central-binomial example with $n=1$ is treated directly by a rational parametrization in~\cite[Section~2]{BeukersModular}; it is not an application of the modular theorems. For the four modular examples in the table below, the mirror maps listed in~\cite[Sections~8.1, 8.2, 9.1 and~9.2]{BeukersModular} use the parameter $z=t^\mu$ and a modular uniformizer $\mathrm q$, with $z(\mathrm q)\in\mathrm q+\mathrm q^2\Z[[\mathrm q]]$. The normalized logarithmic solution is $f(z)\log z+b(z)$, with $b(0)=0$ and the harmonic coefficients~\eqref{eq:family-coefficients}. By the definition of the normalized mirror map, the inverse uniformizer associated with this solution is
\[
 \mathrm q(z)=z\exp\left(\frac{b(z)}{f(z)}\right)=Q(z).
\]
Here $b/f\in z\Q[[z]]$, so the exponential is defined as a formal series.
The coefficient of $z$ is one, so its compositional inverse is uniquely $z(\mathrm q)=Q^{-1}(\mathrm q)$. The modular lift therefore has, as a function of $z$, the expression
\[
 z\bigl(\mathrm q(z)^p\bigr)=Q^{-1}\bigl(Q(z)^p\bigr)=S(z).
\]
This identifies both the coordinate normalization and the lift. With this identification,~\cite[Theorems~1.4 and~1.13]{BeukersModular} give $f(z)\equiv f_p(z)\,f(S(z))$ modulo $p^2$, respectively $p^3$, for primes not dividing the level. The cases belonging to the three families are the following.
\begin{center}
\small
\begin{tabular}{@{}lllll@{}}
\toprule
Family & $\mathfrak a_k$ & Level & Primes & Modulus at $s=1$ in~\cite{BeukersModular}\\
\midrule
$n=1$ (all three) & $\binom{2k}{k}$ & --- & $p$ odd & $p^2$\\
Hypercubic, $n=2$ & $\binom{2k}{k}^{2}$ & $4$ & $p$ odd & $p^2$\\
Simplicial, $n=2$ & $(3k)!/(k!)^3$ & $3$ & odd $p\ne3$ & $p^2$\\
Hypercubic, $n=3$ & $\binom{2k}{k}^{3}$ & $4$ & $p$ odd & $p^3$\\
Simplicial, $n=3$ & $(4k)!/(k!)^4$ & $2$ & $p$ odd & $p^3$\\
\bottomrule
\end{tabular}
\end{center}
These are the examples of~\cite[Sections~2, 8.1, 8.2, 9.1 and~9.2]{BeukersModular}. By Remark~\ref{rem:low-dimension}, the hyperoctahedral family with $n=2$ coincides with the hypercubic one. In these cases the first level $s=1$ of~\eqref{eq:scalar-tower} was therefore already known, and for $n=3$ the modulus $p^3$ of~\cite[Theorem~1.13]{BeukersModular} is stronger than the modulus $p^2$ given by Theorem~\ref{thm:main} at $s=1$. Theorem~\ref{thm:main} supplies a uniform proof at every depth for the displayed factorial class. This scope statement is independent of priority in individual specializations. The cubic precision does not follow from the stronger divisibility of the unit logarithm for $p\ge5$ in Lemma~\ref{lem:unit-log}(a) alone, because the error symbol $\Psi$ also contains the digit ratios and the exponential of the lift.

\section{Concluding remarks}\label{sec:conclusions}

The exact interpolation, integral Hessian factorization and carry estimate give a recurrence with bounds independent of the truncation depth. Together they prove Theorem~\ref{thm:main}. The identifications and ordinary-ring argument of Section~\ref{sec:applications} yield Corollary~\ref{thm:BV} for the original excellent lift in its stated geometric range.

The argument requires an odd prime, including a separate calculation at $3$; it gives no assertion at $2$. Standard basis denominator vectors ensure that the digit denominators are units. Other denominator vectors require new integral interpolation estimates. Proposition~\ref{thm:sharp} excludes a uniformly larger exponent over the whole class; the known first-level cubic congruences do not by themselves give precision $p^{3s}$ at every depth.

For all three families, integrality of $q$ holds at every prime. Thus the formal congruence includes odd primes dividing $n$ in the hyperoctahedral case and $n+1$ in the simplicial case. Ordinary-ring assertions at those primes need an argument outside the transitive-group framework of~\cite[Section~7]{BV}. Evaluation in Corollary~\ref{cor:evaluation} requires both Hasse--Witt values to be units.

\end{document}